\documentclass[letterpaper, 12pt]{article}
\usepackage{palatino}

\title{Quenched large deviation principle for directed polymers}
\author{B\'alint Vir\'ag\thanks{\textsc{Dept. of Mathematics, University of Toronto}. \texttt{balint@math.toronto.edu}} \and
Xuan Wu\thanks{\textsc{Dept. of Mathematics, University of Illinois Urbana-Champaign}. \texttt{xuanzw@illinois.edu}}}
\date{}

\usepackage[letterpaper, margin=.8 in]{geometry}
\usepackage{graphicx}
\usepackage{amsmath, amsthm, amssymb}
\usepackage{enumerate}
\usepackage{color}

    \newtheorem{theorem}{Theorem}
    \newtheorem{lemma}[theorem]{Lemma}
    \newtheorem{proposition}[theorem]{Proposition}
    \newtheorem{corollary}[theorem]{Corollary}

\theoremstyle{definition} 
    \newtheorem{definition}[theorem]{Definition}
    \newtheorem{remark}[theorem]{Remark}

    \newtheorem{condition}{Condition}

\newcommand{\bD}{{\mathbb{D}}}
\newcommand{\Z}{{\mathbb Z}}

\newcommand{\R}{{\mathbb R}}

\newcommand{\bP}{{\mathbb P}}
\newcommand{\bQ}{{\mathbb Q}}

\newcommand{\N}{{\mathbb N}}

\newcommand{\bE}{{\mathbb{E}} }

\newcommand{\cL}{{\mathcal L}}
\newcommand{\cG}{{\mathcal G}}

\newcommand{\cP}{{\mathcal P}}

\newcommand{\cX}{{\mathcal X}}
\newcommand{\cY}{{\mathcal Y}}

\newcommand{\sfd}{{\mathsf d}}

\newcommand{\sfsd}{{\mathsf{sd}}}
\newcommand{\sfct}{{\mathsf {ct}}}

\newcommand{\ini}{\mathrm{in}}
\newcommand{\out}{\mathrm{out}}
\newcommand{\eva}{\mathrm{ev}}
\newcommand{\Sk}{\mathrm{Sk}}
\newcommand{\rmL}{\mathrm{L}}
\newcommand{\bs}{\bar{s}}
\newcommand{\bz}{\bar{z}}

\newcommand{\ar}[1][4pt]{\mathrel{%
   \hbox{\rule[\dimexpr\fontdimen22\textfont2-.2pt\relax]{#1}{.4pt}}%
   \mkern-4mu\hbox{\usefont{U}{lasy}{m}{n}\symbol{41}}}}

\numberwithin{theorem}{section}
\numberwithin{equation}{section}

\begin{document}
\maketitle
\begin{abstract}
We prove a quenched path-space large deviation principle for directed polymers under KPZ scaling. The rate function of a path is the difference between the directed landscape distance of its endpoints and its directed landscape length.

For discrete and semi-discrete polymers, we assume only that the scaled point-to-point free energies converge to the directed landscape. We also prove the result for the continuum directed random polymer. This gives a large deviation refinement of the Donsker-type principle for directed polymers.
\end{abstract}

\section{Introduction}

Consider an \(n\times n\) square grid whose vertices are labelled by positive
i.i.d.\ random variables \(w_{i,j}\). Choose one of the
\(\binom{2n}{n}\) up-right paths \(\Gamma\) from \((0,0)\) to \((n,n)\) with
probability proportional to $\prod_{v\in \Gamma} w_v$.
The resulting random path is a directed polymer in \(1+1\) dimensions.

A central prediction of KPZ universality is that, for suitable weight distributions, directed polymers satisfy a
Donsker-type principle. Namely, under the \(1:2:3\) KPZ scaling,
point-to-point polymer paths should have universal fluctuations and converge to
directed geodesics in the directed landscape. To describe this informally, let
\(X_n:\{0,\ldots,n-1\}\to \{0,\ldots,n\}\) record the jump locations of the
polymer path, so that \(X_n(i)\) is the horizontal coordinate at which the path
moves from vertical coordinate \(i\) to \(i+1\). Set $X_n(n)=n$ by convention. For a suitable model-dependent constant $c>0$, we expect that, after a
suitable coupling,
\[
X_n(\lfloor nt\rfloor)
=
nt+c n^{2/3}\bigl(\Pi(t)+\varepsilon_n(t)\bigr),
\qquad 0\le t\le 1,
\]
where
\[
\lim_{n\to\infty}\sup_{t\in[0,1]}|\varepsilon_n(t)|=0
\]
almost surely. The limiting random function \(\Pi\) is expected to be the
directed geodesic in the directed
landscape, the universal scaling limit of the KPZ class.
Thus these directed polymers should have the same limiting path geometry as last passage
geodesics, longest increasing subsequences, and closely related objects such as
second class particles in TASEP. 
Directed geodesics are rough functions: they
are H{\"o}lder continuous for every exponent strictly smaller than \(2/3\), but not
for exponent \(2/3\) \cite{dauvergne2020three}.

We prove a large deviation refinement of this prediction. Our only assumption for discrete and semi-discrete polymers is convergence of the scaled free energies to the directed landscape.

A finite-dimensional computation suggests the rate function. For simplicity, we suppress model-dependent constants, centering and rounding.

For lattice points \(p=(i_1,j_1)\) and \(q=(i_2,j_2)\), define the point-to-point
free energy by
\[
H(p;q)
=
\log\sum_{\gamma:p\to q}\prod_{v\in\gamma}w_v,
\]
where the sum is over all up-right paths from \(p\) to \(q\). 
 Define the KPZ-scaled free energy by
\[
\cL_n((s,x);(t,y))
=
n^{-1/3}
H\bigl((ns+n^{2/3}x,ns);(nt+n^{2/3}y,nt)\bigr).
\]
Similarly, define the scaled polymer path by
\[
\pi_n(t)=n^{-2/3}\bigl(X_n(\lfloor nt\rfloor)-nt\bigr).
\]

Let
\[
0=t_0<t_1<\cdots<t_k<t_{k+1}=1,
\qquad
x_0=x_{k+1}=0.
\]
Then the probability that the scaled path passes near the points
\((t_j,x_j)\), \(1\le j\le k\), is roughly
\[
\exp\left\{
-n^{1/3}
\left(
\cL_n((0,0);(1,0))
-
\sum_{j=1}^{k+1}
\cL_n((t_{j-1},x_{j-1});(t_j,x_j))
\right)
\right\}.
\]
Thus, if \(\cL_n\) converges to the directed landscape \(\cL\), the
finite-dimensional marginals of the polymer measure should satisfy a large
deviation principle with rate function
\[
\cL((0,0);(1,0))
-
\sum_{j=1}^{k+1}
\cL((t_{j-1},x_{j-1});(t_j,x_j)).
\]
Refining the partition suggests the path-space rate function
\begin{equation}\label{equ:rate-function:heuristic}
I(\pi)
=
\cL((0,0);(1,0))-\cL(\pi),
\end{equation}
where \(\cL(\pi)\) is the directed landscape length of the path \(\pi\). In
particular, the zero set of the rate function consists precisely of directed
geodesics. 

The main difficulty in passing from this computation to a path-space large deviation principle is exponential tightness. Convergence of the free energies on compact sets gives no direct control over paths that travel far away, or over large displacements in short time intervals. We obtain such control by comparing polymer measures with different endpoints and using the parabolic decay of the directed landscape. 

We now state the main results. The precise definition of the directed landscape
LDP is given in Definition~\ref{def:DL-LDP}.

Write $\R^4_+=\{((s,x);(t,y))\in\R^4:s<t\}$.
We use continuous interpolations of the rescaled free energies on expanding compact subsets of $\R^4_+$ where all interpolation vertices have finite free energy. We extend these interpolations continuously to $\R^4_+$. The compact sets exhaust $\R^4_+$ and eventually contain every fixed compact subset in their interiors.

\begin{figure}[ht]
    \centering
    \includegraphics[width=0.5\textwidth]{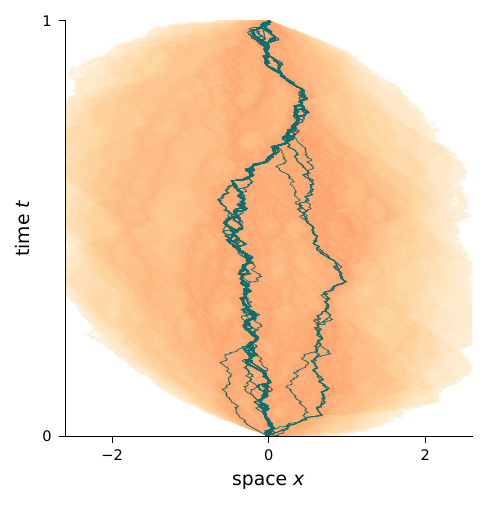}
    \caption{A directed polymer under KPZ scaling. For one environment of
independent inverse-gamma$(2)$ weights with $n=3000$, the shading shows
$-n^{-1/3}\log \bP(\pi_n(t)=x)$, darker where the path is more likely to pass
and white where this exceeds $10$; $x$ is in units of $n^{2/3}$. The curves are
$40$ samples from the quenched polymer measure.}
    \label{fig:polymer-ldp}
\end{figure}

\begin{theorem}\label{thm:all-polymers:LDP}
Let $\{\cL^{\ast}_n\}_{n\geq 1}$, $\ast\in\{\sfd,\sfsd\}$, be a sequence of scaled free energies of discrete or semi-discrete directed polymers. For $u\in\R^4_+$, let $\bP^{\ast}_{n,u}$ be the associated polymer measure (see Sections \ref{sec:discrete-polymer}--\ref{sec:semi-discrete-polymer} for definitions). Assume that $\cL^\ast_n$, as random variables in $C(\R^4_+,\mathbb{R})$, converges in distribution to the directed landscape $\cL$. 
Then for every $u\in\R^4_+$ the measures $\{\bP_{n,u}^{\ast}\}_{n\ge1}$ satisfy the directed landscape LDP at speed $a_1^{-1}n^{1/3}$ in the sense of Definition~\ref{def:DL-LDP}.
\end{theorem} 

Theorem~\ref{thm:all-polymers:LDP} shows that once a discrete or semi-discrete polymer model is known to have
scaled free energies converging to the directed landscape in the locally uniform topology, the corresponding
quenched polymer measures satisfy the directed landscape LDP.
For the O'Connell--Yor polymer, convergence to the directed landscape
has been established jointly for any finite collection of time pairs,
locally uniformly in the spatial variables~\cite{dauvergne2025characterization}, and the locally uniform convergence on $\R^4_+$ is known for the log-gamma
polymer~\cite{zhang2025convergence}.
More generally, such free-energy convergence is expected to hold 
for a broad class of positive-temperature directed polymers in the 
KPZ universality class, including non-integrable models.

Next, we discuss the continuum directed random polymer (CDRP).
The CDRP is the continuum positive-temperature
polymer associated with the stochastic heat equation. Let \(Z((s,y);(t,x))\) denote
the solution kernel of the multiplicative stochastic heat equation, formally
\[
\partial_t Z=\frac12\partial_x^2 Z+\xi Z,
\]
started from a delta mass at \((s,y)\). The continuum polymer free energy is
\[
H^{\sfct}((s,y);(t,x))=\log Z((s,y);(t,x)).
\]
Formally, $H^{\sfct}$ satisfies the KPZ equation  \cite{kardar1986dynamic}
\begin{align*}
\partial_t H^{\sfct}=\frac{1}{2}\partial_{x}^2 H^{\sfct}+\frac{1}{2}(\partial_x H^{\sfct})^2+\xi.
\end{align*}
After the \(1:2:3\) KPZ scaling and the usual centering, this free-energy field
converges to the directed landscape \cite{wu2023kpz}. The associated point-to-point polymer
measure is the continuum directed random polymer measure.

\begin{theorem}\label{thm:continuous-polymers:LDP}
Fix $u\in\R^4_+$ and let $\bP^{\sfct}_{n,u}$ be the polymer measure of the rescaled continuum directed random polymer (see Section~\ref{sec:continuous-polymer} for the definition).
Then $\{\bP_{n,u}^\sfct\}_{n\geq 1}$ satisfies the directed landscape LDP at speed $2^{-1/3}n^{1/3}$ in the sense of Definition~\ref{def:DL-LDP}.
\end{theorem} 

In particular, for every continuous path $\gamma$ with the prescribed endpoints, under the coupling in Definition~\ref{def:DL-LDP},
\[
\lim_{\varepsilon\downarrow0}\liminf_{n\to\infty}\log_{w_n}\bP_{n,u}(\|\pi-\gamma\|_\infty<\varepsilon)=\cL(\gamma)-\cL(u).
\]
The same holds with $\limsup$ in place of $\liminf$. Indeed, the uniform and Skorokhod neighbourhoods of $\gamma$ generate the same neighbourhood system.

Das and Zhu \cite{das2024short} proved tightness of the annealed laws of the rescaled continuum directed random polymer path and, assuming convergence of the KPZ sheet to the Airy sheet, annealed convergence of the polymer path to the directed geodesic.
Wu \cite{wu2023kpz} subsequently proved the required convergence. Theorem~\ref{thm:continuous-polymers:LDP} gives a large deviation refinement of this result.

This paper is organized as follows.
Section \ref{sec:DL} recalls the properties of the directed landscape needed in the sequel.
In Section \ref{sec:scheme} we formulate an abstract large deviation scheme for random path measures, and conditions which imply a full LDP for those path measures.
Sections \ref{sec:discrete-polymer} and \ref{sec:semi-discrete-polymer} verify these conditions for discrete and semi-discrete directed polymers respectively, thereby proving Theorem \ref{thm:all-polymers:LDP}. Section~\ref{sec:continuous-polymer} introduces the continuum directed random polymer and proves Theorem~\ref{thm:continuous-polymers:LDP}.

\paragraph{Disclosure of generative AI use.}
All mathematical results, arguments, and proofs were developed
by the authors without AI assistance.
Generative AI tools were used for language editing, including
grammatical corrections and stylistic improvements.

\section{The directed landscape}\label{sec:DL} 
The directed landscape, constructed by Dauvergne, Ortmann, and Vir{\'a}g
\cite{DOV}, is a central universal object in the KPZ universality class. 
In this section we
record the properties of the directed landscape used below. 
The directed landscape $\cL$ is a
$C(\mathbb{R}^4_+,\mathbb{R})$-valued random variable.
It satisfies the metric composition property:
\begin{align}\label{equ:DL:metric-composition}
{\cL}((t_1,x_1);(t_3,x_3))=\max_{x_2\in\mathbb{R}} \left[{\cL}((t_1,x_1);(t_2,x_2))+{\cL}((t_2,x_2);(t_3,x_3))\right]
\end{align}
for all $t_1<t_2<t_3$. From the metric composition property, it is straightforward to deduce the reverse triangle inequality
\begin{equation}\label{equ:DL:triangle-inequality}
\cL((t_1,x_1);(t_3,x_3))\geq \cL((t_1,x_1);(t_2,x_2))+\cL((t_2,x_2);(t_3,x_3))
\end{equation}
for any $t_1<t_2<t_3$.

For a continuous function $\pi:[T_{\ini},T_{\out}]\to\mathbb{R}$, we define the \textbf{length} of $\pi$ as in \cite[Section 12]{DOV} by
\begin{align}\label{equ:DL:L-pi}
{\cL}(\pi)=\inf_{k\in\N}\inf_{\{T_{\ini}=t_0<t_1<\dots<t_k=T_{\out}\}}\sum_{i=1}^k\cL((t_{i-1},\pi(t_{i-1}));(t_{i},\pi(t_{i}))). 
\end{align}
If $\pi$ is not continuous, we assign $\cL(\pi)=-\infty$. From the reverse triangle inequality \eqref{equ:DL:triangle-inequality}, we have
\begin{align*}
\cL(\pi)\leq \cL((T_{\ini},\pi(T_{\ini}));(T_{\out},\pi(T_{\out}))). 
\end{align*}

\begin{definition}
Fix $((T_{\ini},X_{\ini});(T_{\out},X_{\out}))\in\R^4_+$. A \textbf{directed geodesic} from $(T_{\ini},X_{\ini})$ to $(T_{\out},X_{\out})$ is a continuous function $\pi:[T_{\ini},T_{\out}]\to \mathbb{R}$ with $\pi(T_{\ini})=X_{\ini}$, $\pi(T_{\out})=X_{\out}$, and
\begin{align*}
\cL(\pi)={\cL}((T_{\ini},X_{\ini});(T_{\out},X_{\out})).
\end{align*}
\end{definition}
For every fixed pair of endpoints $u\in\R^4_+$, almost surely there is a unique directed geodesic between them \cite[Theorem 12.1]{DOV}.

The following lemma shows that the path length \(\cL(\pi)\) can be recovered from uniform dyadic partitions. This fact will be used in the next section to identify the rate function.

\begin{lemma}\label{lem:DL:dyadic_partition}
Let $T_{\ini}<T_{\out}$ and $\pi:[T_{\ini},T_{\out}]\to\mathbb{R}$ be a continuous function. Set
\[
t^\ell_j= T_{\ini}+j(T_{\out}-T_{\ini})/2^\ell\ \textup{for }0\leq j\leq 2^\ell.
\]
Then 
\[
\cL(\pi)=\lim_{\ell\to\infty} \sum_{j=1}^{2^{\ell}} {\cL}((t^\ell_{j-1},\pi(t^\ell_{j-1}));(t^\ell_j,\pi(t^\ell_j))).
\]
\end{lemma}
\begin{proof}
By the reverse triangle inequality the dyadic sums decrease and are bounded below by $\cL(\pi)$. Approximate any fixed partition by partitions with dyadic points. Their sums converge to the original sum by continuity. Each approximating partition is refined by every sufficiently fine uniform dyadic partition, proving the reverse inequality.
\end{proof}

The following property for the directed landscape is proved in \cite[Corollary 10.7]{DOV}.
\begin{proposition}\label{prop:DL:near-parabola}
There exists a random variable $C_0$ such that
\begin{equation}\label{equ:DL:near_parabola}
\begin{split}
\left|{\cL}((t_1,x_1);(t_2,x_2))+\frac{(x_2-x_1)^2}{t_2-t_1} \right|\leq C_0(1+|x_1|+|x_2|+|t_1|+|t_2|).
\end{split}
\end{equation}
\end{proposition}
\begin{remark}
The exact bound in \cite[Corollary 10.7]{DOV} is
\begin{align*}
\left|{\cL}((t_1,x_1);(t_2,x_2))+\frac{(x_2-x_1)^2}{t_2-t_1} \right|\leq C_0''(t_2-t_1)^{1/3}&\log^{4/3}\left( \frac{2\|((t_1,x_1);(t_2,x_2))\|+4}{t_2-t_1} \right)\\
&\cdot\log^{2/3}(\|(t_1,x_1);(t_2,x_2)\|+2). 
\end{align*}
We deduce \eqref{equ:DL:near_parabola} using
\begin{align*}
 &C_0''(t_2-t_1)^{1/3} \log^{4/3}\left( \frac{2\|(t_1,x_1);(t_2,x_2)\|+4}{t_2-t_1} \right) \cdot\log^{2/3}(\|(t_1,x_1);(t_2,x_2)\|+2)\\
 \leq & C_0'(t_2-t_1)^{1/3}\log^{4/3}_+((t_2-t_1)^{-1})  \log^2(2\|(t_1,x_1);(t_2,x_2)\|+4)\\
 \leq &C_0(1+|x_1|+|x_2|+|t_1|+|t_2|).
\end{align*}
Here $\log_+(x)=  \log(x)\vee 1$. 
\end{remark}
 
\section{General large deviation scheme}\label{sec:scheme}

In this section we give the precise formulation of the directed landscape LDP for random probability measures on the càdlàg paths. 
We then state sufficient conditions under which this large deviation principle holds; these conditions will be verified in the proof of Theorem~\ref{thm:all-polymers:LDP}.
The use of càdlàg paths accommodates discrete and semi-discrete polymer trajectories, although the resulting rate function is finite only on continuous paths.

For $T_{\ini}<T_{\out}$, we denote by $\bD([T_{\ini},T_{\out}],\R)$ the collection of càdlàg functions defined on $[T_{\ini},T_{\out}]$ equipped with the Skorokhod topology. 
We denote by $d_{\Sk}$ the Skorokhod metric
\begin{align*}
d_{\Sk}(\pi,\pi')=\inf_{\lambda}\sup_{t\in [T_{\ini},T_{\out}]}\left(\left|\pi(t)-\pi'(\lambda(t))\right|+\left|\lambda(t)-t \right|\right), 
\end{align*}
where the infimum is taken over all $\lambda$ that are increasing bijections on $[T_{\ini},T_{\out}]$. 
For $u=((T_{\ini},X_{\ini});(T_{\out},X_{\out}))\in\R^4_+$, we denote by $C_u([T_{\ini},T_{\out}],\R)$ the collection of continuous functions $\pi$ defined on $[T_{\ini},T_{\out}]$ with $\pi(T_{\ini})=X_{\ini}$ and $\pi(T_{\out})=X_{\out}$. We define the rate function $I_u$ on $\bD([T_{\ini},T_{\out}],\R)$ by
\begin{align}\label{def:rate_function}
I_u(\pi)=\left\{ \begin{array}{cc}
\cL((T_{\ini},X_{\ini});(T_{\out},X_{\out}))-\cL(\pi), & \textup{if}\ \pi\in C_u([T_{\ini},T_{\out}],\R),\\
\infty, & \textup{otherwise}.  
\end{array} \right.
\end{align}

The following lemmas record basic regularity properties of the directed landscape rate function.

\begin{lemma}\label{lem:DL:rate-function-goodness}
The rate function $I_u$ is good almost surely.
\end{lemma}
\begin{proof}
We first verify that $I_u$ is lower semicontinuous.
The set $C_u([T_{\ini},T_{\out}],\R)$ is closed in the Skorokhod topology, and the induced topology on this set is the uniform topology.
Since $I_u(\pi)=\infty$ for all $\pi\notin C_u([T_{\ini},T_{\out}],\R)$, it suffices to consider
$I_u$ restricted to $C_u([T_{\ini},T_{\out}],\R)$.
On this space, $I_u$ can be written as the supremum of a family of continuous functions,
and is therefore lower semicontinuous.

Next, we show that for every $\alpha>0$ the sublevel set
\[
K_\alpha=\{\pi\in \bD([T_{\ini},T_{\out}],\R): I_u(\pi)\leq \alpha\}
\]
is compact.
By definition, $K_\alpha\subset C_u([T_{\ini},T_{\out}],\R)$.
Lower semicontinuity of $I_u$ implies that $K_\alpha$ is closed.
By the Arzel{\`a}–Ascoli theorem, it therefore suffices to show that there exists $b>0$ such that
\begin{equation}\label{mid:DL:rate-function-good:1}
\sup_{t\in [T_{\ini},T_{\out}]}|\pi(t)|\leq b
\quad\text{for all }\pi\in K_\alpha,
\end{equation}
and that for every $\varepsilon>0$ there exists $\delta>0$ such that
\begin{equation}\label{mid:DL:rate-function-good:2}
\sup_{\substack{t_1,t_2\in [T_{\ini},T_{\out}]\\ |t_1-t_2|\leq\delta}}
|\pi(t_1)-\pi(t_2)|\leq \varepsilon
\quad\text{for all }\pi\in K_\alpha.
\end{equation}

We begin with \eqref{mid:DL:rate-function-good:1}.
Fix $\pi\in K_\alpha$ and $t\in(T_{\ini},T_{\out})$.
By definition of $I_u$,
\begin{align*}
\alpha \ge I_u(\pi)
&= \cL((T_{\ini},X_{\ini});(T_{\out},X_{\out}))-\cL(\pi)\\
&\ge \cL((T_{\ini},X_{\ini});(T_{\out},X_{\out}))
   -\cL((T_{\ini},X_{\ini});(t,\pi(t)))
   -\cL((t,\pi(t));(T_{\out},X_{\out})).
\end{align*}
Applying the near-parabola estimate \eqref{equ:DL:near_parabola} yields a uniform bound on
$|\pi(t)|$, and hence \eqref{mid:DL:rate-function-good:1} follows.

We now turn to \eqref{mid:DL:rate-function-good:2}.
Fix $\pi\in K_\alpha$ and $T_{\ini}<t_1<t_2<T_{\out}$.
Using the same decomposition as above,
\begin{align*}
\alpha \ge I_u(\pi)
\ge\;& \cL((T_{\ini},X_{\ini});(T_{\out},X_{\out}))
-\cL((T_{\ini},X_{\ini});(t_1,\pi(t_1)))\\
&-\cL((t_1,\pi(t_1));(t_2,\pi(t_2)))
-\cL((t_2,\pi(t_2));(T_{\out},X_{\out})).
\end{align*}
Applying \eqref{equ:DL:near_parabola} yields a uniform upper bound on
$\frac{(\pi(t_2)-\pi(t_1))^2}{t_2-t_1}$.
This implies \eqref{mid:DL:rate-function-good:2} and completes the proof.
\end{proof}

Next, we define the central concept of this paper, the directed landscape large deviation principle.
For $w>1$, we use the shorthand
\begin{equation}\label{equ:exp-log-w}
\log_w(x)=\frac{\log x}{\log w},\ 
\exp_w(x)=w^{x}.
\end{equation}
\begin{definition}\label{def:DL-LDP}
Let $u=((T_{\ini},X_{\ini});(T_{\out},X_{\out}))\in\R^4_+$, $\{\bP_{n,u}\}_{n\ge1}$ be a sequence of random probability measures on $\bD([T_{\ini},T_{\out}],\R)$, and $\{w_n\}_{n\geq 1}$ be a sequence with $w_n\to\infty$. We say that $\{\bP_{n,u}\}_{n\geq 1}$ satisfies the \textbf{directed landscape LDP at speed $\log w_n$} if there exists a coupling of $\{\bP_{n,u}\}_{n\geq 1}$ and $\cL$ such that, almost surely, the following conditions hold:
\begin{itemize}
\item for any open set $U\subset \bD([T_{\ini},T_{\out}],\R)$,
\begin{align}\label{equ:LDP:lower-bound}
\liminf_{n\to\infty}\log_{w_n} \bP_{n,u}(\pi\in U)
\geq -\inf_{\pi\in U} I_u(\pi);
\end{align}
\item for any closed set \( F\subset \bD([T_{\ini},T_{\out}],\R)\),
\begin{align}\label{equ:LDP:upper-bound}
\limsup_{n\to\infty}\log_{w_n} \bP_{n,u}(\pi\in F)
\le -\inf_{\pi\in F} I_u(\pi).
\end{align}
\end{itemize}
\end{definition}

The definition above is a quenched LDP formulated under a coupling with the directed landscape. All bounds are required to hold almost surely with respect to this coupling.
Here and below, a coupling preserves the marginal law of each random measure but may change their joint law across $n$.

Let $u=((T_{\ini},X_{\ini});(T_{\out},X_{\out}))\in\R^4_+$, $\{\bP_{n,u}\}_{n\ge1}$ be a sequence of random probability measures on $\bD([T_{\ini},T_{\out}],\R)$, and $\{w_n\}_{n\geq 1}$ be a sequence with $w_n\to\infty$.
We introduce five conditions, labeled \ref{cnd:all-polymer:finite-LDP-lower-bound}--\ref{cnd:all-polymer:initial-location}, which together
imply that $\{\bP_{n,u}\}_{n\geq 1}$ satisfies the directed landscape large deviation principle.

\begin{condition}\label{cnd:all-polymer:finite-LDP-lower-bound}
Fix any $T_{\ini}<t_1<t_2<\dots<t_k<T_{\out}$ and open sets $U_1,U_2,\dots, U_k\subset \mathbb{R}$. It holds that
\begin{equation}\label{equ:all-polymer:finite-LDP-lower-bound}
\begin{split}
&\liminf_{n\to\infty}\log_{w_n}\left(\bP_{n,u}\left( \pi(t_j)\in U_j\ \textup{for }1\leq j\leq k \right)\right)\\
\geq &-{\cL}((T_{\ini},X_{\ini});(T_{\out},X_{\out})) 
+\sup_{x_j\in U_j}\sum_{j=1}^{k+1} {\cL}((t_{j-1},x_{j-1});(t_j,x_j)).
\end{split}
\end{equation}
Here we adopt the convention that $(t_0,x_0)=(T_{\ini},X_{\ini})$ and $(t_{k+1},x_{k+1})=(T_{\out},X_{\out})$.
\end{condition}

\begin{condition}\label{cnd:all-polymer:finite-LDP-upper-bound}
Fix any $T_{\ini}<t_1<t_2<\dots<t_k<T_{\out}$ and compact sets $K_1,K_2,\dots, K_k\subset \mathbb{R}$. It holds that
\begin{equation}\label{equ:all-polymer:finite-LDP-upper-bound}
\begin{split}
&\limsup_{n\to\infty}\log_{w_n}\left(\bP_{n,u}\left( \pi(t_j)\in K_j\ \textup{for }1\leq j\leq k \right)\right)\\
\leq &-{\cL}((T_{\ini},X_{\ini});(T_{\out},X_{\out}))+\sup_{x_j\in K_j}\sum_{j=1}^{k+1} {\cL}((t_{j-1},x_{j-1});(t_j,x_j)).
\end{split}
\end{equation}
Here we adopt the convention that $(t_0,x_0)=(T_{\ini},X_{\ini})$ and $(t_{k+1},x_{k+1})=(T_{\out},X_{\out})$.
\end{condition}

\begin{condition}\label{cnd:all-polymer:sup-bound}
\begin{align}\label{equ:all-polymer:sup-bound}
\limsup_{b\to\infty} \limsup_{n\to\infty}\log_{w_n}\left( \bP_{n,u}\left( \sup_{t\in [T_{\ini},T_{\out}]}|\pi(t)|\geq b \right) \right)= -\infty.
\end{align}
\end{condition}

\begin{condition}\label{cnd:all-polymer:MOC-bound}
For any $\varepsilon>0$, it holds that
\begin{align}\label{equ:all-polymer:MOC-bound}
\limsup_{\delta\to 0+}\limsup_{n\to\infty}\log_{w_n}\left( \bP_{n,u}\left( \sup_{t,t'\in [T_{\ini},T_{\out}], |t-t'|< \delta}|\pi(t)-\pi(t')|\geq \varepsilon \right) \right)= -\infty.
\end{align}
\end{condition}

\begin{condition}\label{cnd:all-polymer:initial-location}
For any $\varepsilon>0$, 
\begin{align}
\limsup_{n\to\infty} \log_{w_n}\left( \bP_{n,u}\left( |\pi(T_{\ini})-X_{\ini}|\geq \varepsilon \right) \right)=&-\infty,\label{equ:all-polymer:initial-location}\\  
\limsup_{n\to\infty} \log_{w_n}\left( \bP_{n,u}\left( |\pi(T_{\out})-X_{\out}|\geq \varepsilon \right) \right)=&-\infty. \label{equ:all-polymer:end-location}
\end{align}
\end{condition}

The following lemma shows that five conditions above imply that the corresponding sequence of polymer measures satisfies the directed landscape LDP.

\begin{lemma}\label{lem:all-polymer:condition-to-LDP}
Let $u=((T_{\ini},X_{\ini});(T_{\out},X_{\out}))\in\R^4_+$ and let $\{\bP_{n,u}\}_{n\geq 1}$ be a sequence of random probability measures on $\bD([T_{\ini},T_{\out}],\R)$. Suppose there is a coupling of $\{\bP_{n,u}\}_{n\geq 1}$ and $\cL$ such that, almost surely, Conditions~\ref{cnd:all-polymer:finite-LDP-lower-bound}--\ref{cnd:all-polymer:initial-location} hold. Then $\bP_{n,u}$ satisfies the directed landscape LDP at speed $\log w_n$.
\end{lemma}

\begin{proof}
\noindent \textbf{Step 1: Finite-Dimensional LDP.} First, we show that finite-dimensional marginals of $\bP_{n,u}$ satisfy an LDP. 
Fix a finite subset $F=\{t_1<t_2<\dots<t_k\}\subset (T_{\ini},T_{\out})$. 
Denote by $\eva_F:\bD([T_{\ini},T_{\out}],\R)\to \R^F$ the evaluation map, and let $\mu^F_{n,u}$ be the pushforward measure of $\bP_{n,u}$. 
Conditions~\ref{cnd:all-polymer:finite-LDP-lower-bound} and
\ref{cnd:all-polymer:finite-LDP-upper-bound} imply that $\{\mu^F_{n,u}\}_{n\ge 1}$ satisfies a weak LDP, with the rate function
\begin{equation}
I_F(x_1,\dots,x_k)
=
{\cL}((T_{\ini},X_{\ini});(T_{\out},X_{\out}))
-\sum_{j=1}^{k+1} {\cL}((t_{j-1},x_{j-1});(t_j,x_j)).
\end{equation}
Here we adopt the convention that $(t_0,x_0)=(T_{\ini},X_{\ini})$ and
$(t_{k+1},x_{k+1})=(T_{\out},X_{\out})$.
For the lower bound take open rectangles contained in the given open set. For the upper bound cover the compact set by finitely many compact rectangles each meeting the set and on each of which $I_F$ oscillates by at most $\varepsilon$. Apply the union bound and let $\varepsilon\downarrow0$.
Condition~\ref{cnd:all-polymer:sup-bound} further implies that $\{\mu^F_{n,u}\}_{n\ge 1}$ is exponentially tight. 
Hence $\{\mu^F_{n,u}\}_{n\ge 1}$ satisfies the full LDP with the rate function $I_F$. Moreover, $I_F$ is a good rate function. See \cite[Lemma 1.2.18]{Dembo-Zeitouni}.

\noindent \textbf{Step 2: Exponential Tightness of $\bP_{n,u}$.} Second, we show that $\bP_{n,u}$ is exponentially tight.
 Condition~\ref{cnd:all-polymer:MOC-bound} provides a uniform modulus-of-continuity
estimate for $\bP_{n,u}$. 
Together with the exponential tightness of the finite-dimensional marginal, we can apply \cite[Theorem 4.1]{Feng-Kurtz} to conclude that $\{\bP_{n,u}\}_{n\ge 1}$ is exponentially tight on $\bD([T_{\ini},T_{\out}],\R)$.

\noindent \textbf{Step 3: Weak LDP for $\bP_{n,u}$.} Third, we show that $\bP_{n,u}$ satisfies a weak LDP and give a formula for the rate function $\tilde{I}$. For $\ell\in\N$, set
\[
t^\ell_j= T_{\ini}+j(T_{\out}-T_{\ini})/2^\ell\ \textup{for }0\leq j\leq 2^\ell.
\] 
Let $\Pi_\ell:\bD([T_{\ini},T_{\out}],\R)\to\bD([T_{\ini},T_{\out}],\R)$ be given by 
\begin{align*}
\Pi_\ell(\pi)(T_{\ini})=X_{\ini},\ \Pi_\ell(\pi)(T_{\out})=X_{\out},
\end{align*}
\begin{align*}
\Pi_\ell(\pi)(t^\ell_j)=\pi(t^\ell_j)\ \textup{for }1\leq j\leq 2^\ell-1,
\end{align*}
and $\Pi_\ell(\pi)$ is linear on $[t^\ell_j,t^\ell_{j+1}]$ for $0\leq j\leq 2^\ell-1$. Denote by $\bP_{n,u}^\ell$ the pushforward measure of $\bP_{n,u}$ under $\Pi_\ell$. It is straightforward to see that $\Pi_\ell$ can be factorized as $\Pi_\ell=\mathrm{PL}_\ell\circ \eva_{F(\ell)}$, where $F(\ell)=\{t^\ell_j\}_{1\leq j\leq 2^{\ell}-1}$. Since $\mathrm{PL}_\ell$ is a continuous function from $\R^{F(\ell)}$ to $\bD([T_{\ini},T_{\out}],\R)$, from the contraction principle \cite[Theorem 4.2.1]{Dembo-Zeitouni}, $\bP^\ell_{n,u}$ satisfies an LDP with a good rate function $I_\ell$. Moreover, $I_\ell(\pi)=\infty$ if $\pi$ is not in the image of $\mathrm{PL}_\ell$. Equivalently, $I_\ell(\pi)=\infty$ if $\pi$ is not a piecewise linear function on $[t^\ell_j,t^\ell_{j+1}]$, $\pi(T_{\ini})=X_{\ini}$, and $\pi(T_{\out})=X_{\out}$. From the injectivity of $\mathrm{PL}_\ell$, for $\pi$ being in the image of $\mathrm{PL}_\ell$, we have 
\begin{align*}
I_{\ell}(\pi)={\cL}((T_{\ini},X_{\ini});(T_{\out},X_{\out})) 
-\sum_{j=1}^{2^{\ell}} {\cL}((t^\ell_{j-1},\pi(t^\ell_{j-1}));(t^\ell_j,\pi(t^\ell_j))).
\end{align*}
Combining Conditions~\ref{cnd:all-polymer:MOC-bound}, \ref{cnd:all-polymer:initial-location}, and that $d_{\Sk}(\pi,\pi')\leq \sup_{t\in [T_{\ini},T_{\out}]}|\pi(t)-\pi'(t)|$, we have
\begin{align}
\limsup_{\ell\to\infty}\limsup_{n\to\infty}\log_{w_n}\bP_{n,u}\left( d_{\Sk}(\pi,\Pi_\ell(\pi))\geq \varepsilon  \right)=-\infty.
\end{align}
This implies $\{\bP^\ell_{n,u}\}_{n,\ell\geq 1}$ is an exponentially good approximation of $\{\bP_{n,u}\}_{n\geq 1}$ \cite[Definition 4.2.14]{Dembo-Zeitouni}. This allows us to apply \cite[Theorem 4.2.16]{Dembo-Zeitouni} to conclude that $\bP_{n,u}$ satisfies a weak LDP. Moreover the rate function is given by
\begin{align}
\tilde{I}(\pi)=\sup_{\delta>0}\liminf_{\ell\to\infty}\inf\{I_\ell(\pi')\, :\, d_{\Sk}(\pi,\pi')<\delta\}.
\end{align}

\noindent \textbf{Step 4: $\tilde{I}=I_u$.} Fourth, we verify that $\tilde{I}=I_u$ given in \eqref{def:rate_function}. Suppose $\pi$ is not continuous, $\pi(T_{\ini})\neq X_{\ini}$, or $\pi(T_{\out})\neq X_{\out}$. Then there exists $\delta>0$ such that the Skorokhod distance from $\pi$ to the image of $\mathrm{PL}_\ell$ is larger than $\delta$ for all $\ell\geq 1$. This implies $\tilde{I}(\pi)=\infty$ and $\tilde{I}$ coincides with $I_u$ in this case. Suppose $\pi\in C_u([T_{\ini},T_{\out}],\R)$. Then for any $\delta>0$, $d_{\Sk}(\pi,\Pi_\ell(\pi))<\delta$ for $\ell$ large enough. Hence 
\begin{align*}
\tilde{I}(\pi)\leq  & \liminf_{\ell\to\infty}I_\ell(\Pi_\ell
(\pi))\\
=  &{\cL}((T_{\ini},X_{\ini});(T_{\out},X_{\out})) 
-\limsup_{\ell\to\infty}\sum_{j=1}^{2^{\ell}} {\cL}((t^\ell_{j-1},\pi(t^\ell_{j-1}));(t^\ell_j,\pi(t^\ell_j)))\\
=&{\cL}((T_{\ini},X_{\ini});(T_{\out},X_{\out}))-\cL(\pi)=I_u(\pi).  
\end{align*} 
Here we used Lemma~\ref{lem:DL:dyadic_partition} in the last equality. Fix $A<I_u(\pi)$. By Lemma~\ref{lem:DL:dyadic_partition}, some dyadic partition has action deficit strictly larger than $A$. By continuity this holds throughout a sufficiently small Skorokhod neighbourhood of $\pi$, and by the reverse triangle inequality for every finer dyadic partition. Thus $\tilde I(\pi)\ge A$. Let $A\uparrow I_u(\pi)$.

Now we conclude the proof. From Step 2 and Step 3, $\bP_{n,u}$ is exponentially tight and satisfies a weak LDP with a rate function $\tilde{I}$. This implies $\bP_{n,u}$ satisfies an LDP with the rate function $\tilde{I}$, and $\tilde{I}$ is a good rate function. See \cite[Lemma 1.2.18]{Dembo-Zeitouni}. In Step 4, we identify $\tilde{I}$ with ${I}_u$. Hence the proof is completed.
\end{proof}

In the continuum model considered below, the large deviation principle can first be verified only along subsequences and under subsequence-dependent couplings.
To upgrade such statements to a full quenched large deviation principle, we introduce a Laplace principle on a Polish space and a Bryc-type lemma based on a countable class of test functions. The proof can be found in the appendix.

\begin{lemma}\label{lem:LDP:Bryc}
Let $\cX$ be a Polish space. 
Then there exists a countable collection of bounded continuous functions, denoted by $\cG$, such that the following holds.

Let $I:\cX\to [0,\infty]$ be a good rate function. Let $\{\bP_n\}_{n\geq 1}$ be a sequence of probability measures on $\cX$. Denote by $\bE_n$ the expectation with respect to $\bP_n$.
Assume that for all $f\in \cG$, it holds that
\begin{align}\label{equ:LDP:Laplace-principle}
\lim_{n\to\infty}\log_{w_n}\bE_n[\exp_{w_n}(-f)]=-\inf_{x\in\cX}(f(x)+I(x)). 
\end{align} 
Then $\{\bP_n\}$ satisfies the LDP with the rate function $I$.
\end{lemma}

\begin{corollary}\label{cor:LDP:upgrade-coupling}
Let $I$ be a random function on $\cX$ such that almost surely $I$ is a good rate function.
Assume that $I$ is determined by a Polish-valued random element with measurable Laplace functionals.
Let $\{\bP_n\}_{n\geq 1}$ be a sequence of random probability measures on $\cX$ such that for any bounded continuous function, $\bE_n[f]$ is a random variable.

Assume that for every subsequence there exists a further subsequence and a coupling under which the corresponding measures satisfy the large deviation principle with rate function $I$ almost surely.

Then there exists a coupling of $\{\bP_n\}_{n\geq 1}$ and $I$ such that, almost surely, $\{\bP_n\}_{n\geq 1}$ satisfies an LDP with the rate function $I$.
\end{corollary} 

\begin{proof}
Let $\cG$ be the collection of bounded continuous functions given in Lemma~\ref{lem:LDP:Bryc}.
Consider the family of random variables
$\{\log_{w_n}\bE_n[\exp_{w_n}(-f)] : f\in\cG\}$.
By assumption and Varadhan’s integral lemma, \cite[Theorem 4.3.1]{Dembo-Zeitouni} for any finite subset $\cG'\subset\cG$,
every subsequence admits a further subsequence along which $\{\log_{w_n}\bE_n[\exp_{w_n}(-f)]\}_{f\in\cG'}$ converges in distribution to $\{-\inf_{x\in \cX}(f(x)+I(x))\}_{f\in\cG'}$. 
This implies $\{\log_{w_n}\bE_n[\exp_{w_n}(-f)]\}_{f\in \cG'}$ converges in distribution to $\{-\inf_{x\in \cX}(f(x)+I(x))\}_{f\in \cG'}$ for any finite subset $\cG'\subset\cG$. The vectors take values in the compact metrizable space $\prod_{f\in\cG}[-\|f\|_\infty,\|f\|_\infty]$. Thus finite-dimensional convergence implies convergence in distribution.
After coupling the vectors to converge almost surely by Skorokhod representation, sample the random measures and the random element defining $I$ from their respective regular conditional distributions given these vectors. In our application this random element is $\cL$.
Moreover, $\log_{w_n}\bE_n[\exp_{w_n}(-f)]$ converges to $-\inf_{x\in \cX}(f(x)+I(x))$ for all $f\in \cG$ almost surely.
Applying Lemma~\ref{lem:LDP:Bryc}, we conclude that $\{\bP_n\}$ satisfies the LDP with rate function $I$ almost surely.
\end{proof}

\section{Discrete polymer}\label{sec:discrete-polymer}
In this section we verify the abstract large deviation criterion of Section~\ref{sec:scheme} for the discrete directed polymer.
We first define the model and its KPZ scaling in Section~\ref{sec:discrete-polymer:setup}, 
then construct the associated scaled polymer measure in Section~ \ref{sec:discrete-polymer:polymer-measure}. 
The proof of the LDP is reduced to checking Conditions~\ref{cnd:all-polymer:finite-LDP-lower-bound}--\ref{cnd:all-polymer:initial-location}, which is done in Section~\ref{sec:discrete-polymer:proof}.

\subsection{Discrete polymer and KPZ scaling}\label{sec:discrete-polymer:setup}
We begin by introducing the discrete directed polymer model.
A \textbf{discrete directed path} is a sequence $\gamma=\{(i_1,j_1), (i_2,j_2),\dots, (i_k,j_k)\}$ in $\Z^2$ such that, for $1\leq \ell\leq k-1$,
\[
(i_{\ell+1},j_{\ell+1})-(i_{\ell},j_{\ell})=(1,0)\ \textup{or}\ (0,1).
\]
We say $\gamma$ is a discrete directed path from $(i_1,j_1)$ to $(i_k,j_k)$ to emphasize its endpoints. Given $(i_{\ini},j_{\ini}), (i_{\out},j_{\out})\in \Z^2$ with $i_{\ini}\leq i_{\out}$ and $j_{\ini}\leq j_{\out}$, we denote by $ \cP_{\sfd}((i_{\ini},j_{\ini})\ar (i_{\out},j_{\out}))$ the collection of discrete directed paths from $(i_{\ini},j_{\ini})$ to $(i_{\out},j_{\out})$.

Let $\{w_{i,j}\}_{i,j\in\Z}$ be positive i.i.d.\ random variables.
For $i_1\leq i_2$ and $j_1\leq j_2$, define the free energy by
\begin{equation}
H^{\sfd}((i_1,j_1);(i_2,j_2))
=
\log\sum_{\gamma\in\cP_{\sfd} ((i_1,j_1)\ar (i_2,j_2) )}
\prod_{(i,j)\in\gamma} w_{i,j}.
\end{equation}
If $i_1> i_2$ or $j_1>j_2$, we assign
\[
H^{\sfd}((i_1,j_1);(i_2,j_2))=-\infty .
\]
The polymer free energy satisfies the following Chapman-Kolmogorov property:
for all $j_1\leq j_2<j_3$,
\begin{equation}\label{equ:discrete-polymer:metric-composition-prescale}
\exp\!\left( H^{\sfd}((i_1,j_1);(i_3,j_3))\right)
=
\sum_{i_2\in\Z}
\exp\!\left(
H^{\sfd}((i_1,j_1);(i_2,j_2))
+
H^{\sfd}((i_2,j_2+1);(i_3,j_3))
\right).
\end{equation}

Next, we introduce the $1:2:3$ KPZ scaling. 
Fix constants $a_1,a_2,a_3>0$ and $a_4,a_5\in\mathbb{R}$.
Define the rescaled lattice
\[
\Lambda^{\sfd}_n
=
\big\{(s,z)\in\mathbb{R}^2:\ s\in n^{-1}\Z,\ z\in a_2^{-1}n^{-2/3}\Z\big\}.
\]
Throughout this section, we use $(t,x)$ to denote continuum spacetime points and $(s,z)$ to denote discrete spacetime points on $\Lambda^{\sfd}_n$.

We define the scaling map $\Phi_n^{\sfd}:\Lambda^{\sfd}_n\to\Z^2$ by
\begin{equation}
\Phi_n^{\sfd}(s,z)=(a_2n^{2/3}z+\lfloor a_3ns \rfloor,ns ).
\end{equation}
For $(s_1,z_1),(s_2,z_2)\in\Lambda^{\sfd}_n$ with $s_1\le s_2$, we define the rescaled free energy by
\begin{equation}
\begin{split}
\cL^{\sfd}_n((s_1,z_1);(s_2,z_2))=&a_1 n^{-1/3}H^{\sfd}(\Phi_n^{\sfd}(s_1,z_1);\Phi_n^{\sfd}(s_2,z_2) ) +a_4 n^{1/3}(z_2-z_1)+a_5 n^{2/3}(s_2-s_1)\\
&+n^{-1/3}(a_5+a_2^{-1}a_4\lfloor a_3 ns_2\rfloor -a_2^{-1}a_4\lfloor a_3 ns_2+a_3\rfloor ).
\end{split}
\end{equation}
The final term above is a correction of order $n^{-1/3}$.
Its purpose is to simplify the scaled Chapman--Kolmogorov identity \eqref{equ:discrete-polymer:metric-composition} below.

For $(s,z)\in\Lambda^{\sfd}_n$, we define the rightward and upward shifts
$(s,z)^{\to}_n,(s,z)^{\uparrow}_n\in\Lambda^{\sfd}_n$ by
\begin{equation}
\begin{split}
\Phi^{\sfd}_n((s,z)^{\to}_n)=&\Phi^{\sfd}_n(s,z)+(1,0),\\ \Phi^{\sfd}_n((s,z)^{\uparrow}_n)=&\Phi^{\sfd}_n(s,z)+(0,1).  
\end{split}
\end{equation}
Explicitly,
\begin{equation}
\begin{split}
(s,z)_n^{\to}=&\left(s,z+a_2^{-1}n^{-2/3}\right),\\
(s,z)_n^{\uparrow} =&\left(s+n^{-1},
z+ a_2^{-1}n^{-2/3}
(\lfloor a_3ns\rfloor-\lfloor a_3ns+a_3\rfloor)\right).
\end{split}
\end{equation}

With this notation, \eqref{equ:discrete-polymer:metric-composition-prescale} can be rewritten in scaled form as
\begin{equation}\label{equ:discrete-polymer:metric-composition}
\exp_{w_n}\!\left(\cL_n^{\sfd}\big((s_1,z_1);(s_3,z_3))\right)
=
\sum_{z_2\in a_2^{-1}n^{-2/3}\Z}
\exp_{w_n}\!\left(
\cL_n^{\sfd}((s_1,z_1);(s_2,z_2))
+
\cL_n^{\sfd}((s_2,z_2)^{\uparrow}_n;(s_3,z_3))
\right),
\end{equation}
where $w_n=e^{a_1^{-1}n^{1/3}}$ and $\exp_{w_n}$ is defined in  \eqref{equ:exp-log-w}.

\subsection{Scaled polymer measure}\label{sec:discrete-polymer:polymer-measure}

Since the lattice $\Lambda^{\sfd}_n$ is discrete, a rounding convention is required to associate a continuum spacetime point with a point of $\Lambda^{\sfd}_n$. We begin by fixing this convention.

\paragraph{Rounding setup.}

For each fixed $u$ we work with $n$ sufficiently large that $m\ge2$ and the rounded endpoints admit a positive partition function. The finitely many remaining measures may be defined arbitrarily.

Fix $u=((T_{\ini},X_{\ini});(T_{\out},X_{\out}))\in\R^4_+$ and $n\in\N$.
Set
\[
m=\lfloor nT_{\out}\rfloor-\lfloor nT_{\ini}\rfloor,
\qquad
\bs_j = n^{-1}\lfloor nT_{\ini}\rfloor + jn^{-1},
\quad 0\le j\le m .
\]
We further denote the temporal endpoints by
\[
\bs_{\ini}:=\bs_0,
\qquad
\bs_{\out}:=\bs_{m} .
\]
The corresponding rounded spatial endpoints are defined by
\[
\bz_{\ini}:=a_2^{-1}n^{-2/3}\lfloor a_2n^{2/3}X_{\ini}\rfloor,
\qquad
\bz_{\out}:=a_2^{-1}n^{-2/3}\lfloor a_2n^{2/3}X_{\out}\rfloor .
\]
Throughout this section, the quantities $\bs_j$, $\bs_{\ini}$, $\bs_{\out}$, $\bz_{\ini}$, and $\bz_{\out}$ are regarded as fixed once $u$ and $n$ are fixed. 
When necessary, we write $\bs_{n,j}$, $\bs_{n,\ini}$, $\bs_{n,\out}$, $\bz_{n,\ini}$, and $\bz_{n,\out}$ to emphasize their dependence on $n$.

\begin{figure}[ht]      
    \centering          
    \includegraphics[width=0.8\textwidth]{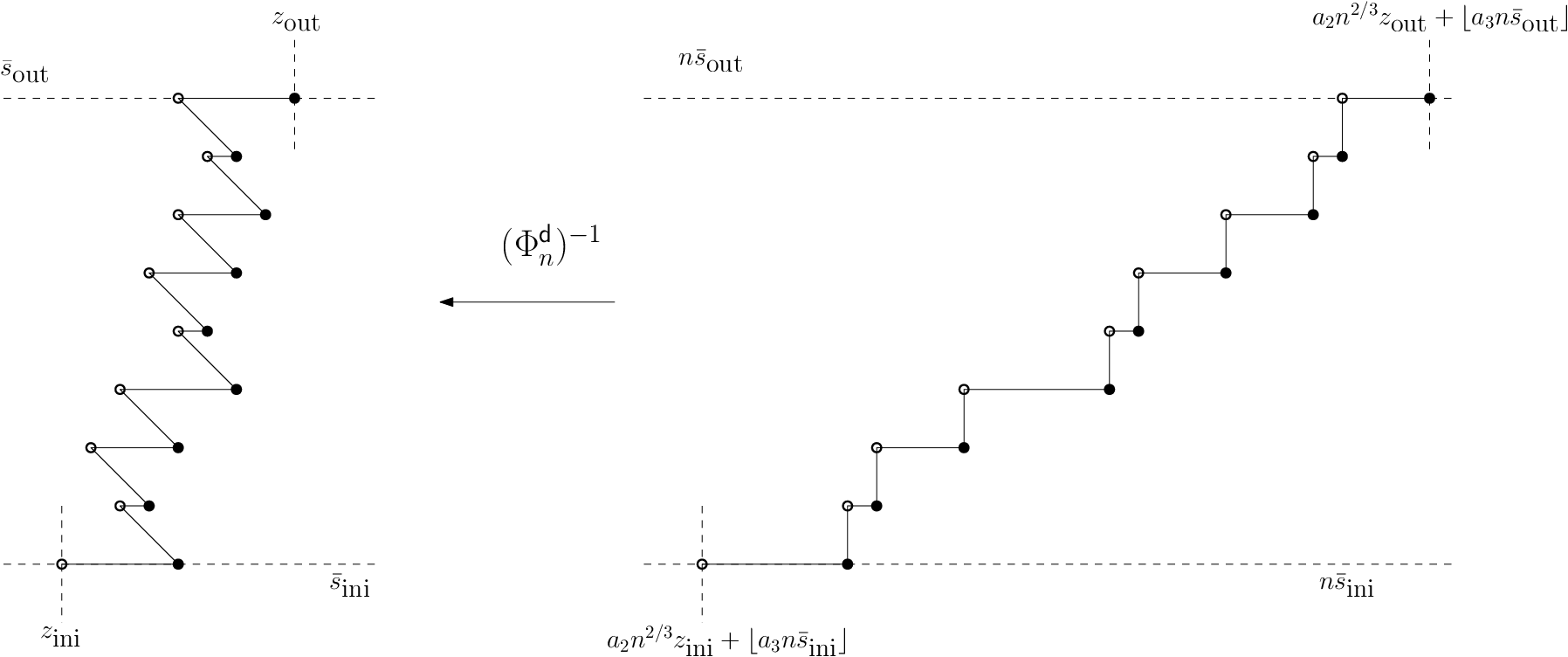} 
    \caption{Illustration of the path space $\bD^{\sfd}_{n}([T_{\ini},T_{\out}],\R)$.  
The left-hand picture shows a scaled càdlàg path, and the right-hand picture is the associated directed path on $\Z^2$.
Open circles represent left limits and filled circles
represent path values at the jump times.}            
    \label{fig:discrete-polymer:path-space}                                 
\end{figure}

The following path space is designed to describe the scaled images of discrete directed paths under $(\Phi_n^{\sfd})^{-1}$. 
As illustrated in Figure~\ref{fig:discrete-polymer:path-space}, the resulting paths are piecewise linear between consecutive lattice times and may have jumps at the times $\bs_j$.
 
\begin{definition}\label{def:discrete-polymer:path-space}
Fix $T_{\ini}<T_{\out}$ and $n\in\mathbb{N}$.
Let $\bs_{\ini}$, $\bs_{\out}$, $\bs_j$ and $m$ be given by the rounding setup. We define $\bD^{\sfd}_{n}([T_{\ini},T_{\out}],\R)\subset\bD([T_{\ini},T_{\out}],\R)$
to be the collection of paths $\pi$ such that
\begin{itemize}
\item $\pi$ is linear on the intervals $[T_{\ini},\bs_1)$, $[\bs_{m-1},T_{\out})$, and $[\bs_{j-1},\bs_j)$ for $2\le j\le m-1$;
\item $\pi(T_{\ini})$, $\pi(T_{\out})$, and $\pi(\bs_j)$ for $1\leq j\leq m-1$ all belong to $a_2^{-1}n^{-2/3}\Z$;
\item $\pi(\bs_1-)$ is determined by
\[
(\bs_1,\pi(\bs_1-))=(\bs_{\ini},\pi(T_{\ini}))^{\uparrow}_n;
\]
$\pi(T_{\out}-)$ is determined by
\[
(\bs_{\out},\pi(T_{\out}-))=(\bs_{m-1},\pi(\bs_{m-1}))^{\uparrow}_n;
\]
for $2\le j\le m-1$, $\pi(\bs_j-)$ is determined by
\[
(\bs_j,\pi(\bs_j-))=(\bs_{j-1},\pi(\bs_{j-1}))^{\uparrow}_n .
\]
\end{itemize}
\end{definition}

\begin{remark}\label{rmk:discrete-polymer:path-space}
A path $\pi\in\bD^{\sfd}_{n}([T_{\ini},T_{\out}],\R)$ is uniquely determined by the values $\pi(T_{\ini})$, $\pi(T_{\out})$, and $\pi(\bs_j)$ for $1\le j\le m-1$.  
The definition above differs slightly from the literal image of a discrete
directed path under $(\Phi_n^{\sfd})^{-1}$ in two ways. First, since
$T_{\ini}$ and $T_{\out}$ need not belong to $n^{-1}\mathbb Z$, the initial
and terminal intervals require the endpoint corrections. 
Second, the directedness constraint is not imposed in the definition of
$\bD^{\sfd}_{n}([T_{\ini},T_{\out}],\mathbb R)$ itself. Instead, paths that
violate the directedness constraint are assigned zero probability under the
polymer measure defined below.
\end{remark}

\begin{definition}[polymer measure]\label{def:discrete-polymer-measure}
Fix $u=((T_{\ini},X_{\ini});(T_{\out},X_{\out}))\in\mathbb{R}^4_+$ and $n\in\mathbb{N}$. 
Let $\bs_{\ini}$, $\bs_{\out}$, $\bs_j$, $m$, $\bz_{\ini}$, and $\bz_{\out}$ be given by the rounding setup.

The polymer measure $\bP^{\sfd}_{n,u}$ is the probability measure on
$\bD^{\sfd}_{n}([T_{\ini},T_{\out}],\R)$ defined by
\[
\bP^{\sfd}_{n,u}(\pi(T_{\out})=\bz_{\out})=1,
\]
and, for $z_j\in a_2^{-1}n^{-2/3}\Z$, $0\leq j\leq m-1$,
\begin{align*}
&\bP^{\sfd}_{n,u}(\pi(T_{\ini})=z_0,\ \pi(\bs_j)=z_j,\ 1\leq j\leq m-1)\\
=&
\exp_{w_n}\bigg( -\cL_n^{\sfd}((\bs_{\ini},\bz_{\ini});(\bs_{\out},\bz_{\out})) +\cL_n^{\sfd}((\bs_{\ini},\bz_{\ini});(\bs_0,z_0))\\
&\qquad\qquad\qquad+\cL_n^{\sfd}((\bs_{m-1},z_{m-1})^{\uparrow}_n;(\bs_{\out},\bz_{\out}))+\sum_{j=1}^{m-1}
\cL_n^{\sfd}((\bs_{j-1},z_{j-1})^{\uparrow}_n;(\bs_j,z_j))
\bigg).
\end{align*}
By iterating \eqref{equ:discrete-polymer:metric-composition}, one checks that $\bP^{\sfd}_{n,u}$ defines a probability measure on $\bD^{\sfd}_{n}([T_{\ini},T_{\out}],\R)$. Moreover, any path $\pi$ whose image under $\Phi^{\sfd}_n$ is not a discrete directed path is assigned zero probability, since in this case at least one of $\cL^{\sfd}_n$ in the definition equals $-\infty$.
\end{definition}
Set $d_n(s)=\lfloor a_3ns+a_3\rfloor-\lfloor a_3ns\rfloor$ and $e_n(s)=n^{-1/3}[(a_4/a_2)(1+d_n(s))-a_5]$.
In crossing events we set $\pi(T_{\ini}-)=\bz_{\ini}$.

\begin{lemma}\label{lem:discrete-polymer:pass-through-pt}
Fix $u=((T_{\ini},X_{\ini});(T_{\out},X_{\out}))\in\mathbb{R}^4_+$ and $n\in\mathbb{N}$. Let $\bs_{\ini}$, $\bs_{\out}$, $\bs_j$, $m$, $\bz_{\ini}$, and $\bz_{\out}$ be given by the rounding setup. Then the following identities hold.

For any $z\in a_2^{-1}n^{-2/3}\Z$,
\begin{align*}
\bP^{\sfd}_{n,u}(\pi(T_{\ini})=z)=\exp_{w_n}\left( -\cL_n^{\sfd}( (\bs_{\ini},\bz_{\ini});(\bs_{\out},\bz_{\out}) )+\cL_n^{\sfd}( (\bs_{\ini},\bz_{\ini});(\bs_{\ini},z) )+\cL_n^{\sfd}( (\bs_{\ini},z)_n^{\uparrow};(\bs_{\out},\bz_{\out}) ) \right).
\end{align*}

For any $s\in (\bs_{\ini},\bs_{\out})\cap n^{-1}\Z$ and $z\in a_2^{-1}n^{-2/3}\Z$,
\begin{align*}
\bP^{\sfd}_{n,u}(\pi(s)=z)=\exp_{w_n}\left( -\cL_n^{\sfd}( (\bs_{\ini},\bz_{\ini});(\bs_{\out},\bz_{\out}) )+\cL_n^{\sfd}( (\bs_{\ini},\bz_{\ini});(s,z) )+\cL_n^{\sfd}( (s,z)_n^{\uparrow};(\bs_{\out},\bz_{\out}) ) \right).
\end{align*}

For any $z\in a_2^{-1}n^{-2/3}\Z$,
\begin{align*}
&\bP^{\sfd}_{n,u}(\bz_{\ini}\leq z<\pi(T_{\ini}))\\
=&\exp_{w_n}\left( -\cL_n^{\sfd}( (\bs_{\ini},\bz_{\ini});(\bs_{\out},\bz_{\out}) )+\cL_n^{\sfd}( (\bs_{\ini},\bz_{\ini});(\bs_{\ini},z) )+\cL_n^{\sfd}( (\bs_{\ini},z)_n^{\to};(\bs_{\out},\bz_{\out}) )+e_n(\bs_{\ini}) \right).
\end{align*}

For any $s\in (\bs_{\ini},\bs_{\out})\cap n^{-1}\Z$ and $z\in a_2^{-1}n^{-2/3}\Z$,
\begin{align*}
&\bP^{\sfd}_{n,u}(\pi(s-)\leq z<\pi(s))\\
=&\exp_{w_n}\left( -\cL_n^{\sfd}( (\bs_{\ini},\bz_{\ini});(\bs_{\out},\bz_{\out}) )+\cL_n^{\sfd}( (\bs_{\ini},\bz_{\ini});(s,z) )+\cL_n^{\sfd}( (s,z)_n^{\to};(\bs_{\out},\bz_{\out}) )+e_n(s) \right).
\end{align*}
\end{lemma}
\begin{proof}
The first two identities are direct consequences of
Definition~\ref{def:discrete-polymer-measure} and the metric composition
identity \eqref{equ:discrete-polymer:metric-composition}.

We prove the last identity. For fixed
$z<z'$ in $a_2^{-1}n^{-2/3}\Z$, we have
\begin{align*}
&\bP^{\sfd}_{n,u}\bigl(\pi(s-)\leq z<\pi(s)=z'\bigr)\\
=&\exp_{w_n}\bigg(
-\cL_n^{\sfd}\bigl((\bs_{\ini},\bz_{\ini});(\bs_{\out},\bz_{\out})\bigr)
+\cL_n^{\sfd}\bigl((\bs_{\ini},\bz_{\ini});(s,z)\bigr)
+\cL_n^{\sfd}\bigl((s,z)_n^{\to};(s,z')\bigr)\\
&\qquad+\cL_n^{\sfd}\bigl((s,z')_n^{\uparrow};(\bs_{\out},\bz_{\out})\bigr)
+e_n(s)\bigg).
\end{align*}
Summing over all $z'>z$ and applying
\eqref{equ:discrete-polymer:metric-composition} gives the desired identity.
The third identity is proved in the same way, with $s=\bs_{\ini}$.
\end{proof}
\subsection{Proof of Theorem~\ref{thm:all-polymers:LDP} for discrete polymers}\label{sec:discrete-polymer:proof} 
In this subsection, we prove Theorem~\ref{thm:all-polymers:LDP} for discrete polymers.
Throughout, we assume that the sequence $\{\cL_n^{\sfd}\}_{n\ge1}$ converges in distribution to the directed landscape $\cL$ as random variables in $C(\R^4_+,\R)$. 
This implies there exists a coupling of $\{\cL_n^{\sfd}\}_{n=1}^\infty$ and ${\cL}$ such that almost surely
\begin{equation}\label{equ:discrete-polymer:compact-convergence}
\textup{for any compact set }K\subset\mathbb{R}^4_+,\ \cL_n^{\sfd}\ \textup{converges uniformly to }{\cL}\ \textup{on}\ K.
\end{equation}
Let $\Omega_0$ be the event that:
\begin{enumerate}
\item[(i)] $\cL_n^{\sfd}\to\cL$ uniformly on compact subsets of $\R^4_+$
as in \eqref{equ:discrete-polymer:compact-convergence};
\item[(ii)] $\cL$ satisfies the near-parabola bound \eqref{equ:DL:near_parabola}.
\end{enumerate}
By the preceding discussion and Proposition~\ref{prop:DL:near-parabola}, the event $\Omega_0$ has probability one.

In view of Lemma~\ref{lem:all-polymer:condition-to-LDP}, it therefore suffices to verify that
Conditions~\ref{cnd:all-polymer:finite-LDP-lower-bound}--\ref{cnd:all-polymer:initial-location}
are satisfied on $\Omega_0$.
For the remainder of this subsection, we fix an element $\omega\in\Omega_0$ and regard
$\cL$ and $\cL_n^{\sfd}$ as deterministic functions.

\subsubsection{Condition \ref{cnd:all-polymer:finite-LDP-lower-bound}}
\begin{proposition}\label{prop:discrete-polymer:finite-LDP-lower-bound}
On the event $\Omega_0$, for any $u=( (T_{\ini},X_{\ini});(T_{\out},X_{\out}) )\in\R^4_+$, the discrete polymer measure $\bP^{\sfd}_{n,u}$ satisfies Condition \ref{cnd:all-polymer:finite-LDP-lower-bound}.
\end{proposition}

\begin{proof}
Fix $T_{\ini}<t_1<t_2<\dots<t_k<T_{\out}$ and fix open sets $U_1,U_2,\dots, U_k\subset\R$. It suffices to show that for any $x_j\in U_j$, $1\leq j\leq k$, we have
\begin{align*}
&\liminf_{n\to\infty}\log_{w_n}\left(\bP^{\sfd}_{n,u}\left( \pi(t_j)\in U_j\ \textup{for }1\leq j\leq k \right)\right) 
\geq  -{\cL}((T_{\ini},X_{\ini});(T_{\out},X_{\out})) 
+\sum_{j=1}^{k+1} {\cL}((t_{j-1},x_{j-1});(t_j,x_j)).
\end{align*}
Here we adopt the convention that $(t_0,x_0)=(T_{\ini},X_{\ini})$ and $(t_{k+1},x_{k+1})=(T_{\out},X_{\out})$.
Fix $x_j\in U_j$. 
Define the rounded times and spatial locations by $s_{n,j}= n^{-1}\lfloor nt_j\rfloor$ and $z_{n,j}=a_2^{-1}n^{-2/3}\lfloor a_2n^{2/3}x_j \rfloor$. 
Let $\bs_{n,\ini}$, $\bs_{n,\out}$, $\bz_{n,\ini}$, and $\bz_{n,\out}$ be given by the rounding setup. From the definition of $\bD^{\sfd}_{n}([T_{\ini},T_{\out}],\R)$, for $n$ sufficiently large,
\begin{align*}
&\left\{ \pi\in\bD^{\sfd}_{n}([T_{\ini},T_{\out}],\R)\, :\,  \pi(s_{n,j})=z_{n,j}\ \textup{for }1\leq j\leq k\right\}\\
\subset&\left\{ \pi\in\bD^{\sfd}_{n}([T_{\ini},T_{\out}],\R)\, :\,  \pi(t_j)\in U_j\ \textup{for }1\leq j\leq k\right\}.
\end{align*}
Consequently,
\begin{align*}
&\bP^{\sfd}_{n,u}\left(\pi(t_j)\in U_j\ \textup{for }1\leq j\leq k\right)\\
\geq &\bP^{\sfd}_{n,u}\left(\pi(s_{n,j})=z_{n,j}\ \textup{for }1\leq j\leq k\right)\\
=& \exp_{w_n}\bigg(-\cL^{\sfd}_n( (\bs_{n,\ini}, \bz_{n,\ini});(\bs_{n,\out}, \bz_{n,\out}) )+\cL^{\sfd}_n( (\bs_{n,\ini}, \bz_{n,\ini});(s_{n,1}, z_{n,1}) )\\
&+\cL^{\sfd}_n( (s_{n,k}, z_{n,k})^{\uparrow}_n;(\bs_{n,\out}, \bz_{n,\out}) )+\sum_{j=1}^{k-1}\cL^{\sfd}_n( (s_{n,j}, z_{n,j})^{\uparrow}_n;(s_{n,j+1}, z_{n,j+1}) )\bigg).
\end{align*}
Taking $\log_{w_n}$ and letting $n\to\infty$, the desired inequality follows from the uniform convergence \eqref{equ:discrete-polymer:compact-convergence}.
\end{proof}

\subsubsection{Condition \ref{cnd:all-polymer:finite-LDP-upper-bound}}
\begin{proposition}\label{prop:discrete-polymer:finite-LDP-upper-bound}
On the event $\Omega_0$, for any $u=( (T_{\ini},X_{\ini});(T_{\out},X_{\out}) )\in\R^4_+$, the discrete polymer measure $\bP^{\sfd}_{n,u}$ satisfies Condition \ref{cnd:all-polymer:finite-LDP-upper-bound}.
\end{proposition}
\begin{proof}
Let $\bs_{n,\ini}$, $\bs_{n,\out}$, $\bz_{n,\ini}$, and $\bz_{n,\out}$ be given by the rounding setup.  Set $s_{n,j}=n^{-1}\lfloor nt_j  \rfloor$.
Let $K^\varepsilon=\{x: \textup{dist}(x,K)\leq \varepsilon\}$.
It is straightforward to check that, for $n$ large enough,
\begin{align*}
\left\{ \pi\in\bD^{\sfd}_{n}([T_{\ini},T_{\out}],\R)\, :\,  \pi(t_j)\in K_j\ \textup{for }1\leq j\leq k\right\}\subset \left\{ \pi\in\bD^{\sfd}_{n}([T_{\ini},T_{\out}],\R)\, :\,  \pi(s_{n,j})\in K_{j}^\varepsilon\ \textup{for }1\leq j\leq k\right\}.
\end{align*}
Consequently,
\begin{align*}
&\bP^{\sfd}_{n,u}\left(\pi(t_j)\in K_j\ \textup{for }1\leq j\leq k\right)\\
\leq &\bP^{\sfd}_{n,u}\left(\pi(s_{n,j})\in K_j^{\varepsilon}\ \textup{for }1\leq j\leq k\right)\\
\leq & \max_{z_j\in K_j^\varepsilon\cap a_2^{-1}n^{-2/3}\Z} \exp_{w_n}\bigg(-\cL^{\sfd}_n( (\bs_{n,\ini}, \bz_{n,\ini});(\bs_{n,\out}, \bz_{n,\out}) )+\cL^{\sfd}_n( (\bs_{n,\ini}, \bz_{n,\ini});(s_{n,1}, z_{1}) )\\
&+\cL^{\sfd}_n( (s_{n,k}, z_{k})^{\uparrow}_n;(\bs_{n,\out}, \bz_{n,\out}) )+\sum_{j=1}^{k-1}\cL^{\sfd}_n( (s_{n,j}, z_{j})^{\uparrow}_n;(s_{n,j+1}, z_{j+1}) )\bigg)\times\prod_{j=1}^k |K_j^\varepsilon\cap a_2^{-1}n^{-2/3}\Z|.
\end{align*}
Taking $\log_{w_n}$, letting $n\to\infty$, and using the uniform convergence \eqref{equ:discrete-polymer:compact-convergence}, we obtain
\begin{align*}
&\limsup_{n\to\infty}\log_{w_n}\bP^{\sfd}_{n,u}\left(\pi(t_j)\in K_j\ \textup{for }1\leq j\leq k\right)\\
\leq &-{\cL}((T_{\ini},X_{\ini});(T_{\out},X_{\out}))+\sup_{x_j\in K^{\varepsilon}_j}\sum_{j=1}^{k+1} {\cL}((t_{j-1},x_{j-1});(t_j,x_j)). 
\end{align*}
Here we adopt the convention that $(t_0,x_0)=(T_{\ini},X_{\ini})$ and $(t_{k+1},x_{k+1})=(T_{\out},X_{\out})$.
Letting $\varepsilon\to 0$ yields the desired inequality.
\end{proof}

\subsubsection{Condition \ref{cnd:all-polymer:sup-bound}}
\begin{proposition}\label{prop:discrete-polymer:sup-bound}
On the event $\Omega_0$, for any $u=( (T_{\ini},X_{\ini});(T_{\out},X_{\out}) )\in\R^4_+$, the discrete polymer measure $\bP^{\sfd}_{n,u}$ satisfies Condition \ref{cnd:all-polymer:sup-bound}.
\end{proposition}

To verify Condition~\ref{cnd:all-polymer:sup-bound}, we need the following auxiliary lemma.
This lemma provides a uniform exponential bound controlling deviations of the polymer path away from its endpoints.
It formalizes the simple observation that, by the near-parabola
bound \eqref{equ:DL:near_parabola}, paths that deviate far from their endpoints
pay a large quadratic cost.

\begin{lemma}\label{lem:discrete-polymer:away-from-endpoint}
Fix $M,b,\tau>0$. There exist constants $C_1=C_1(M)$, $n_0=n_0(M,b,\tau)$, and a sequence $\varepsilon_n=\varepsilon_n(M,b,\tau)$ with $\varepsilon_n\to 0$ as $n\to \infty$ such that the following statement holds. Given $n\geq n_0$ and $u=((T_{\ini},X_{\ini});(T_{\out},X_{\out}))\in\mathbb{R}^4_+$ that satisfies $|T_{\ini}|,|T_{\out}|,|X_{\ini}|,|X_{\out}|\leq M$, $T_{\out}-T_{\ini}\geq \tau$, and $|X_{\out}-X_{\ini}|\leq b$, we have
\begin{align}\label{equ:discrete-polymer:away-from-endpoint}
\log_{w_n}\bP^{\sfd}_{n,u}\left(\sup_{t\in [T_{\ini},T_{\out}]}|\pi(t)-X_{\ini}|\geq 8b\right)\leq -\frac{2b^2}{ T_{\out}-T_{\ini}}+C_1(b+1)+\varepsilon_n.
\end{align}
\end{lemma}
\begin{proof}
Fix $M,b,\tau>0$ and let
$u=((T_{\ini},X_{\ini});(T_{\out},X_{\out}))$ satisfy the stated assumptions.
Let $\bs_{\ini}$, $\bs_{\out}$, $\bz_{\ini}$, and $\bz_{\out}$ be given as in the rounding setup and set $\bar{u}=((\bs_{\ini},\bz_{\ini});(\bs_{\out},\bz_{\out}))$. 
Then for $n$ large enough, depending on $M,b,\tau$, it holds that
\begin{align*}
|\bs_{\ini}|, |\bs_{\out}|, |\bz_{\ini}|, |\bz_{\out}|\leq 2M,\ 
\bs_{\out}-\bs_{\ini}\geq 2^{-1}\tau,\ \textup{and } |\bz_{\ini}-\bz_{\out}|\leq 2b.
\end{align*}
It therefore suffices to show that, under these conditions,
\begin{align}\label{mid:ds:away-from-endpoint:1}
\log_{w_n}\bP_{n,\bar{u}}^{\sfd}\left(\sup_{s\in [\bs_{\ini},\bs_{\out})\cap n^{-1}\Z}|\pi(s)-\bz_{\ini}|\geq 6b\right)\leq -\frac{3b^2}{ \bs_{\out}-\bs_{\ini}}+C_1(b+1)+\varepsilon_n.
\end{align}

From \eqref{equ:DL:near_parabola}, there exists $C_1=C_1(M)$ such that for any $((t_1,x_1);(t_2,x_2))\in\mathbb{R}^4_+$ with $|t_i|\leq 18M+1$ and $|x_i|\leq 2M+7b+1$, we have
\begin{equation}\label{mid:ds:away-from-endpoint:2}
\left|{\cL}((t_1,x_1);(t_2,x_2))+\frac{(x_2-x_1)^2}{t_2-t_1}\right|\leq \frac{1}{4} C_1(b+1).
\end{equation}
Set $p_{\ini} =(\bs_{\ini}, \bz_{\ini})$, $p_{\out}=(\bs_{\out},\bz_{\out})$, and
\begin{align*}
S=&\{(t,x)\, |\, t\in [\bs_{\ini},\bs_{\out}), 6b\leq |x-\bz_{\ini}|\leq 7b\}.
\end{align*}
For $n$ sufficiently large,
\begin{align*}
\bP_{n,\bar{u}}^{\sfd}\left(\sup_{s\in [\bs_{\ini},\bs_{\out})\cap n^{-1}\Z}|\pi(s)-\bz_{\ini}|\geq 6b\right)\leq 
\bP_{n,\bar{u}}^{\sfd} \left(\pi(s-)\leq z\leq \pi(s)\ \textup{for some } (s,z)\in \Lambda_n^{\sfd}\cap S \right).
\end{align*}
For $r=(s,z)$ put $e_n^\to(s)=e_n(s)$ and $e_n^\uparrow(s)=0$. By Lemma~\ref{lem:discrete-polymer:pass-through-pt}, $\cL_n^{\sfd}(p;r)+\cL_n^{\sfd}(r_n^\ast;q)+e_n^\ast(s)\le\cL_n^{\sfd}(p;q)$. We absorb the resulting uniform $O(n^{-1/3})$ errors in $\varepsilon_n$.
Using Lemma~\ref{lem:discrete-polymer:pass-through-pt}, we obtain
\begin{align*}
&\bP_{n,\bar{u}}^{\sfd}\left(\sup_{s\in [\bs_{\ini},\bs_{\out})\cap n^{-1}\Z}|\pi(s)-\bz_{\ini}|\geq 6b\right)\\
 \leq & \sum_{(s,z)\in\Lambda_n^{\sfd}\cap S} \bigl[\,\exp_{w_n}(- \cL_n^{\sfd}(p_{\ini};p_{\out})+\cL_n^{\sfd}(p_{\ini};(s,z))+\cL_n^{\sfd}((s,z)_n^{\uparrow};p_{\out}))\\
&\qquad\qquad+ \exp_{w_n}(- \cL_n^{\sfd}(p_{\ini};p_{\out})+\cL_n^{\sfd}(p_{\ini};(s,z))+\cL_n^{\sfd}((s,z)_n^{\to};p_{\out})+e_n(s))\,\bigr]\\
\leq & 2|\Lambda_n^{\sfd}\cap S|\max_{\substack{(s,z)\in\Lambda^{\sfd}_n\cap S\\ \ast=\uparrow\ \textup{or}\ \to}} \exp_{w_n}(-\cL_n^{\sfd}(p_{\ini};p_{\out})+\cL_n^{\sfd}(p_{\ini};(s,z))+\cL_n^{\sfd}((s,z)_n^{\ast};p_{\out})+e_n^\ast(s)).
\end{align*}
Taking $\log_{w_n}$ yields
\begin{align*}
&\log_{w_n}\bP_{n,\bar{u}}^{\sfd}\left(\sup_{s\in [\bs_{\ini},\bs_{\out})\cap n^{-1}\Z}|\pi(s)-\bz_{\ini}|\geq 6b\right)\\
\leq &-\cL_n^{\sfd}(p_{\ini};p_{\out})+\log_{w_n} 2|\Lambda_n^{\sfd}\cap S|+\sup_s|e_n(s)|+\max_{\substack{(s,z)\in\Lambda^{\sfd}_n\cap S\\ \ast=\uparrow\ \textup{or}\ \to}}\bigg( \cL_n^{\sfd}(p_{\ini};(s,z))+\cL_n^{\sfd}((s,z)^{\ast}_n;p_{\out})\bigg).
\end{align*}
Let
\begin{align*}
\varepsilon_{n,0}=&\log_{w_n} 2|\Lambda_n^{\sfd}\cap S|+\sup_s|e_n(s)|,\\
\varepsilon_{n,1}=&\max_{\substack{ (s_i,z_i)\in \Lambda_n^{\sfd}, |s_i|\leq 18M+1, |z_i|\leq 2M+7b+1\\ s_2-s_1\geq \tau/8}   }\left|{\cL}((s_1,z_1);(s_2,z_2))-\cL_n^{\sfd}((s_1,z_1);(s_2,z_2))\right|.
\end{align*}
Denote $\bs_{\out}-\bs_{\ini}={\Delta}$.  Bounding $-\cL(p_{\ini};p_{\out})$ using \eqref{mid:ds:away-from-endpoint:2}, we have
\begin{equation}\label{mid:ds:away-from-endpoint:3}
\begin{split}
 &\log_{w_n}\bP_{n,\bar{u}}^{\sfd}\left(\sup_{s\in [\bs_{\ini},\bs_{\out})\cap n^{-1}\Z}|\pi(s)-\bz_{\ini}|\geq 6b\right)\\
 \leq & \frac{4b^2}{\Delta}+\frac{1}{4}C_1(b+1)+\varepsilon_{n,0}+\varepsilon_{n,1}+\max_{\substack{(s,z)\in\Lambda^{\sfd}_n\cap S\\ \ast=\uparrow\ \textup{or}\ \to}}\bigg( \cL_n^{\sfd}(p_{\ini};(s,z))+\cL_n^{\sfd}((s,z)^{\ast}_n;p_{\out})\bigg).
\end{split}
\end{equation}

To bound the final term in \eqref{mid:ds:away-from-endpoint:3}, we decompose $S$ as $S=S_1\cup S_2$, where
\begin{align*}
S_1=&\{(t,x)\, |\, t\in [\bs_{\ini},\bs_{\ini}+2^{-1}{\Delta}], 6b\leq |x-\bz_{\ini}|\leq 7b\},\\
S_2=&\{(t,x)\, |\, t\in [\bs_{\ini}+2^{-1}{\Delta},\bs_{\out}), 6b\leq |x-\bz_{\ini}|\leq 7b\}.
\end{align*}
Set $q_{\out}=(\bs_{\out}+4{\Delta}, \bz_{\ini})$.
For any $(s,z)\in\Lambda^{\sfd}_n\cap S_1$ and $\ast\in\{\uparrow,\to\}$, we compute
\begin{align*}
&\cL_n^{\sfd}(p_{\ini};(s,z))+\cL_n^{\sfd}((s,z)^{\ast}	_n;p_{\out})\\
=&\bigg(\cL_n^{\sfd}(p_{\ini};(s,z))+\cL_n^{\sfd}((s,z)^{\ast}_n;q_{\out})\bigg)+\bigg(-\cL_n^{\sfd}((s,z)^{\ast}_n;q_{\out})+\cL_n^{\sfd}((s,z)^{\ast}_n;p_{\out})\bigg)\\
\leq &  \cL_n^{\sfd}(p_{\ini};q_{\out})+\sup_s|e_n(s)|+\bigg(-\cL_n^{\sfd}((s,z)^{\ast}_n;q_{\out})+\cL_n^{\sfd}((s,z)^{\ast}_n;p_{\out})\bigg).
\end{align*}

Define
\begin{align*}
\varepsilon_{n,2}=\max_{\substack{ (s_i,z_i)\in \Lambda_n^{\sfd}, |s_i|\leq 18M+1, |z_i|\leq 2M+7b+1\\ s_2-s_1\geq \tau/8,\ \ast=\uparrow\ \textup{or}\ \to}   }&\left|\cL( (s_1,z_1);(s_2,z_2) )-\cL( (s_1,z_1)^{\ast}_n;(s_2,z_2) )\right|.
\end{align*}
Using the definition of $\varepsilon_{n,1}$ and $\varepsilon_{n,2}$, we have
\begin{align*}
&\cL_n^{\sfd}(p_{\ini};(s,z))+\cL_n^{\sfd}((s,z)^{\ast}	_n;p_{\out})\\
\leq & {\cL} (p_{\ini};q_{\out})+\bigg(-{\cL} ((s,z);q_{\out})+{\cL} ((s,z);p_{\out})\bigg)+3\varepsilon_{n,1}+\sup_s|e_n(s)|+2\varepsilon_{n,2}.
\end{align*}

In view of \eqref{mid:ds:away-from-endpoint:2}, we have
\begin{align*}
&{\cL} (p_{\ini};q_{\out})+\bigg(-{\cL} ((s,z);q_{\out})+{\cL} ((s,z);p_{\out})\bigg) 
\leq 
\frac{3}{4}C_1(b+1)+\left( \frac{(z-\bz_{\ini})^2}{\bs_{\out}+4{\Delta}-s}-\frac{(z-\bz_{\out})^2}{\bs_{\out}-s} \right).
\end{align*}
Using $\bs_{\out}+4{\Delta}-s\geq 4{\Delta}$, $\bs_{\out}-s\leq {\Delta}$, $|\bz_{\out}-\bz_{\ini}|\leq 2b$, and $|z-\bz_{\ini}|\geq 6b$, we bound
\begin{align*}
 \frac{(z-\bz_{\ini})^2}{\bs_{\out}+4{\Delta}-s}-\frac{(z-\bz_{\out})^2}{\bs_{\out}-s}  \leq &\frac{1}{4{\Delta}}\left( {(z-\bz_{\ini})^2} -4 {(z-\bz_{\out})^2}  \right)\leq -\frac{7b^2}{\Delta}. 
\end{align*}
Consequently,
\begin{equation}\label{mid:ds:away-from-endpoint:4}
\begin{split}
&\max_{\substack{(s,z)\in\Lambda_n^{\sfd}\cap S_1\\\ast=\uparrow\ \textup{or}\ \to}}\bigg( \cL_n^{\sfd}(p_{\ini};(s,z))+\cL_n^{\sfd}((s,z)^{\ast}_n;p_{\out})\bigg) 
\leq   -\frac{7b^2}{\Delta}+\frac{3}{4}C_1(b+1)+3\varepsilon_{n,1}+\sup_s|e_n(s)|+2\varepsilon_{n,2}.
\end{split}
\end{equation}

Next, set $q_{\ini}=(\bs_{\ini}-4{\Delta}, \bz_{\out})$. 
For any $(s,z)\in\Lambda_n^{\sfd}\cap S_2$ and $\ast\in\{\uparrow,\to\}$, we compute
\begin{align*}
&\cL_n^{\sfd}(p_{\ini};(s,z))+\cL_n^{\sfd}((s,z)^{\ast}_n;p_{\out})\\
=&\bigg(\cL_n^{\sfd}(q_{\ini};(s,z))+\cL_n^{\sfd}((s,z)^{\ast}_n;p_{\out})\bigg)+\bigg(-\cL_n^{\sfd}(q_{\ini};(s,z))+\cL_n^{\sfd}(p_{\ini};(s,z))\bigg)\\
\leq &  \cL_n^{\sfd}(q_{\ini};p_{\out})+\sup_s|e_n(s)|+\bigg(-\cL_n^{\sfd}(q_{\ini};(s,z))+\cL_n^{\sfd}(p_{\ini};(s,z))\bigg)
\end{align*}
By the definition of $\varepsilon_{n,1}$,
\begin{align*}
&\cL_n^{\sfd}(p_{\ini};(s,z))+\cL_n^{\sfd}((s,z)^{\ast}_n;p_{\out})\leq {\cL} (q_{\ini};p_{\out})+\bigg(-{\cL} (q_{\ini};(s,z))+{\cL} (p_{\ini};(s,z))\bigg)+3\varepsilon_{n,1}+\sup_s|e_n(s)|.
\end{align*}
Applying \eqref{mid:ds:away-from-endpoint:2} yields
\begin{align*}
{\cL} (q_{\ini};p_{\out})+\bigg(-{\cL} (q_{\ini};(s,z))+{\cL} (p_{\ini};(s,z))\bigg)\leq  \frac{3}{4}C_1(b+1)+\left( \frac{(z-\bz_{\out})^2}{s-\bs_{\ini}+4{\Delta}}-\frac{(z-\bz_{\ini})^2}{s-\bs_{\ini}} \right).
\end{align*}
Using $s-\bs_{\ini}+4{\Delta}\geq 4{\Delta}$, $s-\bs_{\ini}\leq {\Delta}$, $|\bz_{\out}-\bz_{\ini}|\leq 2b$ and $|z-\bz_{\ini}|\geq 6b$, we obtain
\begin{align*}
 \frac{(z-\bz_{\out})^2}{s-\bs_{\ini}+4{\Delta}}-\frac{(z-\bz_{\ini})^2}{s-\bs_{\ini}} \leq \frac{1}{4{\Delta}}\left( {(z-\bz_{\out})^2} -4 {(z-\bz_{\ini})^2}  \right)\leq -\frac{20b^2}{\Delta}.
\end{align*}
Consequently,
\begin{align}\label{mid:ds:away-from-endpoint:5}
\max_{\substack{(s,z)\in\Lambda^{\sfd}_n\cap S_2\\\ast=\uparrow\ \textup{or}\ \to}}\bigg( \cL_n^{\sfd}(p_{\ini};(s,z))+\cL_n^{\sfd}((s,z)^{\ast}_n;p_{\out})\bigg)\leq
- \frac{20b^2}{{\Delta}}+\frac{3}{4}C_1(b+1)+3\varepsilon_{n,1}+\sup_s|e_n(s)|. 
\end{align}

Then \eqref{mid:ds:away-from-endpoint:1} follows by combining \eqref{mid:ds:away-from-endpoint:3}, \eqref{mid:ds:away-from-endpoint:4}, and \eqref{mid:ds:away-from-endpoint:5}. 
\end{proof}

\begin{proof}[Proof of Proposition~\ref{prop:discrete-polymer:sup-bound}]
The assertion follows easily from \eqref{equ:discrete-polymer:away-from-endpoint} in Lemma~\ref{lem:discrete-polymer:away-from-endpoint}.
\end{proof}

\subsubsection{Condition \ref{cnd:all-polymer:MOC-bound}}
\begin{proposition}\label{prop:discrete-polymer:MOC-bound}
On the event $\Omega_0$, for any $u=( (T_{\ini},X_{\ini});(T_{\out},X_{\out}) )\in\R^4_+$, the discrete polymer measure $\bP^{\sfd}_{n,u}$ satisfies Condition \ref{cnd:all-polymer:MOC-bound}.
\end{proposition} 

Throughout this subsubsection, we fix
$u=((T_{\ini},X_{\ini});(T_{\out},X_{\out}))\in\R^4_+$. 
For any $\delta>0$, we denote $k(\delta)=\left\lfloor\frac{8(T_{\out}-T_{\ini})}{7\delta} \right\rfloor$ and let ${t}_j(\delta)=T_{\ini}+j(T_{\out}-T_{\ini})/k(\delta)$ for $0\leq j\leq k(\delta).$  For $0\leq j\leq k(\delta)$, set
\[
s_{n,j}(\delta)=n^{-1}\lfloor n t_j(\delta) \rfloor.
\]  
Thus $s_{n,j}(\delta)$ are lattice times in $n^{-1}\mathbb Z$  with consecutive gaps of order $\delta$.
It is straightforward to verify that, for $\delta$ sufficiently small and
$n$ sufficiently large (which we assume for the remainder of the argument),
\begin{equation}\label{equ:discrete-polymer:time-gap}
s_{n,1}(\delta)-T_{\ini},\ T_{\out}-s_{n,k(\delta)-1}(\delta),\ s_{n,j}(\delta)-s_{n,j-1}(\delta),\ t_{j}(\delta)-t_{j-1}(\delta) \in \left[\frac{3\delta}{4},  \frac{5\delta}{4}\right],
\end{equation}
for all $2\leq j\leq k(\delta)-1$.

We introduce the events
\begin{align*}
\mathsf{A}_{n,1}(\varepsilon,\delta)=&\left\{\pi\in\bD^{\sfd}_{n}([T_{\ini},T_{\out}],\R)\, :\,  \sup_{t\in [T_{\ini},{s}_{n,1}(\delta)]} \left|\pi(t)-\bz_{n,\ini} \right|\geq \varepsilon\right\},\\
\mathsf{A}_{n,k(\delta)}(\varepsilon,\delta)=&\left\{\pi\in\bD^{\sfd}_{n}([T_{\ini},T_{\out}],\R)\, :\,  \sup_{t\in [{s}_{n,k(\delta)-1}(\delta),T_{\out}]} \left|\pi(t)-\pi({s}_{n,k(\delta)-1}(\delta)-)\right|\geq \varepsilon\right\},\\
\mathsf{A}_{n,j}(\varepsilon,\delta)=&\left\{\pi\in\bD^{\sfd}_{n}([T_{\ini},T_{\out}],\R)\, :\,  \sup_{t\in [{s}_{n,j-1}(\delta),{s}_{n,j}(\delta)]} \left|\pi(t)-\pi({s}_{n,j-1}(\delta)-)\right|\geq \varepsilon\right\},
\end{align*}
for $2\leq j\leq k(\delta)-1$. 
The events $\mathsf{A}_{n,j}(\varepsilon,\delta)$ record the occurrence of an oscillation of size at least $\varepsilon$ on the corresponding short time interval.

\begin{lemma}\label{lem:discrete-polymer:Aj}
For any $\varepsilon>0$ and $a\geq 0$, there exists $\delta_1=\delta_1(\varepsilon,a)\in (0,1]$ such that for any $0<\delta\leq \delta_1$ and $1\leq j\leq k(\delta)$, we have
\begin{align}\label{equ:discrete-polymer:Aj}
\limsup_{n\to\infty}\log_{w_n}\bP^{\sfd}_{n,u}\left( \mathsf{A}_{n,j}(\varepsilon,\delta) \right)\leq -a.
\end{align}
\end{lemma}

\begin{proof}[Proof of Proposition~\ref{prop:discrete-polymer:MOC-bound}]
For any $\varepsilon,\delta>0$ and $n\in\N$ such that \eqref{equ:discrete-polymer:time-gap} holds, it is straightforward to check that
\begin{align*}
\bigcap_{j=1}^{k(\delta)}  \mathsf{A}^{\textup{c}}_{n,j}(\varepsilon/6,\delta)\subset \left\{ \pi\in\bD^{\sfd}_{n}([T_{\ini},T_{\out}],\R)\, :\, \sup_{t,t'\in [T_{\ini},T_{\out}], |t-t'|< \delta}|\pi(t)-\pi(t')|< \varepsilon \right\}.
\end{align*}
Taking complement, we get
\begin{align*}
\left\{ \pi\in\bD^{\sfd}_{n}([T_{\ini},T_{\out}],\R)\, :\, \sup_{t,t'\in [T_{\ini},T_{\out}], |t-t'|< \delta}|\pi(t)-\pi(t')|\geq \varepsilon \right\}\subset \bigcup_{j=1}^{k(\delta)}  \mathsf{A}_{n,j}(\varepsilon/6,\delta).
\end{align*}
Then \eqref{equ:all-polymer:MOC-bound} follows from Lemma~\ref{lem:discrete-polymer:Aj}.
\end{proof}

It remains to prove Lemma~\ref{lem:discrete-polymer:Aj}. 
Define
\begin{align*}
\mathsf{D}_{n,1}(\varepsilon,\delta)=&\left\{\pi\in\bD^{\sfd}_{n}([T_{\ini},T_{\out}],\R)\, :\,  \left|\bz_{n,\ini} -\pi({s}_{n,1}(\delta))\right|\geq \varepsilon \right\},\\
\mathsf{D}_{n,k(\delta)}(\varepsilon,\delta)=&\left\{\pi\in\bD^{\sfd}_{n}([T_{\ini},T_{\out}],\R)\, :\,  \left|\pi(s_{n,k(\delta)-1}(\delta)-) -\bz_{n,\out}\right|\geq \varepsilon \right\},\\
\mathsf{D}_{n,j}(\varepsilon,\delta)=&\left\{\pi\in\bD^{\sfd}_{n}([T_{\ini},T_{\out}],\R)\, :\,  \left|\pi({s}_{n,j-1}(\delta)-)-\pi({s}_{n,j}(\delta))\right|\geq \varepsilon \right\},
\end{align*}
for $2\leq j\leq k(\delta)-1$.
The events $\mathsf{D}_{n,j}(\varepsilon,\delta)$ record large endpoint discrepancies on the short time intervals. 
We first bound these events and then use them to control the full local oscillation events $\mathsf{A}_{n,j}(\varepsilon,\delta)$.

\begin{lemma}\label{lem:discrete-polymer:Dj}
For any $\varepsilon>0$ and $a\geq 0$, there exists $\delta_2=\delta_2(\varepsilon,a)\in (0,1]$ such that for any $0<\delta\leq \delta_2$ and $1\leq j\leq k(\delta)$, we have
\begin{align}\label{equ:discrete-polymer:Dj}
\limsup_{n\to\infty}\log_{w_n}\bP^{\sfd}_{n,u}\left( \mathsf{D}_{n,j}(\varepsilon, \delta) \right)\leq -a.
\end{align}
\end{lemma}

\begin{proof}
Fix $\varepsilon>0$, $a\geq 0$. For $b\geq 0$, set
\begin{align*}
\mathsf{B}_{n}(b)=\left\{ \pi\in\bD^{\sfd}_{n}([T_{\ini},T_{\out}],\R)\, :\, \sup_{t\in [T_{\ini},T_{\out}]}|\pi(t)|\geq b \right\}. 
\end{align*}
From Proposition~\ref{prop:discrete-polymer:sup-bound}, there exists $b_0=b_0(a)$ such that
\begin{align}\label{equ:discrete-polymer:B}
\limsup_{n\to\infty}\log_{w_n}\bP^{\sfd}_{n,u}\left( \mathsf{B}_{n}(b_0)\right)\leq -a.
\end{align}
From \eqref{equ:DL:near_parabola}, there exists $C_2=C_2(a)>0$ such that for all $(t_1,x_1)$, $(t_2,x_2)\in [T_{\ini},T_{\out}]\times [-2b_0,2b_0]$ with $t_1<t_2$, we have 
\begin{align}\label{mid:ds:Dj:1}
\left| {\cL}((t_1,x_1);(t_2,x_2))+\frac{(x_2-x_1)^2}{t_2-t_1}\right|\leq  C_2.
\end{align}
Let $\delta_2>0$ be small enough such that
\begin{align*}
\frac{4\varepsilon^2}{5\delta_2}\geq 4C_2+\frac{(X_{\out}-X_{\ini})^2}{T_{\out}-T_{\ini}}+a 
\end{align*}
hold. 
Fix $\delta$ with $0< \delta\leq \delta_2$ and $1\leq j\leq k(\delta)$. We aim to show \eqref{equ:discrete-polymer:Dj} holds. From \eqref{equ:discrete-polymer:B}, it suffices to show
\begin{align}\label{mid:ds:Dj:2}
\limsup_{n\to\infty}\log_{w_n}\bP^{\sfd}_{n,u}\left( \mathsf{B}_{n}^\textup{c}(b_0) \cap \mathsf{D}_{n,j}(\varepsilon,\delta)\right)\leq -a.
\end{align}

We begin with the case $2\leq j\leq k(\delta)-1$. For simplicity, we write $t_{j-1},\ t_{j},\ {s}_{n,j-1}$, ${s}_{n,j}$, and $k$ for $t_{j-1}(\delta),\ t_{j}(\delta),\ {s}_{n,j-1}(\delta)$, ${s}_{n,j}(\delta)$, and $k(\delta)$ respectively.  
Let
\begin{align*}
J=&\left\{(x,x')\, :\, |x|, |x'|\leq 2b_0,\ |x-x'|\geq\varepsilon\right\},\ J_n=\left\{(z,z')\in J\, :\, z,z'\in a_2^{-1}n^{-2/3}\Z\right\}.
\end{align*}
Then for $n$ large enough, we have
\begin{align*}
&\bP^{\sfd}_{n,u}\left( \mathsf{B}_{n}^\textup{c}(b_0) \cap \mathsf{D}_{n,j}(\varepsilon,\delta)\right)\\
\leq &\bP^{\sfd}_{n,u}\left(\pi({s}_{n,j-1}- )=z,\ \pi({s}_{n,j})=z'\ \textup{for some }(z,z')\in J_n   \right)\\
\leq & \sum_{(z,z')\in J_n}\bP^{\sfd}_{n,u}\left(\pi({s}_{n,j-1}-)=z,\ \pi({s}_{n,j})=z' \right).
\end{align*}
Let $\bs_{n,\ini}$, $\bs_{n,\out}$, $\bz_{n,\ini}$ and $\bz_{n,\out}$ be given by the rounding setup. From Lemma~\ref{lem:discrete-polymer:pass-through-pt}, the last term is bounded from above by
\begin{align*}
 \sum_{\substack{(z,z')\in J_n\\ \ast=\uparrow\ \textup{or }\to} }\exp_{w_n} &\bigg( -\cL_n^{\sfd}((\bs_{n,\ini},\bz_{n,\ini});(\bs_{n,\out},\bz_{n,\out}))+\cL_n^{\sfd}((\bs_{n,\ini},\bz_{n,\ini});({s}_{n,j-1},z))\\
&+\cL_n^{\sfd}((s_{n,j-1},z)^{\ast}_n;({s}_{n,j},z'))+e_n^\ast(s_{n,j-1})+\cL_n^{\sfd}((s_{n,j},z')^{\uparrow}_n;(\bs_{n,\out},\bz_{n,\out})) \bigg).
\end{align*}
Therefore,   
\begin{align*}
 &\log_{w_n}\bP^{\sfd}_{n,u}\left( \mathsf{B}_{n}^\textup{c}(b_0) \cap \mathsf{D}_{n,j}(\varepsilon,\delta)\right)\\ 
 \leq &-\cL_n^{\sfd}((\bs_{n,\ini},\bz_{n,\ini});(\bs_{n,\out},\bz_{n,\out}))+\log_{w_n}2|J_n|+\sup_s|e_n(s)|\\
 &+\max_{\substack{(z,z')\in J_n\\ \ast=\uparrow\ \textup{or}\ \to}}\bigg(\cL_n^{\sfd}((\bs_{n,\ini},\bz_{n,\ini});({s}_{n,j-1},z))+\cL_n^{\sfd}(({s}_{n,j-1},z)^{\ast}_n;({s}_{n,j},z'))+\cL_n^{\sfd}(({s}_{n,j},z')^{\uparrow}_n;(\bs_{n,\out},\bz_{n,\out}))\bigg).
\end{align*}
Taking $n\to\infty$, we get
\begin{align*}
&\limsup_{n\to\infty}\log_{w_n}\bP^{\sfd}_{n,u}\left( \mathsf{B}_{n}^\textup{c}(b_0) \cap \mathsf{D}_{n,j}(\varepsilon,\delta)\right)\\
\leq &-{\cL} ((T_{\ini},X_{\ini});(T_{\out},X_{\out}))+\max_{(x,x')\in J }\bigg({\cL} ((T_{\ini},X_{\ini});({t}_{j-1},x))+{\cL} (({t}_{j-1},x);({t}_{j},x'))+{\cL} (({t}_{j},x');(T_{\out},X_{\out}))\bigg).
\end{align*}
Using \eqref{mid:ds:Dj:1}, we have
\begin{align*}
 \limsup_{n\to\infty}\log_{w_n}\bP^{\sfd}_{n,u}(\mathsf{B}_n^\textup{c}(b_0) \cap \mathsf{D}_{n,j}(\varepsilon,\delta))\leq& 4C_2- \min_{(x,x')\in J }\frac{(x'-x)^2}{t_{j}-t_{j-1}}+\frac{(X_{\out}-X_{\ini})^2}{T_{\out}-T_{\ini}} \\
\leq & 4C_2- \frac{4\varepsilon^2}{5\delta}+\frac{(X_{\out}-X_{\ini})^2}{T_{\out}-T_{\ini}}\leq -a.
\end{align*}
This gives \eqref{mid:ds:Dj:2} and finishes the proof for the case $2\leq j\leq k(\delta)-1$.

Next, we turn to the case $j=1$. Then for $n$ large enough, we have
\begin{align*}
&\bP^{\sfd}_{n,u}\left( \mathsf{B}_{n}^\textup{c}(b_0) \cap \mathsf{D}_{n,1}(\varepsilon,\delta)\right)\\
\leq &\bP^{\sfd}_{n,u}\left( \pi({s}_{n,1})=z\ \textup{for some  }z\ \textup{such that }(z,\bz_{n,\ini})\in J_n   \right)\\
\leq & \sum_{z:(z,\bz_{n,\ini})\in J_n}\bP^{\sfd}_{n,u}\left(\pi({s}_{n,1})=z\right).
\end{align*}
From Lemma~\ref{lem:discrete-polymer:pass-through-pt}, the last term above equals
\begin{align*}
 \sum_{ z:(z,\bz_{n,\ini})\in J_n }\exp_{w_n} &\bigg( -\cL_n^{\sfd}((\bs_{n,\ini},\bz_{n,\ini});(\bs_{n,\out},\bz_{n,\out}))+\cL_n^{\sfd}((\bs_{n,\ini},\bz_{n,\ini});({s}_{n,1},z))\\
&+\cL_n^{\sfd}((s_{n,1},z)^{\uparrow}_n;(\bs_{n,\out},\bz_{n,\out})) \bigg).
\end{align*}
Therefore,   
\begin{align*}
 &\log_{w_n}\bP^{\sfd}_{n,u}\left( \mathsf{B}_{n}^\textup{c}(b_0) \cap \mathsf{D}_{n,1}(\varepsilon,\delta)\right)\\ 
 \leq &-\cL_n^{\sfd}((\bs_{n,\ini},\bz_{n,\ini});(\bs_{n,\out},\bz_{n,\out}))+\log_{w_n}|J_n|\\
 &+\max_{z:(z,\bz_{n,\ini})\in J_n}\bigg(\cL_n^{\sfd}((\bs_{n,\ini},\bz_{n,\ini});({s}_{n,1},z))+\cL_n^{\sfd}((s_{n,1},z)^{\uparrow}_n;(\bs_{n,\out},\bz_{n,\out}))\bigg).
\end{align*}
Taking $n\to\infty$, we get
\begin{align*}
&\limsup_{n\to\infty}\log_{w_n}\bP^{\sfd}_{n,u}\left( \mathsf{B}_{n}^\textup{c}(b_0) \cap \mathsf{D}_{n,1}(\varepsilon,\delta)\right)\\
\leq &-{\cL} ((T_{\ini},X_{\ini});(T_{\out},X_{\out}))+\max_{x:(x,X_{\ini})\in J }\bigg({\cL} ((T_{\ini},X_{\ini});({t}_{1},x))+{\cL} (({t}_{1},x);(T_{\out},X_{\out}))\bigg).
\end{align*}
Using \eqref{mid:ds:Dj:1}, we have
\begin{align*}
 \limsup_{n\to\infty}\log_{w_n}\bP^{\sfd}_{n,u}(\mathsf{B}^\textup{c}_n(b_0) \cap \mathsf{D}_{n,1}(\varepsilon,\delta))\leq& 3C_2- \min_{x:(x,X_{\ini})\in J }\frac{(x-X_{\ini})^2}{t_{1}-T_{\ini}}+\frac{(X_{\out}-X_{\ini})^2}{T_{\out}-T_{\ini}} \\
\leq & 3C_2- \frac{4\varepsilon^2}{5\delta}+\frac{(X_{\out}-X_{\ini})^2}{T_{\out}-T_{\ini}}\leq -a.
\end{align*}
This gives \eqref{mid:ds:Dj:2} and finishes the proof for the case $j=1$.

The proof for the case $j=k(\delta)$ is similar and is omitted.
\end{proof}
\begin{proof}[Proof of Lemma~\ref{lem:discrete-polymer:Aj}]
Fix $\varepsilon>0$ and $a\geq 0$. Let $b_0=b_0(a)$ be the number such that \eqref{equ:discrete-polymer:B} holds. Let $C_1=C_1(2b_0+|T_{\ini}|+|T_{\out}|+1)$ be given in Lemma~\ref{lem:discrete-polymer:away-from-endpoint}. Let $\delta_1'=\delta_1'(\varepsilon,a)$ be the small number such that for all $0<\delta\leq \delta'_1$,
\begin{align*}
-\frac{\varepsilon^2}{40\delta}+C_1\left(\frac{\varepsilon}{8}+1\right)\leq -a.
\end{align*}
Let $\delta_1(\varepsilon,a)=\min\{\delta_2(\varepsilon/8,a),\delta_1'(\varepsilon,a)\}$, where $\delta_2$ is determined in Lemma~\ref{lem:discrete-polymer:Dj}. 
Fix $0<\delta\leq \delta_1$ and $1\leq j\leq k(\delta)$. The goal is to show \eqref{equ:discrete-polymer:Aj}. 

We present the proof for the cases $2\leq j\leq k(\delta)-1$. The argument for $j=1$ and $j=k(\delta)$ is similar, up to notation changes. For notation simplicity, we write ${s}_{n,j-1}$, ${s}_{n,j}$, and $k$ for ${s}_{n,j-1}(\delta)$, ${s}_{n,j}(\delta)$, and $k(\delta)$ respectively. In view of Lemma~\ref{lem:discrete-polymer:Dj} and \eqref{equ:discrete-polymer:B}, it suffices to show that
\begin{align}\label{mid:ds:Aj:2}
\limsup_{n\to\infty}\log_{w_n}\bP^{\sfd}_{n,u}\left( \mathsf{A}_{n,j}(\varepsilon,\delta)\cap \mathsf{D}^{\textup{c}}_{n,j}(\varepsilon/8,\delta)\cap\mathsf{B}_n^{\textup{c}}(b_0) \right)\leq -a.
\end{align}

Let
\begin{align*}
Q=\left\{(x,x')\, :\, |x|, |x'|\leq 2b_0,\ |x-x'|\leq \frac{\varepsilon}{8}\right\},\ Q_n=\left\{ (z,z')\in Q\, :\, z,z'\in a_2^{-1}n^{-2/3}\Z \right\}.
\end{align*}
Conditional on $\pi(s_{n,j-1}-)=z$ and $\pi(s_{n,j})=z'$, the restricted path has the polymer law with endpoints $(s_{n,j-1},z)$ and $(s_{n,j},z')$, by factorization of the path weights. Take the maximum only over pairs of positive probability.
Since $\mathsf{D}^{\textup{c}}_{n,j}(\varepsilon/8,\delta)\cap\mathsf{B}_n^{\textup{c}}(b_0)$ implies $(\pi({s}_{n,j-1}-),\pi({s}_{n,j}))\in Q_n$, we have
\begin{align*}
&\bP^{\sfd}_{n,u}\left( \mathsf{A}_{n,j}(\varepsilon,\delta)\cap \mathsf{D}^{\textup{c}}_{n,j}(\varepsilon/8,\delta)\cap\mathsf{B}_n^{\textup{c}}(b_0) \right)\\
\leq & \sum_{(z,z')\in Q_n}\bP^{\sfd}_{n,u}\left( \mathsf{A}_{n,j}(\varepsilon,\delta)\, |\, \pi({s}_{n,j-1}-)=z, \pi({s}_{n,j})=z' \right)\bP^{\sfd}_{n,u}(\pi({s}_{n,j-1}-)=z, \pi({s}_{n,j })=z' )\\
\leq & \max_{(z,z')\in Q_n}\bP^{\sfd}_{n,u}\left( \mathsf{A}_{n,j}(\varepsilon,\delta)\, \bigg|\, \pi({s}_{n,j-1}-)=z, \pi({s}_{n,j})=z' \right).
\end{align*} 
Therefore, to prove \eqref{mid:ds:Aj:2}, it suffices to show
\begin{equation}
\limsup_{n\to\infty} \max_{(z,z')\in Q_n} \log_{w_n}\bP^{\sfd}_{n,u}\left( \mathsf{A}_{n,j}(\varepsilon,\delta)\, \bigg|\, \pi({s}_{n,j-1}-)=z, \pi({s}_{n,j})=z'  \right)\leq -a.
\end{equation}
Applying  Lemma~\ref{lem:discrete-polymer:away-from-endpoint} with $M=2b_0+|T_{\ini}|+|T_{\out}|+1$, $b=\frac{\varepsilon}{8}$, $\tau=\frac{3\delta}{4}$ and the choice of $\delta'_1$, we have
\begin{align*}
\limsup_{n\to\infty} \max_{(z,z')\in Q_n} \log_{w_n}\bP^{\sfd}_{n,u}\left( \mathsf{A}_{n,j}(\varepsilon,\delta)\, \bigg|\, \pi({s}_{n,j-1}-)=z, \pi({s}_{n,j})=z'  \right)\leq -\frac{\varepsilon^2}{40\delta}+C_1\left(\frac{\varepsilon}{8}+1\right)\leq -a.
\end{align*}
 
\end{proof}

\subsubsection{Condition \ref{cnd:all-polymer:initial-location}}
\begin{proposition}\label{prop:discrete-polymer:initial-location}
On the event $\Omega_0$, for any $u=( (T_{\ini},X_{\ini});(T_{\out},X_{\out}) )\in\R^4_+$, the discrete polymer measure $\bP^{\sfd}_{n,u}$ satisfies Condition \ref{cnd:all-polymer:initial-location}.
\end{proposition} 
\begin{proof}
Recall that $\bz_{n,\ini}$ and $\bz_{n,\out}$ are given in the rounding setup. Since $\bP^{\sfd}_{n,u}(\pi(T_{\out})=\bz_{n,\out})=1$, \eqref{equ:all-polymer:end-location} holds. On the other hand, \eqref{equ:all-polymer:initial-location} is a direct consequence of Lemma~\ref{lem:discrete-polymer:Aj} for $\mathsf{A}_{n,1}$.
\end{proof}

This completes the verification of Conditions~\ref{cnd:all-polymer:finite-LDP-lower-bound}-\ref{cnd:all-polymer:initial-location}, and hence finishes the proof of Theorem \ref{thm:all-polymers:LDP} in the discrete setting.

\section{Semi-discrete polymer}\label{sec:semi-discrete-polymer}
In this section we verify the abstract large deviation criterion of
Section~\ref{sec:scheme} for the semi-discrete directed polymer.
The argument is parallel to the discrete-polymer argument in
Section~\ref{sec:discrete-polymer}.
We therefore keep the same structure:
we first
define the model and its KPZ scaling in
Section~\ref{sec:semi-discrete-polymer:setup}, then construct the associated
scaled polymer measure in
Section~\ref{sec:semi-discrete-polymer:polymer-measure}. The proof of the
LDP is reduced to checking
Conditions~\ref{cnd:all-polymer:finite-LDP-lower-bound}--\ref{cnd:all-polymer:initial-location},
which is done in Section~\ref{sec:semi-discrete-polymer:proof}.
\subsection{Semi-discrete polymer and KPZ scaling}\label{sec:semi-discrete-polymer:setup}
We begin by introducing the semi-discrete polymer model. 
Let $\{f_j(x)\}_{j\in\Z,\ x\in\R}$ be a collection of random continuous functions. For $i_1< i_2$ and $x_1\leq x_2$, define the free energy by
\begin{equation}
H^{\sfsd}((i_1,x_1);(i_2,x_2))=\log\int_{x_1\leq y_{i_1}\leq \dots \leq y_{i_2-1}\leq x_2 }\exp\left( \sum_{j=i_1}^{i_2} \left( f_j(y_j)-f_j(y_{j-1}) \right)\right)\, \prod_{j=i_1}^{i_2-1}dy_j.
\end{equation}
The variables \(y_j\) record the spatial positions at which the path moves
from level \(j\) to level \(j+1\), and we adopt the convention that $y_{i_1-1}=x_{1}$ and $y_{i_2}=x_2$. 
In the case $i_1=i_2=i$, we assign
\begin{equation}
H^{\sfsd}((i,x_1);(i,x_2))=f_i(x_2)-f_i(x_1).
\end{equation} 
If $i_1>i_2$ or $x_1>x_2$, we assign
\begin{align*}
H^{\sfsd}((i_1,x_1);(i_2,x_2))=-\infty.
\end{align*}
The polymer free energy satisfies the following Chapman–Kolmogorov property: for $i_1\leq i_2<i_3$,
\begin{equation}\label{equ:semi-discrete:metric-composition-prescale}
\exp\left(H^{\sfsd}((i_1,x_1);(i_3,x_3))\right)=\int_{\R} \exp\left( H^{\sfsd}((i_1,x_1);(i_2,x_2))+H^{\sfsd}((i_2+1,x_2);(i_3,x_3)) \right)\, dx_2.
\end{equation}

Next, we introduce the $1:2:3$ KPZ scaling. 
Fix constants $a_1,a_2,a_3>0$ and $a_4,a_5\in\mathbb{R}$.
Define the rescaled semi-discrete lattice
\[
\Lambda^{\sfsd}_n
=
\big\{(s,x)\in\mathbb{R}^2:\ s\in n^{-1}\Z,\ x\in\R\big\}.
\]
Throughout this section, we use $t$ to denote continuum time points and $s$ to denote discrete time on $\Lambda^{\sfsd}_n$.

Define the scaling map $\Phi^{\sfsd}_n:\Lambda^{\sfsd}_n\to \Z\times\R$ by
\begin{equation}
\Phi^{\sfsd}_n(s,x)=(ns, a_2n^{2/3}x+a_3 ns).
\end{equation}
For $(s_1,x_1)$, $(s_2,x_2)\in\Lambda^{\sfsd}_n$ with $s_1\leq s_2$, we define the rescaled free energy by
\begin{equation}
\begin{split}
\cL^{\sfsd}_n( (s_1,x_1);(s_2,x_2) )=&a_1 n^{-1/3}H^{\sfsd}(\Phi_n^{\sfsd}(s_1,x_1);\Phi_n^{\sfsd}(s_2,x_2) )+a_4 n^{1/3}(x_2-x_1)+a_5 n^{2/3}(s_2-s_1) \\
&+n^{-1/3}(a_5 -a_2^{-1}a_3a_4 )+a_1n^{-1/3}\log(a_2n^{2/3}).
\end{split}
\end{equation}
The last two terms together are $O(n^{-1/3}\log n)$.
Their purpose is to simplify the scaled Chapman--Kolmogorov identity \eqref{equ:semi-discrete-polymer:metric-composition} below.

For $(s,x)\in\Lambda^{\sfsd}_n$, define the upward shift $(s,x)^{\uparrow}_n\in\Lambda^{\sfsd}_n$ by
\[
\Phi^{\sfsd}_n((s,x)^{\uparrow}_n)=\Phi^{\sfsd}_n(s,x)+(1,0).
\]
Explicitly,
\begin{equation}
(s,x)^{\uparrow}_n = (s+n^{-1}, x-a_2^{-1}a_3n^{-2/3}).
\end{equation}
\begin{remark}
We use the same notation $(\cdot)^{\uparrow}_n$ for the discrete and semi-discrete models to emphasize the common role of advancing one discrete time step. 
\end{remark}

With this notation, \eqref{equ:semi-discrete:metric-composition-prescale} can be rewritten in scaled form as
\begin{equation}\label{equ:semi-discrete-polymer:metric-composition}
\exp_{w_n}\!\left(\cL_n^{\sfsd}((s_1,x_1);(s_3,x_3))\right)
=
\int_{\R} 
\exp_{w_n}\!\left(
\cL_n^{\sfsd}((s_1,x_1);(s_2,x_2))
+
\cL_n^{\sfsd}((s_2,x_2)^{\uparrow}_n;(s_3,x_3))
\right)\, dx_2,
\end{equation}
where $w_n=e^{a_1^{-1}n^{1/3}}$ and $\exp_{w_n}$ is defined in \eqref{equ:exp-log-w}.

\subsection{Scaled polymer measure}\label{sec:semi-discrete-polymer:polymer-measure}
Compared with the discrete model, only the time coordinate is discrete.
Thus the rounding convention only affects time, while spatial coordinates remain
continuous and the polymer measure is described by densities.
We begin by fixing the rounding convention.

\paragraph{Rounding setup.}

For each fixed $u$ we work with $n$ sufficiently large that $m\ge2$ and the rounded endpoints admit a positive partition function. The finitely many remaining measures may be defined arbitrarily.

Fix $u=((T_{\ini},X_{\ini});(T_{\out},X_{\out}))\in\R^4_+$ and $n\in\N$.
Set
\[
m=\lfloor nT_{\out}\rfloor-\lfloor nT_{\ini}\rfloor,
\qquad
\bs_j = n^{-1}\lfloor nT_{\ini}\rfloor + jn^{-1},
\quad 0\le j\le m .
\]
We further denote the temporal endpoints by
\[
\bs_{\ini}:=\bs_0,
\qquad
\bs_{\out}:=\bs_{m} .
\]
Throughout this section, the quantities $\bs_j$, $\bs_{\ini}$, and $\bs_{\out}$ are regarded as fixed once $u$ and $n$ are fixed. 
When necessary, we write $\bs_{n,j}$, $\bs_{n,\ini}$, and $\bs_{n,\out}$ to emphasize their dependence on $n$.  

\begin{definition}\label{def:semi-discrete-polymer:path-space}
Fix $T_{\ini}<T_{\out}$ and $n\in\mathbb{N}$.
Let $\bs_{\ini}$, $\bs_{\out}$, $\bs_j$ and $m$ be given by the rounding setup. We define $\bD^{\sfsd}_{n}([T_{\ini},T_{\out}],\R)\subset\bD([T_{\ini},T_{\out}],\R)$
to be the collection of paths $\pi$ such that
\begin{itemize}
\item $\pi$ is linear on the intervals $[T_{\ini},\bs_1)$, $[\bs_{m-1},T_{\out})$, and $[\bs_{j-1},\bs_j)$ for $2\le j\le m-1$;
\item $\pi(\bs_1-)$ is determined by
\[
(\bs_1,\pi(\bs_1-))=(\bs_{\ini},\pi(T_{\ini}))^{\uparrow}_n;
\]
$\pi(T_{\out}-)$ is determined by
\[
(\bs_{\out},\pi(T_{\out}-))=(\bs_{m-1},\pi(\bs_{m-1}))^{\uparrow}_n;
\]
for $2\le j\le m-1$, $\pi(\bs_j-)$ is determined by
\[
(\bs_j,\pi(\bs_j-))=(\bs_{j-1},\pi(\bs_{j-1}))^{\uparrow}_n .
\]
\end{itemize}
\end{definition}

\begin{remark}
The path space above is the semi-discrete analogue of
Definition~\ref{def:discrete-polymer:path-space}. The only difference is that
the spatial coordinate is continuous. 
The same schematic picture as Figure~\ref{fig:discrete-polymer:path-space}
applies here, with $(\Phi^{\sfd}_n)^{-1}$ replaced by $(\Phi^{\sfsd}_n)^{-1}$ and the spatial lattice replaced by the real line.
\end{remark}

\begin{definition}[polymer measure]\label{def:semi-discrete-polymer-measure}
Fix $u=((T_{\ini},X_{\ini});(T_{\out},X_{\out}))\in\mathbb{R}^4_+$ and $n\in\mathbb{N}$. 
Let $\bs_{\ini}$, $\bs_{\out}$, $\bs_j$, and $m$ be given by the rounding setup.

The polymer measure $\bP^{\sfsd}_{n,u}$ is the probability measure on
$\bD^{\sfsd}_{n}([T_{\ini},T_{\out}],\R)$ defined by
\[
\bP^{\sfsd}_{n,u}(\pi(T_{\out})=X_{\out})=1;
\]
and by the joint density of
\((\pi(T_{\ini}), \pi(\bs_1), \dots, \pi(\bs_{m-1}))\) with respect to Lebesgue measure as
\begin{align*}
&\bP^{\sfsd}_{n,u}(\pi(T_{\ini})\in dx_0,\ \pi(\bs_j)\in dx_j,\ 1\leq j\leq m-1)\\
=&
\exp_{w_n}\bigg( -\cL_n^{\sfsd}((\bs_{\ini},X_{\ini});(\bs_{\out},X_{\out})) +\cL_n^{\sfsd}((\bs_{\ini},X_{\ini});(\bs_0,x_0))\\
&\qquad\qquad\qquad+\cL_n^{\sfsd}((\bs_{m-1},x_{m-1})^{\uparrow}_n;(\bs_{\out},X_{\out}))+\sum_{j=1}^{m-1}
\cL_n^{\sfsd}((\bs_{j-1},x_{j-1})^{\uparrow}_n;(\bs_j,x_j))
\bigg)\prod_{j=0}^{m-1}dx_j.
\end{align*}
By iterating \eqref{equ:semi-discrete-polymer:metric-composition}, one checks that $\bP^{\sfsd}_{n,u}$ defines a probability measure on $\bD^{\sfsd}_{n}([T_{\ini},T_{\out}],\R)$. Moreover, $\bP^{\sfsd}_{n,u}$ is supported on paths whose image under $\Phi^{\sfsd}_n$ is directed. Otherwise, at least one of $\cL^{\sfsd}_n$ in the definition equals $-\infty$.
\end{definition}

Write $c_n=n^{-1/3}(a_5-a_2^{-1}a_3a_4)+a_1n^{-1/3}\log(a_2n^{2/3})$.
In crossing events we set $\pi(T_{\ini}-)=X_{\ini}$.

\begin{lemma}\label{lem:semi-discrete-polymer:pass-through-pt}
Fix $u=((T_{\ini},X_{\ini});(T_{\out},X_{\out}))\in\mathbb{R}^4_+$ and $n\in\mathbb{N}$. Let $\bs_{\ini}$, $\bs_{\out}$, $\bs_j$, and $m$ be given by the rounding setup. Then the following identities hold.
\begin{align*}
&\bP^{\sfsd}_{n,u}(\pi(T_{\ini})\in dx)\\
=&\exp_{w_n}\left( -\cL_n^{\sfsd}( (\bs_{\ini},X_{\ini});(\bs_{\out},X_{\out}) )+\cL_n^{\sfsd}( (\bs_{\ini},X_{\ini});(\bs_{\ini},x) )+\cL_n^{\sfsd}( (\bs_{\ini},x)_n^{\uparrow};(\bs_{\out},X_{\out}) ) \right)dx.
\end{align*}

For any $s\in (\bs_{\ini},\bs_{\out})\cap n^{-1}\Z$,
\begin{align*}
&\bP^{\sfsd}_{n,u}(\pi(s)\in dx)\\
=&\exp_{w_n}\left( -\cL_n^{\sfsd}( (\bs_{\ini},X_{\ini});(\bs_{\out},X_{\out}) )+\cL_n^{\sfsd}( (\bs_{\ini},X_{\ini});(s,x) )+\cL_n^{\sfsd}( (s,x)_n^{\uparrow};(\bs_{\out},X_{\out}) ) \right)dx.
\end{align*}

For any $x\in\R$,
\begin{align*}
&\bP^{\sfsd}_{n,u}(X_{\ini}\leq x\leq \pi(T_{\ini}))\\
=&\exp_{w_n}\left( -\cL_n^{\sfsd}( (\bs_{\ini},X_{\ini});(\bs_{\out},X_{\out}) )+\cL_n^{\sfsd}( (\bs_{\ini},X_{\ini});(\bs_{\ini},x) )+\cL_n^{\sfsd}( (\bs_{\ini},x);(\bs_{\out},X_{\out}) )-c_n \right).
\end{align*}

For any $s\in (\bs_{\ini},\bs_{\out})\cap n^{-1}\Z$ and $x\in\R$,
\begin{align*}
&\bP^{\sfsd}_{n,u}(\pi(s-)\leq x\leq \pi(s))\\
=&\exp_{w_n}\left( -\cL_n^{\sfsd}( (\bs_{\ini},X_{\ini});(\bs_{\out},X_{\out}) )+\cL_n^{\sfsd}( (\bs_{\ini},X_{\ini});(s,x) )+\cL_n^{\sfsd}( (s,x);(\bs_{\out},X_{\out}) )-c_n \right).
\end{align*}
\end{lemma}

\begin{proof}
The first two identities are direct consequences of
Definition~ \ref{def:semi-discrete-polymer-measure} and the metric composition
identity  \eqref{equ:semi-discrete-polymer:metric-composition}.

We prove the last identity. For fixed $x$ and $x'\ge x$, we have
\begin{align*}
&\bP^{\sfsd}_{n,u}\bigl(\pi(s-)\leq x,\ \pi(s)\in dx'\bigr)\\
=&\exp_{w_n}\bigg(
-\cL_n^{\sfsd}\bigl((\bs_{\ini},X_{\ini});(\bs_{\out},X_{\out})\bigr)
+\cL_n^{\sfsd}\bigl((\bs_{\ini},X_{\ini});(s,x)\bigr)
+\cL_n^{\sfsd}\bigl((s,x);(s,x')\bigr)\\
&\qquad+\cL_n^{\sfsd}\bigl((s,x')_n^{\uparrow};(\bs_{\out},X_{\out})\bigr)
-c_n\bigg)\,dx'.
\end{align*}
Integrating over all $x'\geq x$ and applying
\eqref{equ:semi-discrete-polymer:metric-composition} gives the desired identity.
The third identity is proved in the same way, with $s=\bs_{\ini}$.
\end{proof}
\subsection{Proof of Theorem~\ref{thm:all-polymers:LDP} for semi-discrete polymers}\label{sec:semi-discrete-polymer:proof}
In this subsection, we prove Theorem~\ref{thm:all-polymers:LDP} for semi-discrete polymers.
Throughout, we assume that the sequence $\{\cL_n^{\sfsd}\}_{n\ge1}$ converges in distribution to the directed landscape $\cL$ as random variables in $C(\R^4_+,\R)$.
This implies there exists a coupling of $\{\cL_n^{\sfsd}\}_{n=1}^\infty$ and ${\cL}$ such that almost surely
\begin{equation}\label{equ:semi-discrete-polymer:compact-convergence}
\textup{for any compact set }K\subset\mathbb{R}^4_+,\ \cL_n^{\sfsd}\ \textup{converges uniformly to }{\cL}\ \textup{on}\ K.
\end{equation}
Let $\Omega_0$ be the event that:
\begin{enumerate}
\item[(i)] $\cL_n^{\sfsd}\to\cL$ uniformly on compact subsets of $\R^4_+$
as in \eqref{equ:semi-discrete-polymer:compact-convergence};
\item[(ii)] $\cL$ satisfies the near-parabola bound \eqref{equ:DL:near_parabola}.
\end{enumerate}
By the preceding discussion and Proposition~\ref{prop:DL:near-parabola}, the event $\Omega_0$ has probability one.

In view of Lemma~\ref{lem:all-polymer:condition-to-LDP}, it therefore suffices to verify that
Conditions~\ref{cnd:all-polymer:finite-LDP-lower-bound}--\ref{cnd:all-polymer:initial-location}
are satisfied on $\Omega_0$.
For the remainder of this subsection, we fix an element $\omega\in\Omega_0$ and regard
$\cL$ and $\cL_n^{\sfsd}$ as deterministic functions.
    \subsubsection{Condition \ref{cnd:all-polymer:finite-LDP-lower-bound}}
\begin{proposition}\label{prop:semi-discrete-polymer:finite-LDP-lower-bound}
On the event $\Omega_0$, for any $u=( (T_{\ini},X_{\ini});(T_{\out},X_{\out}) )\in\R^4_+$, the semi-discrete polymer measure $\bP^{\sfsd}_{n,u}$ satisfies Condition \ref{cnd:all-polymer:finite-LDP-lower-bound}.
\end{proposition}

\begin{proof}
Fix $T_{\ini}<t_1<t_2<\dots<t_k<T_{\out}$ and fix open sets $U_1,U_2,\dots, U_k\subset\R$. It suffices to show that for any $x_j\in U_j$, $1\leq j\leq k$, we have
\begin{align*}
&\liminf_{n\to\infty}\log_{w_n}\left(\bP^{\sfsd}_{n,u}\left( \pi(t_j)\in U_j\ \textup{for }1\leq j\leq k \right)\right) 
\geq  -{\cL}((T_{\ini},X_{\ini});(T_{\out},X_{\out})) 
+\sum_{j=1}^{k+1} {\cL}((t_{j-1},x_{j-1});(t_j,x_j)).
\end{align*}
Here we adopt the convention that $(t_0,x_0)=(T_{\ini},X_{\ini})$ and $(t_{k+1},x_{k+1})=(T_{\out},X_{\out})$.
Fix $x_j\in U_j$ and $\varepsilon>0$ such that $B_{2\varepsilon}(x_j)\subset U_j$.  
Define the rounded times by $s_{n,j}= n^{-1}\lfloor nt_j\rfloor$. 
Let $\bs_{n,\ini}$ and $\bs_{n,\out}$ be given by the rounding setup. 
From the definition of $\bD^{\sfsd}_{n}([T_{\ini},T_{\out}],\R)$, for $n$ sufficiently large,
\begin{align*}
&\left\{ \pi\in\bD^{\sfsd}_{n}([T_{\ini},T_{\out}],\R)\, :\,  |\pi(s_{n,j})-x_{j}|<\varepsilon\ \textup{for }1\leq j\leq k\right\}\\
\subset&\left\{ \pi\in\bD^{\sfsd}_{n}([T_{\ini},T_{\out}],\R)\, :\,  \pi(t_j)\in U_j\ \textup{for }1\leq j\leq k\right\}.
\end{align*}
Consequently,
\begin{align*}
&\bP^{\sfsd}_{n,u}\left(\pi(t_j)\in U_j\ \textup{for }1\leq j\leq k\right)\\
\geq &\bP^{\sfsd}_{n,u}\left(|\pi(s_{n,j})-x_j|<\varepsilon\ \textup{for }1\leq j\leq k\right)\\
=&\int_{B_{\varepsilon}(x_1)\times\dots\times B_{\varepsilon}(x_k)} \exp_{w_n}\bigg(-\cL^{\sfsd}_n( (\bs_{n,\ini}, X_{\ini});(\bs_{n,\out}, X_{\out}) )+\cL^{\sfsd}_n( (\bs_{n,\ini}, X_{\ini});(s_{n,1}, x_1') )\\
&+\cL^{\sfsd}_n( (s_{n,k}, x_k')^{\uparrow}_n;(\bs_{n,\out}, X_{\out}) )+\sum_{j=1}^{k-1}\cL^{\sfsd}_n( (s_{n,j}, x_j')^{\uparrow}_n;(s_{n,j+1}, x_{j+1}') )\bigg)\prod_{j=1}^{k}dx_j'.
\end{align*}
Taking $\log_{w_n}$ and letting $n\to\infty$, we obtain
\begin{align*}
&\liminf_{n\to\infty}\log_{w_n}\bP^{\sfsd}_{n,u}\left(\pi(t_j)\in U_j\ \textup{for }1\leq j\leq k\right)\\
\geq &-\cL( (T_{\ini},X_{\ini});(T_{\out},X_{\out}) ) +\inf_{ x'_j\in B_\varepsilon(x_j)}\sum_{j=1}^{k+1} {\cL}((t_{j-1},x'_{j-1});(t_j,x'_j)).
\end{align*}
Here we adopt the convention $(t_0,x'_0)=(T_{\ini},X_{\ini})$ and $(t_{k+1},x_{k+1}')=(T_{\out},X_{\out})$. 
Sending $\varepsilon\to 0$ yields the desired inequality.
\end{proof}    
    
    \subsubsection{Condition \ref{cnd:all-polymer:finite-LDP-upper-bound}}
\begin{proposition}\label{prop:semi-discrete-polymer:finite-LDP-upper-bound}
On the event $\Omega_0$, for any $u=( (T_{\ini},X_{\ini});(T_{\out},X_{\out}) )\in\R^4_+$, the semi-discrete polymer measure $\bP^{\sfsd}_{n,u}$ satisfies Condition \ref{cnd:all-polymer:finite-LDP-upper-bound}.
\end{proposition}
\begin{proof}
Let $\bs_{n,\ini}$ and $\bs_{n,\out}$ be given by the rounding setup. Set $s_{n,j}=n^{-1}\lfloor nt_j  \rfloor$.
Let $K^\varepsilon=\{x: \textup{dist}(x,K)\leq \varepsilon\}$.
It is straightforward to check that, for $n$ large enough,
\begin{align*}
\left\{ \pi\in\bD^{\sfsd}_{n}([T_{\ini},T_{\out}],\R)\, :\,  \pi(t_j)\in K_j\ \textup{for }1\leq j\leq k\right\}\subset \left\{ \pi\in\bD^{\sfsd}_{n}([T_{\ini},T_{\out}],\R)\, :\,  \pi(s_{n,j})\in K_{j}^\varepsilon\ \textup{for }1\leq j\leq k\right\}.
\end{align*}
Consequently,
\begin{align*}
&\bP^{\sfsd}_{n,u}\left(\pi(t_j)\in K_j\ \textup{for }1\leq j\leq k\right)\\
\leq &\bP^{\sfsd}_{n,u}\left(\pi(s_{n,j})\in K_j^{\varepsilon}\ \textup{for }1\leq j\leq k\right)\\
\leq & \sup_{x_j\in K_j^\varepsilon} \exp_{w_n}\bigg(-\cL^{\sfsd}_n( (\bs_{n,\ini}, X_{\ini});(\bs_{n,\out}, X_{\out}) )+\cL^{\sfsd}_n( (\bs_{n,\ini}, X_{\ini});(s_{n,1}, x_{1}) )\\
&+\cL^{\sfsd}_n( (s_{n,k}, x_{k})^{\uparrow}_n;(\bs_{n,\out}, X_{\out}) )+\sum_{j=1}^{k-1}\cL^{\sfsd}_n( (s_{n,j}, x_{j})^{\uparrow}_n;(s_{n,j+1}, x_{j+1}) )\bigg)\times\prod_{j=1}^k |K_j^\varepsilon|.
\end{align*}
Taking $\log_{w_n}$, letting $n\to\infty$, and using the definition of
$\Omega_0$, we obtain
\begin{align*}
&\limsup_{n\to\infty}\log_{w_n}\bP^{\sfsd}_{n,u}\left(\pi(t_j)\in K_j\ \textup{for }1\leq j\leq k\right)\\
\leq &-{\cL}((T_{\ini},X_{\ini});(T_{\out},X_{\out}))+\sup_{x_j\in K^{\varepsilon}_j}\sum_{j=1}^{k+1} {\cL}((t_{j-1},x_{j-1});(t_j,x_j)). 
\end{align*}
Here we adopt the convention that $(t_0,x_0)=(T_{\ini},X_{\ini})$ and $(t_{k+1},x_{k+1})=(T_{\out},X_{\out})$.
Letting $\varepsilon\to 0$ yields the desired inequality.
\end{proof}
    \subsubsection{Condition \ref{cnd:all-polymer:sup-bound}}
\begin{proposition}\label{prop:semi-discrete-polymer:sup-bound}
On the event $\Omega_0$, for any $u=( (T_{\ini},X_{\ini});(T_{\out},X_{\out}) )\in\R^4_+$, the semi-discrete polymer measure $\bP^{\sfsd}_{n,u}$ satisfies Condition \ref{cnd:all-polymer:sup-bound}.
\end{proposition}  
 
To verify Condition~\ref{cnd:all-polymer:sup-bound}, we need the following auxiliary lemma.
This lemma provides a uniform exponential bound controlling deviations of the polymer path away from its endpoints.
It formalizes the simple observation that, by the near-parabola
bound \eqref{equ:DL:near_parabola}, paths that deviate far from their endpoints
pay a large quadratic cost.

\begin{lemma}\label{lem:semi-discrete-polymer:away-from-endpoint}
Fix $M,b,\tau>0$. There exist constants $C_3=C_3(M)$, $n_0=n_0(M,b,\tau)$, and a sequence $\varepsilon_n=\varepsilon_n(M,b,\tau)$ with $\varepsilon_n\to 0$ as $n\to \infty$ such that the following statement holds. Given $n\geq n_0$ and $u=((T_{\ini},X_{\ini});(T_{\out},X_{\out}))\in\mathbb{R}^4_+$ that satisfies $|T_{\ini}|,|T_{\out}|,|X_{\ini}|,|X_{\out}|\leq M$, $T_{\out}-T_{\ini}\geq \tau$, and $|X_{\out}-X_{\ini}|\leq b$, we have
\begin{align}\label{equ:semi-discrete-polymer:away-from-endpoint}
\log_{w_n}\bP^{\sfsd}_{n,u}\left(\sup_{t\in [T_{\ini},T_{\out}]}|\pi(t)-X_{\ini}|\geq 5b\right)\leq -\frac{b^2}{ 2(T_{\out}-T_{\ini})}+C_3(b+1)+\varepsilon_n.
\end{align}
\end{lemma}   
\begin{proof}
Fix $M,b,\tau>0$ and let $u=((T_{\ini},X_{\ini});(T_{\out},X_{\out}))$ satisfy the stated assumptions.
Let $\bs_{\ini}$, $\bs_{\out}$, and $m$ be given as in the rounding setup and set $\bar{u}=((\bs_{\ini},X_{\ini});(\bs_{\out},X_{\out}))$. 
Then for $n$ large enough, depending on $M,b,\tau$, it holds that
\begin{align*}
|\bs_{\ini}|, |\bs_{\out}|, |X_{\ini}|, |X_{\out}|\leq 2M,\ 
\bs_{\out}-\bs_{\ini}\geq 2^{-1}\tau,\ \textup{and } |X_{\ini}-X_{\out}|\leq b.
\end{align*}
It therefore suffices to show that, under these conditions,
\begin{align}\label{mid:sd:away-from-endpoint:1}
\log_{w_n}\bP_{n,\bar{u}}^{\sfsd}\left(\sup_{s\in [\bs_{\ini},\bs_{\out})\cap n^{-1}\Z}|\pi(s)-X_{\ini}|\geq 4b\right)\leq -\frac{3b^2}{ 4(\bs_{\out}-\bs_{\ini})}+C_3(b+1)+\varepsilon_n.
\end{align}

From \eqref{equ:DL:near_parabola}, there exists $C_3=C_3(M)$ such that for any $((t_1,x_1);(t_2,x_2))\in\mathbb{R}^4_+$ with $|t_i|\leq 9M+1$ and $|x_i|\leq M+4b+1$, we have
\begin{equation}\label{mid:sd:away-from-endpoint:2}
\left|{\cL}((t_1,x_1);(t_2,x_2))+\frac{(x_2-x_1)^2}{t_2-t_1}\right|\leq \frac{1}{4} C_3(b+1).
\end{equation}
Set $p_{\ini} =(\bs_{\ini}, X_{\ini})$, $p_{\out}=(\bs_{\out},X_{\out})$. For $n$ large enough, 
\begin{align*}
&\bP_{n,\bar{u}}^{\sfsd}\left(\sup_{s\in [\bs_{\ini},\bs_{\out})\cap n^{-1}\Z}|\pi(s)-X_{\ini}|\geq 4b\right)\\
\leq &\bP_{n,\bar{u}}^{\sfsd}\left(\pi(s-)\leq X_{\ini}+4b\leq \pi(s)\ \textup{for some }s\in [\bs_{\ini},\bs_{\out})\cap n^{-1}\Z  \right)\\
+&\bP_{n,\bar{u}}^{\sfsd}\left(\pi(s)\in [X_{\ini}-4b,X_{\ini}-3b]\ \textup{for some }s\in [\bs_{\ini},\bs_{\out})\cap n^{-1}\Z  \right).
\end{align*}
We now justify this inequality.
By Definition~\ref{def:semi-discrete-polymer:path-space}, we have
$\pi(s-)\leq \pi(s-n^{-1})$ for all $s\in(\bs_{\ini},\bs_{\out}]\cap n^{-1}\Z$.
Moreover, by Definition~\ref{def:semi-discrete-polymer-measure},
the measure $\bP^{\sfsd}_{n,\bar{u}}$ is supported on paths satisfying
$\pi(s-)\leq \pi(s)$ for all $s$.
Consequently, the event ${\pi(s)\geq X_{\ini}+4b}$ can only occur if there exists
some $s'\leq s$, with $s'\in n^{-1}\Z$, such that
\[
\pi(s'-)\leq X_{\ini}+4b\leq \pi(s').
\]
This yields the first probability on the right-hand side.
Similarly, the event ${\pi(s)\leq X_{\ini}-4b}$ can only occur if there exists
some $s'<s$, with $s'\in n^{-1}\Z$, such that $
X_{\ini}-4b\leq \pi(s')\leq X_{\ini}-3b,$ 
which gives rise to the second probability.
 
At each horizontal cut we use $\cL_n^{\sfsd}(p;r)+\cL_n^{\sfsd}(r;q)\leq\cL_n^{\sfsd}(p;q)+c_n$, by Lemma~\ref{lem:semi-discrete-polymer:pass-through-pt}. We absorb the resulting $O(n^{-1/3}\log n)$ errors in $\varepsilon_n$.
From Lemma~\ref{lem:semi-discrete-polymer:pass-through-pt}, we obtain
\begin{align*}
\bP_{n,\bar{u}}^{\sfsd}\left(\sup_{s\in [\bs_{\ini},\bs_{\out})\cap n^{-1}\Z}|\pi(s)-X_{\ini}|\geq 4b\right)\leq \mathrm{I}_1+\mathrm{I}_2,
\end{align*}
where
\begin{align*}
\mathrm{I}_1= & m\max_{s\in [\bs_{\ini},\bs_{\out})\cap n^{-1}\Z}\exp_{w_n}(- \cL_n^{\sfsd}(p_{\ini};p_{\out})+\cL_n^{\sfsd}(p_{\ini};(s,X_{\ini}+4b))+\cL_n^{\sfsd}((s,X_{\ini}+4b);p_{\out})-c_n),\\
\mathrm{I}_2=&bm\max_{\substack{s\in [\bs_{\ini},\bs_{\out})\cap n^{-1}\Z\\ X_{\ini}-4b\leq x\leq X_{\ini}-3b  }}\exp_{w_n}(- \cL_n^{\sfsd}(p_{\ini};p_{\out})+\cL_n^{\sfsd}(p_{\ini};(s,x))+\cL_n^{\sfsd}((s,x)^{\uparrow}_n;p_{\out})).
\end{align*}
It is then sufficient to show that $\log_{w_n}\mathrm{I}_1$ and $\log_{w_n}\mathrm{I}_2$ are bounded from above by
\begin{equation}
-\frac{3b^2}{4( \bs_{\out}-\bs_{\ini})}+C_3(b+1)+\varepsilon_n-\log_{w_n}2.
\end{equation}
We present the proof for $\mathrm{I}_2$. The argument for $\mathrm{I}_1$ is similar. Let
\begin{align*}
\varepsilon_{n,0}=&\log_{w_n} m+ \log_{w_n}b,\\
\varepsilon_{n,1}=&\max_{\substack{ (s_i,x_i)\in \Lambda_n^{\sfsd}, |s_i|\leq 9M+1, |x_i|\leq M+4b+1\\ s_2-s_1\geq \tau/8}   }\left|{\cL}((s_1,x_1);(s_2,x_2))-\cL_n^{\sfsd}((s_1,x_1);(s_2,x_2))\right|.
\end{align*}
Denote $\bs_{\out}-\bs_{\ini}={\Delta}$.  Bounding $-\cL(p_{\ini};p_{\out})$ using \eqref{mid:sd:away-from-endpoint:2}, we have
\begin{align}\label{mid:sd:away-from-endpoint:3}
\log_{w_n}\mathrm{I}_2\leq \frac{b^2}{\Delta}+\frac{1}{4}C_3(b+1)+\varepsilon_{n,0}+\varepsilon_{n,1}+\max_{\substack{s\in [\bs_{\ini},\bs_{\out})\cap n^{-1}\Z\\ X_{\ini}-4b\leq x\leq X_{\ini}-3b  }}\left(\cL_n^{\sfsd}(p_{\ini};(s,x))+\cL_n^{\sfsd}((s,x)^{\uparrow}_n;p_{\out})\right)
\end{align}
To bound the last term in \eqref{mid:sd:away-from-endpoint:3}, we consider the cases $s\in [\bs_{\ini},\bs_{\ini}+2^{-1}\Delta]$ and $s\in [\bs_{\ini}+2^{-1}\Delta,\bs_{\out})$.

Suppose $s\in [\bs_{\ini},\bs_{\ini}+2^{-1}\Delta]$ and $X_{\ini}-4b\leq x\leq X_{\ini}-3b$. Set $q_{\out}=(\bs_{\out}+4\Delta,X_{\ini})$. We compute 
\begin{align*}
&\cL_n^{\sfsd}(p_{\ini};(s,x))+\cL_n^{\sfsd}((s,x)^{\uparrow}_n;p_{\out})\\
=&\bigg(\cL_n^{\sfsd}(p_{\ini};(s,x))+\cL_n^{\sfsd}((s,x);q_{\out})\bigg)+\bigg(-\cL_n^{\sfsd}((s,x);q_{\out})+\cL_n^{\sfsd}((s,x)^{\uparrow}_n;p_{\out})\bigg)\\
\leq &  \cL_n^{\sfsd}(p_{\ini};q_{\out})+c_n+\bigg(-\cL_n^{\sfsd}((s,x);q_{\out})+\cL_n^{\sfsd}((s,x)^{\uparrow}_n;p_{\out})\bigg).
\end{align*}
Define
\begin{align*}
\varepsilon_{n,2}=\max_{\substack{ (s_i,x_i)\in \Lambda_n^{\sfsd}, |s_i|\leq 9M+1, |x_i|\leq M+4b+1\\ s_2-s_1\geq \tau/8}   }&\left|\cL( (s_1,x_1);(s_2,x_2) )-\cL( (s_1,x_1)^{\uparrow}_n;(s_2,x_2) )\right|.
\end{align*}
Using the definition of $\varepsilon_{n,1}$ and $\varepsilon_{n,2}$, we have
\begin{align*}
\cL_n^{\sfsd}(p_{\ini};(s,x))+\cL_n^{\sfsd}((s,x)^{\uparrow}_n;p_{\out})\leq {\cL} (p_{\ini};q_{\out})+\bigg(-{\cL} ((s,x);q_{\out})+{\cL} ((s,x);p_{\out})\bigg)+3\varepsilon_{n,1}+\varepsilon_{n,2}+|c_n|.
\end{align*}
In view of \eqref{mid:sd:away-from-endpoint:2}, we have
\begin{align*}
&{\cL} (p_{\ini};q_{\out})+\bigg(-{\cL} ((s,x);q_{\out})+{\cL} ((s,x);p_{\out})\bigg) 
\leq 
\frac{3}{4}C_3(b+1)+\left( \frac{(x-X_{\ini})^2}{\bs_{\out}+4{\Delta}-s}-\frac{(x-X_{\out})^2}{\bs_{\out}-s} \right).
\end{align*}
Using $\bs_{\out}+4{\Delta}-s\geq 4{\Delta}$, $\bs_{\out}-s\leq {\Delta}$, $|X_{\out}-X_{\ini}|\leq b$, and $|x-X_{\ini}|\geq 3b$, we bound
\begin{align*}
 \frac{(x-X_{\ini})^2}{\bs_{\out}+4{\Delta}-s}-\frac{(x-X_{\out})^2}{\bs_{\out}-s}  \leq &\frac{1}{4{\Delta}}\left( {(x-X_{\ini})^2} -4 {(x-X_{\out})^2}  \right)\leq -\frac{7b^2}{4\Delta}. 
\end{align*}
Consequently,
\begin{equation}\label{mid:sd:away-from-endpoint:4}
\max_{\substack{s\in [\bs_{\ini},\bs_{\ini}+2^{-1}\Delta]\cap n^{-1}\Z\\ X_{\ini}-4b\leq x\leq X_{\ini}-3b  }}\left(\cL_n^{\sfsd}(p_{\ini};(s,x))+\cL_n^{\sfsd}((s,x)^{\uparrow}_n;p_{\out})\right)\leq -\frac{7b^2}{4\Delta}+\frac{3}{4}C_3(b+1)+3\varepsilon_{n,1}+\varepsilon_{n,2}+|c_n|.
\end{equation}

Next, suppose $s\in [\bs_{\ini}+2^{-1}\Delta,\bs_{\out})$ and $X_{\ini}-4b\leq x\leq X_{\ini}-3b$. Set $q_{\ini}=(\bs_{\ini}-4\Delta,X_{\out})$. We compute
\begin{align*}
&\cL_n^{\sfsd}(p_{\ini};(s,x))+\cL_n^{\sfsd}((s,x)^{\uparrow}_n;p_{\out})\\
=&\bigg(\cL_n^{\sfsd}(q_{\ini};(s,x)^{\uparrow}_n)+\cL_n^{\sfsd}((s,x)^{\uparrow}_n;p_{\out})\bigg)+\bigg(-\cL_n^{\sfsd}(q_{\ini};(s,x)^{\uparrow}_n)+\cL_n^{\sfsd}(p_{\ini};(s,x))\bigg)\\
\leq &  \cL_n^{\sfsd}(q_{\ini};p_{\out})+c_n+\bigg(-\cL_n^{\sfsd}(q_{\ini};(s,x)^{\uparrow}_n)+\cL_n^{\sfsd}(p_{\ini};(s,x))\bigg)
\end{align*}
By the definitions of $\varepsilon_{n,1}$ and $\varepsilon_{n,2}$,
\begin{align*}
&\cL_n^{\sfsd}(p_{\ini};(s,x))+\cL_n^{\sfsd}((s,x)^{\uparrow}_n;p_{\out})\leq {\cL} (q_{\ini};p_{\out})+\bigg(-{\cL} (q_{\ini};(s,x))+{\cL} (p_{\ini};(s,x))\bigg)+3\varepsilon_{n,1}+\varepsilon_{n,2}+|c_n|.
\end{align*}
Applying \eqref{mid:sd:away-from-endpoint:2} yields
\begin{align*}
{\cL} (q_{\ini};p_{\out})+\bigg(-{\cL} (q_{\ini};(s,x))+{\cL} (p_{\ini};(s,x))\bigg)\leq  \frac{3}{4}C_3(b+1)+\left( \frac{(x-X_{\out})^2}{s-\bs_{\ini}+4{\Delta}}-\frac{(x-X_{\ini})^2}{s-\bs_{\ini}} \right).
\end{align*}
Using $s-\bs_{\ini}+4{\Delta}\geq 4{\Delta}$, $s-\bs_{\ini}\leq {\Delta}$, $|X_{\out}-X_{\ini}|\leq b$, and $|x-X_{\ini}|\geq 3b$, we bound
\begin{align*}
  \frac{(x-X_{\out})^2}{s-\bs_{\ini}+4{\Delta}}-\frac{(x-X_{\ini})^2}{s-\bs_{\ini}}   \leq \frac{1}{4{\Delta}}\left( {(x-X_{\out})^2} -4 {(x-X_{\ini})^2}  \right)\leq -\frac{5b^2}{\Delta}.
\end{align*}
Consequently,
\begin{align}\label{mid:sd:away-from-endpoint:5}
\max_{\substack{s\in [\bs_{\ini}+2^{-1}\Delta,\bs_{\out})\cap n^{-1}\Z\\ X_{\ini}-4b\leq x\leq X_{\ini}-3b  }}\left(\cL_n^{\sfsd}(p_{\ini};(s,x))+\cL_n^{\sfsd}((s,x)^{\uparrow}_n;p_{\out})\right)\leq -\frac{5b^2}{\Delta}+\frac{3}{4}C_3(b+1)+3\varepsilon_{n,1}+\varepsilon_{n,2}+|c_n|.
\end{align}
Then we obtain the desired bound for $\log_{w_n}\mathrm{I}_2$ by combining \eqref{mid:sd:away-from-endpoint:3}, \eqref{mid:sd:away-from-endpoint:4} and \eqref{mid:sd:away-from-endpoint:5}.
\end{proof}
    
\begin{proof}[Proof of Proposition~\ref{prop:semi-discrete-polymer:sup-bound}]
For fixed $u$, take $M$ large enough to contain the endpoints and $\tau=T_{\out}-T_{\ini}$. As $b\to\infty$ the quadratic term dominates the linear error in Lemma~\ref{lem:semi-discrete-polymer:away-from-endpoint}, proving Proposition~\ref{prop:semi-discrete-polymer:sup-bound}.
\end{proof}

    \subsubsection{Condition \ref{cnd:all-polymer:MOC-bound}}
    \begin{proposition}\label{prop:semi-discrete-polymer:MOC-bound}
On the event $\Omega_0$, for any $u=( (T_{\ini},X_{\ini});(T_{\out},X_{\out}) )\in\R^4_+$, the semi-discrete polymer measure $\bP^{\sfsd}_{n,u}$ satisfies Condition \ref{cnd:all-polymer:MOC-bound}.
\end{proposition} 

Throughout this subsubsection, we fix
$u=((T_{\ini},X_{\ini});(T_{\out},X_{\out}))\in\R^4_+$. 
For any $\delta>0$, we denote $k(\delta)=\left\lfloor\frac{8(T_{\out}-T_{\ini})}{7\delta} \right\rfloor$ and let ${t}_j(\delta)=T_{\ini}+j(T_{\out}-T_{\ini})/k(\delta)$ for $0\leq j\leq k(\delta).$  For $0\leq j\leq k(\delta)$, set
\[
s_{n,j}(\delta)=n^{-1}\lfloor n t_j(\delta) \rfloor.
\]  
Thus $s_{n,j}(\delta)$ are lattice times in $n^{-1}\mathbb Z$  with consecutive gaps of order $\delta$.
It is straightforward to verify that, for $\delta$ sufficiently small and
$n$ sufficiently large (which we assume for the remainder of the argument),
\begin{equation}\label{equ:semi-discrete-polymer:time-gap}
s_{n,1}(\delta)-T_{\ini},\ T_{\out}-s_{n,k(\delta)-1}(\delta),\ s_{n,j}(\delta)-s_{n,j-1}(\delta),\ t_{j}(\delta)-t_{j-1}(\delta) \in \left[\frac{3\delta}{4},  \frac{5\delta}{4}\right],
\end{equation}
for all $2\leq j\leq k(\delta)-1$.

We introduce the events
\begin{align*}
\mathsf{A}_{n,1}(\varepsilon,\delta)=&\left\{\pi\in\bD^{\sfsd}_{n}([T_{\ini},T_{\out}],\R)\, :\,  \sup_{t\in [T_{\ini},{s}_{n,1}(\delta)]} \left|\pi(t)-X_{\ini} \right|\geq \varepsilon\right\},\\
\mathsf{A}_{n,k(\delta)}(\varepsilon,\delta)=&\left\{\pi\in\bD^{\sfsd}_{n}([T_{\ini},T_{\out}],\R)\, :\,  \sup_{t\in [{s}_{n,k(\delta)-1}(\delta),T_{\out}]} \left|\pi(t)-\pi({s}_{n,k(\delta)-1}(\delta)-)\right|\geq \varepsilon\right\},\\
\mathsf{A}_{n,j}(\varepsilon,\delta)=&\left\{\pi\in\bD^{\sfsd}_{n}([T_{\ini},T_{\out}],\R)\, :\,  \sup_{t\in [{s}_{n,j-1}(\delta),{s}_{n,j}(\delta)]} \left|\pi(t)-\pi({s}_{n,j-1}(\delta)-)\right|\geq \varepsilon\right\},
\end{align*}
for $2\leq j\leq k(\delta)-1$. 
The events $\mathsf{A}_{n,j}(\varepsilon,\delta)$ record the occurrence of an oscillation of size at least $\varepsilon$ on the corresponding short time interval.

\begin{lemma}\label{lem:semi-discrete-polymer:Aj}
For any $\varepsilon>0$ and $a\geq 0$, there exists $\delta_3=\delta_3(\varepsilon,a)\in (0,1]$ such that for any $0<\delta\leq \delta_3$ and $1\leq j\leq k(\delta)$, we have
\begin{align}\label{equ:semi-discrete-polymer:Aj}
\limsup_{n\to\infty}\log_{w_n}\bP^{\sfsd}_{n,u}\left( \mathsf{A}_{n,j}(\varepsilon,\delta) \right)\leq -a.
\end{align}
\end{lemma}
\begin{proof}[Proof of Proposition~\ref{prop:semi-discrete-polymer:MOC-bound}]
For any $\varepsilon,\delta>0$ and $n\in\N$ such that \eqref{equ:semi-discrete-polymer:time-gap} holds, it is straightforward to check that
\begin{align*}
\bigcap_{j=1}^{k(\delta)}  \mathsf{A}^{\textup{c}}_{n,j}(\varepsilon/6,\delta)\subset \left\{ \pi\in\bD^{\sfsd}_{n}([T_{\ini},T_{\out}],\R)\, :\, \sup_{t,t'\in [T_{\ini},T_{\out}], |t-t'|< \delta}|\pi(t)-\pi(t')|< \varepsilon \right\}.
\end{align*}
Taking complement, we get
\begin{align*}
\left\{ \pi\in\bD^{\sfsd}_{n}([T_{\ini},T_{\out}],\R)\, :\, \sup_{t,t'\in [T_{\ini},T_{\out}], |t-t'|< \delta}|\pi(t)-\pi(t')|\geq \varepsilon \right\}\subset \bigcup_{j=1}^{k(\delta)}  \mathsf{A}_{n,j}(\varepsilon/6,\delta).
\end{align*}
Then \eqref{equ:all-polymer:MOC-bound} follows from Lemma~\ref{lem:semi-discrete-polymer:Aj}.
\end{proof}
It remains to prove Lemma~\ref{lem:semi-discrete-polymer:Aj}. 
Define	
\begin{align*}
\mathsf{D}_{n,1}(\varepsilon,\delta)=&\left\{\pi\in\bD^{\sfsd}_{n}([T_{\ini},T_{\out}],\R)\, :\,  \left|X_{\ini} -\pi({s}_{n,1}(\delta))\right|\geq \varepsilon \right\},\\
\mathsf{D}_{n,k(\delta)}(\varepsilon,\delta)=&\left\{\pi\in\bD^{\sfsd}_{n}([T_{\ini},T_{\out}],\R)\, :\,  \left|\pi(s_{n,k(\delta)-1}(\delta)-) -X_{\out}\right|\geq \varepsilon \right\},\\
\mathsf{D}_{n,j}(\varepsilon,\delta)=&\left\{\pi\in\bD^{\sfsd}_{n}([T_{\ini},T_{\out}],\R)\, :\,  \left|\pi({s}_{n,j-1}(\delta)-)-\pi({s}_{n,j}(\delta))\right|\geq \varepsilon \right\},
\end{align*}
for $2\leq j\leq k(\delta)-1$. 
The events $\mathsf{D}_{n,j}(\varepsilon,\delta)$ record large endpoint discrepancies on the short time intervals. 
We first bound these events and then use them to control the full local oscillation events $\mathsf{A}_{n,j}(\varepsilon,\delta)$.

\begin{lemma}\label{lem:semi-discrete-polymer:Dj}
For any $\varepsilon>0$ and $a\geq 0$, there exists $\delta_4=\delta_4(\varepsilon,a)\in (0,1]$ such that for any $0<\delta\leq \delta_4$ and $1\leq j\leq k(\delta)$, we have
\begin{align}\label{equ:semi-discrete-polymer:Dj}
\limsup_{n\to\infty}\log_{w_n}\bP^{\sfsd}_{n,u}\left( \mathsf{D}_{n,j}(\varepsilon, \delta) \right)\leq -a.
\end{align}
\end{lemma}
\begin{proof}
Fix $\varepsilon>0$, $a\geq 0$. For $b\geq 0$, set
\begin{align*}
\mathsf{B}_{n}(b)=\left\{ \pi\in\bD^{\sfsd}_{n}([T_{\ini},T_{\out}],\R)\, :\, \sup_{t\in [T_{\ini},T_{\out}]}|\pi(t)|\geq b \right\}. 
\end{align*}
From Proposition~\ref{prop:semi-discrete-polymer:sup-bound}, there exists $b_1=b_1(a)$ such that
\begin{align}\label{equ:semi-discrete-polymer:B}
\limsup_{n\to\infty}\log_{w_n}\bP^{\sfsd}_{n,u}\left( \mathsf{B}_{n}(b_1)\right)\leq -a.
\end{align}
From \eqref{equ:DL:near_parabola}, there exists $C_4=C_4(a)>0$ such that for all $(t_1,x_1)$, $(t_2,x_2)\in [T_{\ini},T_{\out}]\times [-2b_1,2b_1]$ with $t_1<t_2$, we have 
\begin{align}\label{mid:sd:Dj:1}
\left| {\cL}((t_1,x_1);(t_2,x_2))+\frac{(x_2-x_1)^2}{t_2-t_1}\right|\leq  C_4.
\end{align}
Let $\delta_4>0$ be small enough such that
\begin{align*}
\frac{\varepsilon^2}{5\delta_4}\geq 4C_4+\frac{(X_{\out}-X_{\ini})^2}{T_{\out}-T_{\ini}}+a 
\end{align*}
holds. 
Fix $\delta$ with $0< \delta\leq \delta_4$ and $1\leq j\leq k(\delta)$. We aim to show \eqref{equ:semi-discrete-polymer:Dj} holds. From \eqref{equ:semi-discrete-polymer:B}, it suffices to show
\begin{align}\label{mid:sd:Dj:2}
\limsup_{n\to\infty}\log_{w_n}\bP^{\sfsd}_{n,u}\left( \mathsf{B}_{n}^\textup{c}(b_1) \cap \mathsf{D}_{n,j}(\varepsilon,\delta)\right)\leq -a.
\end{align}

We begin with the case $2\leq j\leq k(\delta)-1$. For simplicity, we write $t_{j-1},\ t_{j},\ {s}_{n,j-1}$, ${s}_{n,j}$, and $k$ for $t_{j-1}(\delta),\ t_{j}(\delta),\ {s}_{n,j-1}(\delta)$, ${s}_{n,j}(\delta)$, and $k(\delta)$ respectively.  
Let
\begin{align*}
J=&\left\{(x,x')\, :\, |x|, |x'|\leq b_1,\ |x-x'|\geq 2^{-1}\varepsilon\right\}.
\end{align*}
Then for $n$ large enough, we have
\begin{align*}
&\bP^{\sfsd}_{n,u}\left( \mathsf{B}_{n}^\textup{c}(b_1) \cap \mathsf{D}_{n,j}(\varepsilon,\delta)\right)\\
\leq &\bP^{\sfsd}_{n,u}\left(\pi({s}_{n,j-1}-n^{-1})=x,\ \pi({s}_{n,j})=x'\ \textup{for some }(x,x')\in J   \right)\\
\leq & \int_{(x,x')\in J}\exp_{w_n}\bigg(-\cL^{\sfsd}_n((\bs_{n,\ini},X_{\ini});(\bs_{n,\out},X_{\out}))+\cL^{\sfsd}_n((\bs_{n,\ini},X_{\ini});({s}_{n,j-1}-n^{-1},x))\\
&\qquad\qquad+\cL^{\sfsd}_n(({s}_{n,j-1}-n^{-1},x)^{\uparrow}_n;(s_{n,j},x'))+\cL^{\sfsd}_n((s_{n,j},x')^{\uparrow}_n;(\bs_{n,\out},X_{\out}))\bigg)\, dxdx'.
\end{align*}
Therefore,
\begin{align*}
&\log_{w_n}\bP^{\sfsd}_{n,u}\left( \mathsf{B}_{n}^\textup{c}(b_1) \cap \mathsf{D}_{n,j}(\varepsilon,\delta)\right)\\
\leq &-\cL^{\sfsd}_n((\bs_{n,\ini},X_{\ini});(\bs_{n,\out},X_{\out}))+\log_{w_n}|J|+\max_{(x,x')\in J}\bigg(\cL^{\sfsd}_n((\bs_{n,\ini},X_{\ini});({s}_{n,j-1}-n^{-1},x))\\
&\qquad\qquad\qquad\qquad +\cL^{\sfsd}_n(({s}_{n,j-1}-n^{-1},x)^{\uparrow}_n;(s_{n,j},x'))+\cL^{\sfsd}_n((s_{n,j},x')^{\uparrow}_n;(\bs_{n,\out},X_{\out}))\bigg)
\end{align*}
Taking $n\to\infty$, we get
\begin{align*}
&\limsup_{n\to\infty}\log_{w_n}\bP^{\sfsd}_{n,u}\left( \mathsf{B}_{n}^\textup{c}(b_1) \cap \mathsf{D}_{n,j}(\varepsilon,\delta)\right)\\
\leq &-{\cL} ((T_{\ini},X_{\ini});(T_{\out},X_{\out}))+\max_{(x,x')\in J }\bigg({\cL} ((T_{\ini},X_{\ini});({t}_{j-1},x))+{\cL} (({t}_{j-1},x);({t}_{j},x'))+{\cL} (({t}_{j},x');(T_{\out},X_{\out}))\bigg).
\end{align*}
Using \eqref{mid:sd:Dj:1}, we have
\begin{align*}
 \limsup_{n\to\infty}\log_{w_n}\bP^{\sfsd}_{n,u}(\mathsf{B}_n^\textup{c}(b_1) \cap \mathsf{D}_{n,j}(\varepsilon,\delta))\leq& 4C_4- \min_{(x,x')\in J }\frac{(x'-x)^2}{t_{j}-t_{j-1}}+\frac{(X_{\out}-X_{\ini})^2}{T_{\out}-T_{\ini}} \\
\leq & 4C_4- \frac{\varepsilon^2}{5\delta}+\frac{(X_{\out}-X_{\ini})^2}{T_{\out}-T_{\ini}}\leq -a.
\end{align*}
This gives \eqref{mid:sd:Dj:2} and finishes the proof for the case $2\leq j\leq k(\delta)-1$.

Next, we turn to the case $j=1$. Then for $n$ large enough, we have
\begin{align*}
&\bP^{\sfsd}_{n,u}\left( \mathsf{B}_{n}^\textup{c}(b_1) \cap \mathsf{D}_{n,1}(\varepsilon,\delta)\right)\\
\leq &\bP^{\sfsd}_{n,u}\left( |\pi({s}_{n,1})|\leq b_1,\ |\pi({s}_{n,1})-X_{\ini}|\geq \varepsilon \right)\\
= &\int_{|x|\leq b_1,\ |x-X_{\ini}|\geq \varepsilon} \exp_{w_n}\bigg(-\cL^{\sfsd}_n((\bs_{n,\ini},X_{\ini});(\bs_{n,\out},X_{\out}))+\cL^{\sfsd}_n((\bs_{n,\ini},X_{\ini});({s}_{n,1},x))\\
&\qquad \qquad\qquad\qquad\qquad+\cL^{\sfsd}_n( ({s}_{n,1},x)^{\uparrow}_n;(\bs_{n,\out},X_{\out})) \bigg) \,dx.
\end{align*}
Therefore,   
\begin{align*}
 &\log_{w_n}\bP^{\sfsd}_{n,u}\left( \mathsf{B}_{n}^\textup{c}(b_1) \cap \mathsf{D}_{n,1}(\varepsilon,\delta)\right)\\ 
 \leq &-\cL^{\sfsd}_n((\bs_{n,\ini},X_{\ini});(\bs_{n,\out},X_{\out}))+\log_{w_n}|[-b_1,b_1]\setminus [X_{\ini}-\varepsilon,X_{\ini}+\varepsilon]|\\
 &+\max_{|x|\leq b_1,\ |x-X_{\ini}|\geq \varepsilon}\bigg(\cL^{\sfsd}_n((\bs_{n,\ini},X_{\ini});({s}_{n,1},x))+\cL^{\sfsd}_n( ({s}_{n,1},x)^{\uparrow}_n;(\bs_{n,\out},X_{\out}))\bigg).
\end{align*}
Taking $n\to\infty$, we get
\begin{align*}
&\limsup_{n\to\infty}\log_{w_n}\bP^{\sfsd}_{n,u}\left( \mathsf{B}_{n}^\textup{c}(b_1) \cap \mathsf{D}_{n,1}(\varepsilon,\delta)\right)\\
\leq &-{\cL} ((T_{\ini},X_{\ini});(T_{\out},X_{\out}))+\max_{|x|\leq b_1,\ |x-X_{\ini}|\geq \varepsilon}\bigg({\cL} ((T_{\ini},X_{\ini});({t}_{1},x))+{\cL} (({t}_{1},x);(T_{\out},X_{\out}))\bigg).
\end{align*}
Using \eqref{mid:sd:Dj:1}, we have
\begin{align*}
 \limsup_{n\to\infty}\log_{w_n}\bP^{\sfsd}_{n,u}(\mathsf{B}_n^\textup{c}(b_1) \cap \mathsf{D}_{n,1}(\varepsilon,\delta))\leq&3C_4- \frac{4\varepsilon^2}{5\delta}+\frac{(X_{\out}-X_{\ini})^2}{T_{\out}-T_{\ini}}\leq -a.
\end{align*}
This gives \eqref{mid:sd:Dj:2} and finishes the proof for the case $j=1$.

The proof for the case $j=k(\delta)$ is similar and is omitted.
\end{proof}

\begin{proof}[Proof of Lemma~\ref{lem:semi-discrete-polymer:Aj}]
Fix $\varepsilon>0$ and $a\geq 0$. Let $b_1=b_1(a)$ be the number such that \eqref{equ:semi-discrete-polymer:B} holds. Let $C_3=C_3(2b_1+|T_{\ini}|+|T_{\out}|+1)$ be given in Lemma~\ref{lem:semi-discrete-polymer:away-from-endpoint}. Let $\delta_3'=\delta_3'(\varepsilon,a)$ be the small number such that for all $0<\delta\leq \delta'_3$,
\begin{align}\label{mid:sd:Aj:1}
-\frac{2\varepsilon^2}{125\delta}+C_3\left(\frac{\varepsilon}{5}+1\right)\leq -a.
\end{align}
Let $\delta_3(\varepsilon,a)=\min\{\delta_4(\varepsilon/5,a),\delta_3'(\varepsilon,a)\}$, where $\delta_4$ is determined in Lemma~\ref{lem:semi-discrete-polymer:Dj}. 
Fix $0<\delta\leq \delta_3$ and $1\leq j\leq k(\delta)$. The goal is to show \eqref{equ:semi-discrete-polymer:Aj}. 

We present the proof for the cases $2\leq j\leq k(\delta)-1$. The argument for $j=1$ and $j=k(\delta)$ is similar, up to notation changes. For notation simplicity, we write ${s}_{n,j-1}$, ${s}_{n,j}$, and $k$ for ${s}_{n,j-1}(\delta)$, ${s}_{n,j}(\delta)$, and $k(\delta)$ respectively. In view of Lemma~\ref{lem:semi-discrete-polymer:Dj} and \eqref{equ:semi-discrete-polymer:B}, it suffices to show that
\begin{align}\label{mid:sd:Aj:2}
\limsup_{n\to\infty}\log_{w_n}\bP^{\sfsd}_{n,u}\left( \mathsf{A}_{n,j}(\varepsilon,\delta)\cap \mathsf{D}^{\textup{c}}_{n,j}(\varepsilon/5,\delta)\cap\mathsf{B}_n^{\textup{c}}(b_1) \right)\leq -a.
\end{align}

Let
\begin{align*}
Q=\left\{(x,x')\, :\, |x|, |x'|\leq 2b_1,\ |x-x'|\leq \frac{\varepsilon}{5}\right\}.
\end{align*}
By factorization of the joint density, the polymer kernel with endpoints $(s_{n,j-1},x)$ and $(s_{n,j},x')$ gives a version of the conditional law on this interval.
All suprema over $Q$ below are restricted to admissible endpoint pairs.
Since $\mathsf{D}^{\textup{c}}_{n,j}(\varepsilon/5,\delta)\cap\mathsf{B}_n^{\textup{c}}(b_1)$ implies $(\pi({s}_{n,j-1}-),\pi({s}_{n,j}))\in Q$, we have
\begin{align*}
&\bP^{\sfsd}_{n,u}\left( \mathsf{A}_{n,j}(\varepsilon,\delta)\cap \mathsf{D}^{\textup{c}}_{n,j}(\varepsilon/5,\delta)\cap\mathsf{B}_n^{\textup{c}}(b_1) \right)
\leq & \sup_{(x,x')\in Q}\bP^{\sfsd}_{n,u}\left( \mathsf{A}_{n,j}(\varepsilon,\delta)\, \bigg|\, \pi({s}_{n,j-1}-)=x, \pi({s}_{n,j})=x' \right).
\end{align*} 
Therefore, to prove \eqref{mid:sd:Aj:2}, it suffices to show
\begin{equation}
\limsup_{n\to\infty} \sup_{(x,x')\in Q}\log_{w_n}\bP^{\sfsd}_{n,u}\left( \mathsf{A}_{n,j}(\varepsilon,\delta)\, \bigg|\, \pi({s}_{n,j-1}-)=x, \pi({s}_{n,j})=x' \right)\leq -a.
\end{equation}
Applying  Lemma~\ref{lem:semi-discrete-polymer:away-from-endpoint} with $M=2b_1+|T_{\ini}|+|T_{\out}|+1$, $b=\frac{\varepsilon}{5}$, $\tau=\frac{3\delta}{4}$ and the choice of $\delta'_3$, we have
\begin{align*}
\limsup_{n\to\infty} \sup_{(x,x')\in Q} \log_{w_n}\bP^{\sfsd}_{n,u}\left( \mathsf{A}_{n,j}(\varepsilon,\delta)\, \bigg|\, \pi({s}_{n,j-1}-)=x, \pi({s}_{n,j})=x'  \right)\leq -\frac{2\varepsilon^2}{125\delta}+C_3\left(\frac{\varepsilon}{5}+1\right)\leq -a.
\end{align*}
 
\end{proof}
    \subsubsection{Condition \ref{cnd:all-polymer:initial-location}}
    \begin{proposition}\label{prop:semi-discrete-polymer:initial-location}
On the event $\Omega_0$, for any $u=( (T_{\ini},X_{\ini});(T_{\out},X_{\out}) )\in\R^4_+$, the semi-discrete polymer measure $\bP^{\sfsd}_{n,u}$ satisfies Condition \ref{cnd:all-polymer:initial-location}.
\end{proposition} 
\begin{proof}
Since $\bP^{\sfsd}_{n,u}(\pi(T_{\out})=X_{\out})=1$, \eqref{equ:all-polymer:end-location} holds. On the other hand, \eqref{equ:all-polymer:initial-location} is a direct consequence of Lemma~\ref{lem:semi-discrete-polymer:Aj} for $\mathsf{A}_{n,1}$.
\end{proof}

This completes the verification of Conditions~\ref{cnd:all-polymer:finite-LDP-lower-bound}-\ref{cnd:all-polymer:initial-location}, and hence finishes the proof of Theorem \ref{thm:all-polymers:LDP} in the semi-discrete setting.

\section{Continuum polymer}\label{sec:continuous-polymer}
In this section we verify the conditions of the abstract large deviation scheme for the continuum directed random polymer (CDRP). We introduce CDRP in Section~\ref{sec:continuous-polymer:model-definition} and prove Theorem~\ref{thm:continuous-polymers:LDP} in Section~\ref{sec:continuous-polymer:proof}.
\subsection{Continuum polymer and KPZ scaling}\label{sec:continuous-polymer:model-definition}

The continuum directed random polymer model (CDRP) was constructed in \cite{alberts2014continuum}. 

The continuum directed polymer free energy is a random continuous function $H^{\sfct}((t_1,x_1);(t_2,x_2))$ defined on $\R^4_+$. As shown in \cite[Theorem~3.1(vii)]{alberts2014continuum} (see also \cite[Lemma 3.12]{alberts2022greens}), $H^{\sfct}$ satisfies the metric Chapman–Kolmogorov property:
\begin{lemma}\label{lem:continuous-polymer:metric-composition-prescale}
Almost surely, for any $t_1<t_2<t_3$ and $x_1,x_3\in\R$,
\begin{equation}\label{equ:continuous-polymer:metric-composition-prescale}
\exp\left( H^{\sfct}((t_1,x_1);(t_3,x_3))\right)=\int_{\R}\exp\left( H^{\sfct}((t_1,x_1);(t_2,x_2))+ H^{\sfct}((t_2,x_2);(t_3,x_3))\right)\, dx_2.
\end{equation}
\end{lemma}
We now pass to the $1:2:3$ KPZ-scaled version of the continuum polymer free energy, which will be the object appearing in the LDP.
Fix constants 
\begin{align*}
a_1=2^{1/3},\ a_2=2^{1/3},\ a_3=0,\ a_4=0,\ a_5=2^{1/3}/24,
\end{align*}
and set $w_n=e^{a_1^{-1}n^{1/3}}$.
Define the scaling map $\Phi^{\sfct}_n:\R^2\to\R^2$ by
\begin{align}
\Phi^{\sfct}_n(t,x)=(nt,a_2n^{2/3}x+a_3nt).
\end{align}
For $((t_1,x_1);(t_2,x_2))\in\R^4_+$, define the rescaled free energy by
\begin{align*}
\cL^{\sfct}_n((t_1,x_1);(t_2,x_2))=&a_1n^{-1/3}H^{\sfct}\left( \Phi^{\sfct}_n(t_1,x_1);\Phi^{\sfct}_n(t_2,x_2) \right)\\
&+a_4 n^{1/3}(x_2-x_1)+a_5 n^{2/3}(t_2-t_1)+a_1n^{-1/3}\log(a_2n^{2/3}).
\end{align*}
The logarithmic term compensates for the change of variables in the Chapman--Kolmogorov identity  \eqref{equ:continuous-polymer:metric-composition} with scaled coordinates.
That is, almost surely for all $t_1<t_2<t_3$ and $x_1,x_3\in\R$,
\begin{equation}\label{equ:continuous-polymer:metric-composition}
\exp_{w_n}\left( \cL^{\sfct}_n((t_1,x_1);(t_3,x_3)) \right)=\int_{\R}\exp_{w_n}\left(  \cL^{\sfct}_n((t_1,x_1);(t_2,x_2))+\cL^{\sfct}_n((t_2,x_2);(t_3,x_3)) \right)\, dx_2.
\end{equation}
Here $\exp_{w_n}$ is defined in  \eqref{equ:exp-log-w}.

We next introduce the polymer path measure associated with $\cL^{\sfct}_n$ by specifying its finite-dimensional distributions. Fix $u=((T_{\ini},X_{\ini});(T_{\out},X_{\out}))\in\R^4_+$. From \eqref{equ:continuous-polymer:metric-composition}, for any $T_{\ini}<t_1<t_2<\dots<t_k<T_{\out}$, the function
\begin{equation}\label{equ:continuous-polymer:finite-d-marginal}
\begin{split}
(x_1,\dots,x_k)\mapsto \exp_{w_n}\bigg(&-\cL^{\sfct}_n((T_{\ini},X_{\ini});(T_{\out},X_{\out}))+\cL^{\sfct}_n((T_{\ini},X_{\ini});(t_1,x_1))\\
&+\cL^{\sfct}_n((t_k,x_k);(T_{\out},X_{\out}))+\sum_{j=2}^{k}\cL^{\sfct}_n((t_{j-1},x_{j-1});(t_{j},x_{j}))\bigg)
\end{split}
\end{equation}
is a probability density on $\R^k$. These finite-dimensional distributions uniquely determine a probability measure on path space.
\begin{definition}\label{def:continuous-polymer:polymer-measure}
Fix $u=((T_{\ini},X_{\ini});(T_{\out},X_{\out}))\in\R^4_+$. We denote by $\bP^{\sfct}_{n,u}$ the random probability measure on $C_u([T_{\ini},T_{\out}],\R)$ whose finite-dimensional marginal is given by \eqref{equ:continuous-polymer:finite-d-marginal}. Existence and uniqueness of this measure follow from \cite[Theorem 2.13(i)]{alberts2022greens}.
\end{definition}

The next measurability lemma verifies one of the hypotheses needed to apply
Corollary~\ref{cor:LDP:upgrade-coupling} in the proof of the continuum
polymer LDP.

\begin{lemma}\label{lem:continuous-polymer:Laplace-measurability}
Denote by $\bE^{\sfct}_{n,u}$ the expectation with respect to $\bP^{\sfct}_{n,u}$.
For any bounded continuous functional
$\varphi$ on $C_u([T_{\ini},T_{\out}],\R)$,
the expectation $\bE^{\sfct}_{n,u}[\varphi]$ is a random variable.
\end{lemma}
\begin{proof}
For $\ell\in\N$, define the dyadic partition
$t^\ell_j=T_{\ini}+j(T_{\out}-T_{\ini})/2^{\ell}$.
Let $\Pi_\ell:C_u([T_{\ini},T_{\out}],\R)\to C_u([T_{\ini},T_{\out}],\R)$ be the piecewise linear interpolation
defined by
\begin{align*}
\Pi_\ell(\pi)(t^\ell_j)=\pi(t^\ell_j)\ \textup{for }0\leq j\leq 2^\ell,
\end{align*}
and $\Pi_\ell(\pi)$ is linear on $[t^\ell_j,t^\ell_{j+1}]$ for $0\leq j\leq 2^\ell-1$. 
Then $\varphi\circ\Pi_\ell$ can be identified with a bounded continuous function
on $\R^{2^\ell-1}$.

By construction of $\bP^{\sfct}_{n,u}$, the expectation
$\bE^{\sfct}_{n,u}[\varphi\circ\Pi_\ell]$
is given by integrating such a function against the finite-dimensional density
\eqref{equ:continuous-polymer:finite-d-marginal}.
Approximating this integral over $\R^{2^\ell-1}$ by integrals over expanding compact intervals,
we conclude that $\bE^{\sfct}_{n,u}[\varphi\circ\Pi_\ell]$ is a random variable.

Finally, since $\varphi\circ\Pi_\ell\to\varphi$ and $\varphi$ is bounded,
the dominated convergence theorem implies $\bE^{\sfct}_{n,u}[\varphi\circ\Pi_\ell]$ converges to $\bE^{\sfct}_{n,u}[\varphi]$. 
Hence $\bE^{\sfct}_{n,u}[\varphi]$ is a random variable.
\end{proof}

Several arguments below rely on stopping times. For this reason, we record that the continuum polymer path satisfies a strong
Markov property. 
Note that a path $\pi(t)$ under $\bP^{\sfct}_{n,u}$ is Markovian, both forward and backward in time. 
The next lemma ensures that, almost surely, $\pi(t)$ further satisfies the strong Markov property.

\begin{lemma}\label{lem:continuous-polymer:strong-Markov-property}
Almost surely, for every $u\in\R^4_+$ the polymer path is strong Markov in both time directions.
\end{lemma}
\begin{proof}
The Markov and strong Feller properties hold simultaneously by \cite[Theorems 2.13(iii) and 2.15(iii)]{alberts2022greens}. Approximate stopping times by discrete stopping times and use path continuity and continuity of the transition kernels in the starting point and time.
\end{proof}

To obtain exponential tightness of the polymer measures, we require a coercive upper bound on the free energy.
This is provided by the following rough parabola estimate for $\cL^{\sfct}_n$ which is proved in \cite[Proposition~4.2]{corwin2021timecorrelation}.
\begin{proposition}\label{prop:continuous-polymer:rough-parabola}
Fix $u=((T_{\ini},X_{\ini});(T_{\out},X_{\out}))\in\R^4_+$. For each $n\in\mathbb{N}$, there exists a random positive constant $C_{5,n}$ such that, for all $x\in\mathbb{R}$,
\begin{equation}\label{equ:continuous-polymer:rough-parabola}
\begin{split}
\cL^{\sfct}_n\left((T_{\ini},X_{\ini});\left(\frac{3}{4}T_{\ini}+\frac{1}{4}T_{\out},x\right)\right)+\frac{2(x-X_{\ini})^2}{T_{\out}-T_{\ini}}&\leq C_{5,n},\\
\cL^{\sfct}_n\left((T_{\ini},X_{\ini});\left(\frac{1}{4}T_{\ini}+\frac{3}{4}T_{\out},x\right)\right)+\frac{2(x-X_{\ini})^2}{3(T_{\out}-T_{\ini})}&\leq C_{5,n},\\
\cL^{\sfct}_n\left(\left(\frac{3}{4}T_{\ini}+\frac{1}{4}T_{\out},x\right);(T_{\out},X_{\out})\right)+\frac{2(x-X_{\out})^2}{3(T_{\out}-T_{\ini})}&\leq C_{5,n},\\
\cL^{\sfct}_n\left(\left(\frac{1}{4}T_{\ini}+\frac{3}{4}T_{\out},x\right);(T_{\out},X_{\out})\right)+\frac{2(x-X_{\out})^2}{T_{\out}-T_{\ini}}&\leq C_{5,n}.
\end{split}
\end{equation}
Moreover, $\bP(C_{5,n}\geq \tau)\leq C e^{-C^{-1}\tau^{3/2}}$ for some constant $C$ that depends on $u$ but not on $n$.
\end{proposition}

Apply \cite[Proposition 4.2]{corwin2021timecorrelation} with $\nu=1/2$, using spatial translation, time reversal and KPZ scaling, and take a union bound over the four profiles. The deterministic logarithmic correction is uniformly bounded in $n$.

Finally, we record the key probability input, the convergence of the rescaled continuum polymer free energy to the directed landscape. It was proved in \cite{wu2023kpz}. See also \cite{virag2020heat,dauvergne2025characterization}.
\begin{proposition}
As $C(\R^4_+,\R)$-valued random variables, $\{\cL^{\sfct}_n\}_{n\geq 1}$ converges in distribution to the directed landscape $\cL$.
\end{proposition}

The following is a direct corollary of the above two propositions.

\begin{corollary}\label{cor:continuous-polymer:coupling}
For any subsequence $\{n_k\}_{k\geq 1}$, there exists a further subsequence $\{n_{k_j}\}_{j\geq 1}$ and a coupling of $\cL^{\sfct}_{n_{k_j}}$ with $\cL$ such that, almost surely,
\begin{equation}\label{equ:continuous-polymer:compact-convergence}
\textup{for any compact set }K\subset\mathbb{R}^4_+,\ \cL^{\sfct}_{n_{k_j}}\ \textup{converges uniformly to }{\cL}\ \textup{on}\ K. 
\end{equation}
Moreover, 
\begin{equation}\label{equ:continuous-polymer:rough-parabola-convergence}
\lim_{j\to\infty}C_{5,n_{k_j}}=C_5<\infty
\end{equation}
where $C_{5,n_{k_j}}$ is the random variable in Proposition~\ref{prop:continuous-polymer:rough-parabola}.
\end{corollary} 
 
\subsection{Proof of Theorem~\ref{thm:continuous-polymers:LDP}}\label{sec:continuous-polymer:proof}

In this subsection, we fix $u=((T_{\ini},X_{\ini});(T_{\out},X_{\out}))\in\R^4_+$ and prove Theorem~\ref{thm:continuous-polymers:LDP}, the directed landscape LDP for $\bP^{\sfct}_{n,u}$. By Corollary~\ref{cor:LDP:upgrade-coupling} and Lemma~\ref{lem:continuous-polymer:Laplace-measurability}, it suffices to show that for any subsequence $n_k$ there exists a further subsequence $n_{k_j}$ and a coupling under which the directed landscape LDP holds along $n_{k_j}$.

Fix a subsequence $n_k$, and let $n_{k_j}$ be a further subsequence for which Corollary~\ref{cor:continuous-polymer:coupling} applies. Throughout this subsection, we work under the corresponding coupling. 
By Lemma~\ref{lem:continuous-polymer:strong-Markov-property}, Proposition~\ref{prop:continuous-polymer:rough-parabola}, and Corollary~\ref{cor:continuous-polymer:coupling}, there exists an event $\Omega_0$ of probability one such that:
\begin{itemize}
\item the polymer measure $\bP^{\sfct}_{n,u}$ satisfies the strong Markov property, both forward and backward in time;
\item the estimates \eqref{equ:DL:near_parabola}, \eqref{equ:continuous-polymer:rough-parabola}, \eqref{equ:continuous-polymer:compact-convergence}, and \eqref{equ:continuous-polymer:rough-parabola-convergence} hold.
\end{itemize}

In view of Lemma~\ref{lem:all-polymer:condition-to-LDP}, it therefore suffices to verify that
Conditions~\ref{cnd:all-polymer:finite-LDP-lower-bound}--\ref{cnd:all-polymer:initial-location}
are satisfied on $\Omega_0$.
For the remainder of this subsection, we fix $\omega\in\Omega_0$ and regard
$\cL$ and $\cL^{\sfct}_{n_{k_j}}$ as deterministic functions.
For notational simplicity, we relabel the subsequence $n_{k_j}$ as $n$.

\subsubsection{Condition \ref{cnd:all-polymer:finite-LDP-lower-bound}}

\begin{proposition}\label{prop:continuous-polymer:finite-LDP-lower-bound}
On the event $\Omega_0$, the continuum polymer measure $\bP^{\sfct}_{n,u}$ satisfies Condition \ref{cnd:all-polymer:finite-LDP-lower-bound}.
\end{proposition}

\begin{proof}
Fix $T_{\ini}<t_1<t_2<\dots<t_k<T_{\out}$ and fix open sets $U_1,U_2,\dots, U_k\subset\R$. It suffices to show that for any $x_j\in U_j$, $1\leq j\leq k$, we have
\begin{align*}
&\liminf_{n\to\infty}\log_{w_n}\left(\bP^{\sfct}_{n,u}\left( \pi(t_j)\in U_j\ \textup{for }1\leq j\leq k \right)\right) 
\geq  -{\cL}((T_{\ini},X_{\ini});(T_{\out},X_{\out})) 
+\sum_{j=1}^{k+1} {\cL}((t_{j-1},x_{j-1});(t_j,x_j)).
\end{align*}
Here we adopt the convention that $(t_0,x_0)=(T_{\ini},X_{\ini})$ and $(t_{k+1},x_{k+1})=(T_{\out},X_{\out})$.
Fix $x_j\in U_j$. For $\varepsilon>0$ such that $B_\varepsilon(x_j)\subset U_j$, we have
\begin{align*}
&\bP^{\sfct}_{n,u}\left(\pi(t_j)\in U_j\ \textup{for }1\leq j\leq k\right)\\
\geq &\int_{B_{\varepsilon}(x_1)\times\dots\times B_{\varepsilon}(x_k)} \exp_{w_n}\bigg(-\cL^{\sfct}_n( (T_{\ini}, X_{\ini});(T_{\out}, X_{\out}) )+\cL^{\sfct}_n( (T_{\ini}, X_{\ini});(t_1, x_1') )\\
&+\cL^{\sfct}_n( (t_k, x_k');(T_{\out}, X_{\out}) )+\sum_{j=1}^{k-1}\cL^{\sfct}_n( (t_j, x_j');(t_{j+1}, x_{j+1}') )\bigg)\prod_{j=1}^{k}dx_j'.
\end{align*}
Taking $\log_{w_n}$, letting $n\to\infty$, and using the uniform convergence  \eqref{equ:continuous-polymer:compact-convergence}, we obtain
\begin{align*}
&\liminf_{n\to\infty}\log_{w_n}\bP^{\sfct}_{n,u}\left(\pi(t_j)\in U_j\ \textup{for }1\leq j\leq k\right)\\
\geq &-\cL( (T_{\ini},X_{\ini});(T_{\out},X_{\out}) ) +\inf_{ x'_j\in B_\varepsilon(x_j)}\sum_{j=1}^{k+1} {\cL}((t_{j-1},x'_{j-1});(t_j,x'_j)).
\end{align*}
Here we adopt the convention $(t_0,x'_0)=(T_{\ini},X_{\ini})$ and $(t_{k+1},x_{k+1}')=(T_{\out},X_{\out})$. 
Sending $\varepsilon\to 0$ yields the desired inequality.
\end{proof}    

\subsubsection{Condition \ref{cnd:all-polymer:finite-LDP-upper-bound}}

\begin{proposition}\label{prop:continuous-polymer:finite-LDP-upper-bound}
On the event $\Omega_0$, the continuum polymer measure $\bP^{\sfct}_{n,u}$ satisfies Condition \ref{cnd:all-polymer:finite-LDP-upper-bound}.
\end{proposition}
\begin{proof}
We compute
\begin{align*}
&\bP^{\sfct}_{n,u}\left(\pi(t_j)\in K_j\ \textup{for }1\leq j\leq k\right)\\
\leq & \sup_{x_j\in K_j} \exp_{w_n}\bigg(-\cL^{\sfct}_n( (T_{\ini}, X_{\ini});(T_{\out}, X_{\out}) )+\cL^{\sfct}_n( (T_{\ini}, X_{\ini});(t_1, x_{1}) )\\
&+\cL^{\sfct}_n( (t_k, x_{k});(T_{\out}, X_{\out}) )+\sum_{j=1}^{k-1}\cL^{\sfct}_n( (t_j, x_{j});(t_{j+1}, x_{j+1}) )\bigg)\times\prod_{j=1}^k |K_j|.
\end{align*}
Taking $\log_{w_n}$, letting $n\to\infty$, and using the uniform convergence  \eqref{equ:continuous-polymer:compact-convergence} yield the desired inequality.
\end{proof}

\subsubsection{Condition \ref{cnd:all-polymer:sup-bound}}
\begin{proposition}\label{prop:continuous-polymer:sup-bound}
On the event $\Omega_0$, the continuum polymer measure $\bP^{\sfct}_{n,u}$ satisfies Condition \ref{cnd:all-polymer:sup-bound}.
\end{proposition}  

The proof relies on comparing the polymer path to the linear interpolation between
its endpoints.
We first establish exponential tightness at two intermediate times, and then
upgrade these one-point bounds to a uniform control over the entire time interval
using stopping-time arguments and the strong Markov property.

Let $\pi_{\rmL}$ denote the linear interpolation between $(T_{\ini},X_{\ini})$
and $(T_{\out},X_{\out})$, namely
\begin{align*}
\pi_{\rmL}(t)
=
\frac{T_{\out}-t}{T_{\out}-T_{\ini}}X_{\ini}
+
\frac{t-T_{\ini}}{T_{\out}-T_{\ini}}X_{\out}.
\end{align*}
Define the intermediate times
\begin{align*}
T'_{\ini}=\frac{3}{4}T_{\ini}+\frac{1}{4}T_{\out},
\qquad
T'_{\out}=\frac{1}{4}T_{\ini}+\frac{3}{4}T_{\out}.
\end{align*}
The next lemma shows that $\pi(T'_{\ini})$ and $\pi(T'_{\out})$ are exponentially tight
around $\pi_{\rmL}$ under $\bP^{\sfct}_{n,u}$.

\begin{lemma}\label{lem:continuous-polymer:one-pt-exp-tight}
For any $a>0$, there exists $b_2=b_2(a)$ such that for all $b\geq b_2$,
\begin{align}
\limsup_{n\to\infty}\log_{w_n}\left(\bP^{\sfct}_{n,u}\left(\left|\pi(T'_{\ini})-\pi_{\rmL}(T'_{\ini})\right|\geq b \right)\right)\leq -a, \label{equ:continuous-polymer:one-pt-exp-tight-14}\\
\limsup_{n\to\infty}\log_{w_n}\left(\bP^{\sfct}_{n,u}\left(\left|\pi(T'_{\out})-\pi_{\rmL}(T'_{\out})\right|\geq b \right)\right)\leq -a. \label{equ:continuous-polymer:one-pt-exp-tight-34}
\end{align}
\end{lemma}
\begin{proof}
We prove \eqref{equ:continuous-polymer:one-pt-exp-tight-14}; the proof of
\eqref{equ:continuous-polymer:one-pt-exp-tight-34} is identical.

Set
$
X'_{\ini}=\pi_{\rmL}(T'_{\ini})
=
\frac{3}{4}X_{\ini}+\frac{1}{4}X_{\out}.
$
Recall that $C_5$ is the finite random constant in
\eqref{equ:continuous-polymer:rough-parabola-convergence}.
Choose $b_2=b_2(a)$ so that
\begin{align*}
-\cL((T_{\ini},X_{\ini});(T_{\out},X_{\out}))
+2C_5
-\frac{8b_2^2}{3(T_{\out}-T_{\ini})}
\le -a .
\end{align*}
Fix $b\ge b_2$.
From \eqref{equ:continuous-polymer:finite-d-marginal},
\begin{align*}
&\log_{w_n}
\bP^{\sfct}_{n,u}
(
\big|\pi(T'_{\ini})-X'_{\ini}\big|\ge b
)\\
=&
-\cL^{\sfct}_n((T_{\ini},X_{\ini});(T_{\out},X_{\out}))
\\
&\quad
+
\log_{w_n}
\int_{|x-X'_{\ini}|\ge b}
\exp_{w_n}
(
\cL^{\sfct}_n((T_{\ini},X_{\ini});(T'_{\ini},x))
+
\cL^{\sfct}_n((T'_{\ini},x);(T_{\out},X_{\out}))
)\,dx .
\end{align*}
Applying \eqref{equ:continuous-polymer:rough-parabola}, the above is bounded by 
\begin{align*}
&-\cL^{\sfct}_n((T_{\ini},X_{\ini});(T_{\out},X_{\out}))
+2C_{5,n}\\
&\qquad
+
\log_{w_n}
\int_{|x-X'_{\ini}|\ge b}
\exp_{w_n}
\left(
-\frac{8(x-X'_{\ini})^2}{3(T_{\out}-T_{\ini})}
\right)
\,dx .
\end{align*}
Let
$
c_n=\frac{8\log w_n}{3(T_{\out}-T_{\ini})}
=
\frac{8n^{1/3}}{3a_1(T_{\out}-T_{\ini})}.
$
A direct computation gives
\begin{align*}
\int_{|x-X'_{\ini}|\ge b}
\exp(-c_n(x-X'_{\ini})^2)\,dx
\le
\frac{3a_1(T_{\out}-T_{\ini})}{8bn^{1/3}}
\exp_{w_n}
\left(
-\frac{8b^2}{3(T_{\out}-T_{\ini})}
\right).
\end{align*}
Combining the above estimates and letting $n\to\infty$, we obtain
\begin{align*}
&\limsup_{n\to\infty}
\log_{w_n}
\bP^{\sfct}_{n,u}
(
\big|\pi(T'_{\ini})-X'_{\ini}\big|\ge b
)\\
\le&
-\cL((T_{\ini},X_{\ini});(T_{\out},X_{\out}))
+2C_5
-\frac{8b^2}{3(T_{\out}-T_{\ini})}
\le -a .
\end{align*}
\end{proof}

The next lemma upgrades the preceding one-point bound to a uniform bound over time.

\begin{lemma}\label{lem:continuous-polymer:sup-exp-tight}
For any $a>0$, there exists $b_3=b_3(a)$ such that for any $b\geq b_3$,
\begin{align}\label{equ:continuous-polymer:sup-exp-tight}
\limsup_{n\to\infty}\log_{w_n}  \bP^{\sfct}_{n,u}\left( \sup_{t\in [T_{\ini},T_{\out}]}|\pi(t)-\pi_{\rmL}(t)|\geq b \right)  \leq -a.
\end{align}
\end{lemma}
\begin{proof}
From \eqref{equ:DL:near_parabola}, there exists a constant $C_6$ such that for any
$((t_1,x_1);(t_2,x_2))\in\mathbb{R}^4_+$ with
$t_i\in[T_{\ini},T_{\out}]$ and $|x_i-\pi_{\rmL}(t_i)|\le b$,
\begin{equation}\label{mid:ct:sup-exp-tight:1}
\left|
\cL((t_1,x_1);(t_2,x_2))
+
\frac{(x_2-x_1)^2}{t_2-t_1}
\right|
\le C_6(b+1).
\end{equation}

Let $b_2=b_2(a)$ be as in Lemma~\ref{lem:continuous-polymer:one-pt-exp-tight}.
Choose $b_3=b_3(a)$ to be the smallest positive number such that for all $b\ge b_3$,
\[
b\ge 7b_2
\quad\text{and}\quad
-\frac{3b^2}{49(T_{\out}-T_{\ini})}+3C_6(b+1)\le -a.
\]
Fix $b\ge b_3$. We prove \eqref{equ:continuous-polymer:sup-exp-tight}.

Define the stopping times
\begin{align*}
\sigma_- &=
\inf\left\{
t\in\left[T_{\ini},\tfrac12(T_{\ini}+T_{\out})\right]
:\ |\pi(t)-\pi_{\rmL}(t)|\ge b
\right\},\\
\sigma_+ &=
\sup\left\{
t\in\left[\tfrac12(T_{\ini}+T_{\out}),T_{\out}\right]
:\ |\pi(t)-\pi_{\rmL}(t)|\ge b
\right\},
\end{align*}
with the conventions $\inf\varnothing=T_{\out}$ and $\sup\varnothing=T_{\ini}$.
Since
\begin{align*}
\left\{
\sup_{t\in[T_{\ini},T_{\out}]}
|\pi(t)-\pi_{\rmL}(t)|\ge b
\right\}
=
\{\sigma_-\leq\tfrac12(T_{\ini}+T_{\out})\}
\cup
\{\sigma_+\geq\tfrac12(T_{\ini}+T_{\out})\},
\end{align*}
it suffices to prove
\begin{align}
\limsup_{n\to\infty}
\log_{w_n}
\bP^{\sfct}_{n,u}
(
\sigma_-\leq\tfrac12(T_{\ini}+T_{\out})
)
\le -a,
\label{mid:ct:sup-exp-tight:2}\\
\limsup_{n\to\infty}
\log_{w_n}
\bP^{\sfct}_{n,u}
(
\sigma_+\geq\tfrac12(T_{\ini}+T_{\out})
)
\le -a.
\label{mid:ct:sup-exp-tight:3}
\end{align}
We prove \eqref{mid:ct:sup-exp-tight:2}; The proof of \eqref{mid:ct:sup-exp-tight:3} is the same, using the backward
strong Markov property and the one-point estimate at $T'_{\ini}$.

By \eqref{equ:continuous-polymer:one-pt-exp-tight-34} and the assumption $b\ge 7b_2$,
it suffices to show
\begin{align}\label{mid:ct:sup-exp-tight:4}
\limsup_{n\to\infty}
\log_{w_n}
\bP^{\sfct}_{n,u}
(
\sigma_-\leq\tfrac12(T_{\ini}+T_{\out}),
\ |\pi(T'_{\out})-\pi_{\rmL}(T'_{\out})|\le \tfrac{b}{7}
)
\le -a.
\end{align}

Using the strong Markov property,
\begin{align*}
&\bP^{\sfct}_{n,u}
(
\sigma_-\leq\tfrac12(T_{\ini}+T_{\out}),
\ |\pi(T'_{\out})-\pi_{\rmL}(T'_{\out})|\le \tfrac{b}{7}
)\\
\le\ &
\sup_{\substack{
t\in(T_{\ini},\frac12(T_{\ini}+T_{\out})]\\
\kappa=\pm1
}}
\bP^{\sfct}_{n,u}
(
|\pi(T'_{\out})-\pi_{\rmL}(T'_{\out})|\le \tfrac{b}{7}
\ \big|\ 
\pi(t)=\pi_{\rmL}(t)+\kappa b
).
\end{align*}

Fix such $t$ and $\kappa$. By the definition of the polymer measure,
\begin{align*}
&\log_{w_n}
\bP^{\sfct}_{n,u}
(
|\pi(T'_{\out})-\pi_{\rmL}(T'_{\out})|\le \tfrac{b}{7}
\ \big|\ 
\pi(t)=\pi_{\rmL}(t)+\kappa b
)\\
=&
-\cL^{\sfct}_n((t,\pi_{\rmL}(t)+\kappa b);(T_{\out},X_{\out}))\\
&\quad
+
\log_{w_n}
\int_{|x-\pi_{\rmL}(T'_{\out})|\le b/7}
\exp_{w_n}
(
\cL^{\sfct}_n((t,\pi_{\rmL}(t)+\kappa b);(T'_{\out},x))
+
\cL^{\sfct}_n((T'_{\out},x);(T_{\out},X_{\out}))
)\,dx.
\end{align*}

By uniform convergence on compacts \eqref{equ:continuous-polymer:compact-convergence},
there exists $\varepsilon_n\to0$ such that the above is bounded by
\begin{align*}
&-\cL((t,\pi_{\rmL}(t)+\kappa b);(T_{\out},X_{\out}))
+\varepsilon_n+\log_{w_n}(2b/7)\\
&\quad
+
\max_{|x-\pi_{\rmL}(T'_{\out})|\le b/7}
(
\cL((t,\pi_{\rmL}(t)+\kappa b);(T'_{\out},x))
+
\cL((T'_{\out},x);(T_{\out},X_{\out}))
).
\end{align*}

Applying \eqref{mid:ct:sup-exp-tight:1}, the above is bounded by
\begin{align*}
&\varepsilon_n+\log_{w_n}(2b/7)+3C_6(b+1)\\
&-\frac{T_{\out} -T_{\ini}}{4(T_{\out}-t)(T'_{\out}-t)} \min_{|x-\pi_{\rmL}(T'_{\out})|\leq b/7}\left( \kappa b-\frac{4(T_{\out}-t)}{T_{\out}-T_{\ini}}(x-\pi_{\rmL}(T'_{\out})) \right)^2.
\end{align*}
Using $t\le \frac12(T_{\ini}+T_{\out})$, we obtain the bound
\begin{align*}
\varepsilon_n+\log_{w_n}(2b/7)+3C_6(b+1)
-\frac{3b^2}{49(T_{\out}-T_{\ini})}.
\end{align*}
Taking $\limsup_{n\to\infty}$ and using the choice of $b_3$, this is bounded above by $-a$.
This proves \eqref{mid:ct:sup-exp-tight:4}, and hence
\eqref{mid:ct:sup-exp-tight:2}.
\end{proof}

\begin{proof}[Proof of Proposition~\ref{prop:continuous-polymer:sup-bound}]
It is a direct consequence of Lemma~\ref{lem:continuous-polymer:sup-exp-tight}.
\end{proof}

\subsubsection{Condition \ref{cnd:all-polymer:MOC-bound}}

\begin{proposition}\label{prop:continuous-polymer:MOC-bound}
On the event $\Omega_0$, the continuum polymer measure $\bP^{\sfct}_{n,u}$ satisfies Condition \ref{cnd:all-polymer:MOC-bound}.
\end{proposition} 
To prove Proposition~\ref{prop:continuous-polymer:MOC-bound}, we need the two auxiliary lemmas. For any $\delta>0$, we denote $k(\delta)=\left\lfloor\frac{8(T_{\out}-T_{\ini})}{7\delta} \right\rfloor$ and let ${t}_j(\delta)=T_{\ini}+j(T_{\out}-T_{\ini})/k(\delta)$ for $0\leq j\leq k(\delta).$ 
Thus $t_j(\delta)$ are times with consecutive gap of order $\delta$.
It is straightforward to verify that, for $\delta$ sufficiently small (which we assume for the remainder of the argument),
\begin{equation}\label{equ:continuous-polymer:time-gap}
t_{j}(\delta)-t_{j-1}(\delta) \in \left[\frac{3\delta}{4},  \frac{5\delta}{4}\right].
\end{equation}
For $1\leq j\leq k(\delta)$, set
\begin{align*}
\mathsf{A}_j(\varepsilon,\delta)=\left\{\pi\in C_u([T_{\ini},T_{\out}],\R)\, :\,  \sup_{t\in [{t}_{j-1}(\delta),{t}_{j}(\delta)]} \left|\pi(t)-\pi({t}_{j-1}(\delta))\right|\geq \varepsilon\right\},
\end{align*}
and
\begin{align*}
\mathsf{A}^{+}_j(\varepsilon,\delta)=\left\{\pi\in C_u([T_{\ini},T_{\out}],\R)\, :\,  \sup_{t\in [{t}_{j-1}(\delta),{t}_{j}(\delta)]} \left|\pi(t)-\pi({t}_{j}(\delta))\right|\geq \varepsilon\right\}.
\end{align*}
The events $\mathsf{A}_{j}(\varepsilon,\delta)$ and $\mathsf{A}^{+}_{j}(\varepsilon,\delta)$ record the occurrence of an oscillation of size at least $\varepsilon$ on the corresponding short time interval.

\begin{lemma}\label{lem:continuous-polymer:Aj}
For any $\varepsilon>0$ and $a\geq 0$, there exists $\delta_5=\delta_5(\varepsilon,a)\in (0,1]$ such that for any $0<\delta\leq \delta_5$ and $1\leq j\leq k(\delta)$, we have
\begin{align}\label{equ:continuous-polymer:Aj}
\limsup_{n\to\infty}\log_{w_n}\bP^{\sfct}_{n,u}\left( \mathsf{A}_j(\varepsilon,\delta)\cap\mathsf{A}^{+}_j(\varepsilon,\delta) \right)\leq -a.
\end{align}
\end{lemma}

\begin{proof}[Proof of Proposition~\ref{prop:continuous-polymer:MOC-bound}]
For any $\varepsilon,\delta>0$ such that \eqref{equ:continuous-polymer:time-gap} holds, It is straightforward to check that
\begin{align*}
&\bigcap_{j=1}^{k(\delta)}  \left(\mathsf{A}_j(\varepsilon/6,\delta)\cap \mathsf{A}^+_j(\varepsilon/6,\delta)\right)^{\textup{c}} 
\subset \left\{ \pi\in C_u([T_{\ini},T_{\out}],\R)\, :\, \sup_{t,t'\in [T_{\ini},T_{\out}], |t-t'|\leq \delta}|\pi(t)-\pi(t')|< \varepsilon \right\}.
\end{align*}
Taking complement, we obtain
\begin{align*}
&\left\{ \pi\in C_u([T_{\ini},T_{\out}],\R)\, :\, \sup_{t,t'\in [T_{\ini},T_{\out}], |t-t'|\leq \delta}|\pi(t)-\pi(t')|\geq \varepsilon \right\}
\subset \bigcup_{j=1}^{k(\delta)}  \left(\mathsf{A}_j(\varepsilon/6,\delta)\cap \mathsf{A}^+_j(\varepsilon/6,\delta)\right).
\end{align*}
Then \eqref{equ:all-polymer:MOC-bound} follows from Lemma~\ref{lem:continuous-polymer:Aj}.
\end{proof}

It remains to prove Lemma~\ref{lem:continuous-polymer:Aj}.
For $1\leq j\leq k(\delta)$, set
\begin{align*}
\mathsf{D}_j(\varepsilon,\delta)=\left\{\pi\in C_u([T_{\ini},T_{\out}],\R)\, :\,  \left|\pi({t}_{j-1}(\delta))-\pi({t}_{j}(\delta))\right|\geq \varepsilon \right\}.
\end{align*}
The events $\mathsf{D}_{j}(\varepsilon,\delta)$ record large endpoint discrepancies on the short time intervals. 
We first bound these events and then use them to control the full local oscillation events $\mathsf{A}_{j}(\varepsilon,\delta)$ and $\mathsf{A}^{+}_{j}(\varepsilon,\delta)$.

\begin{lemma}\label{lem:continuous-polymer:Dj}
For any $\varepsilon>0$ and $a\geq 0$, there exists $\delta_6=\delta_6(\varepsilon,a)\in (0,1]$ such that for any $0<\delta\leq \delta_6$ and $1\leq j\leq k(\delta)$, we have
\begin{align}\label{equ:continuous-polymer:Dj}
\limsup_{n\to\infty}\log_{w_n}\bP^{\sfct}_{n,u}\left( \mathsf{D}_j(\varepsilon,\delta) \right)\leq -a.
\end{align}
\end{lemma}

\begin{proof}
Fix $\varepsilon>0$ and $a\geq 0$. For $b>0$, set
\begin{align*}
\mathsf{B}(b)=\left\{\pi\in C_u([T_{\ini},T_{\out}],\R)\, :\, \sup_{t\in [T_{\ini},T_{\out}]}|\pi(t)|\geq b\right\}.
\end{align*}
From Proposition~\ref{prop:continuous-polymer:sup-bound}, there exists $b_4=b_4(a)$ such that 
\begin{align}\label{equ:continuous-polymer:B}
\limsup_{n\to\infty}\log_{w_n}\bP^{\sfct}_{n,u}\left( \mathsf{B}(b_4)\right)\leq -a.
\end{align}

From \eqref{equ:DL:near_parabola}, there exists $C_7=C_7(a)>0$ such that for all $(t_1,x_1)$, $(t_2,x_2)\in [T_{\ini},T_{\out}]\times [-b_4,b_4]$ with $t_1<t_2$, we have 
\begin{align}\label{mid:ct:Dj:1}
\left| {\cL}((t_1,x_1);(t_2,x_2))+\frac{(x_2-x_1)^2}{t_2-t_1}\right|\leq  C_7.
\end{align}
We set $\delta_6=\delta_6(\varepsilon,a)$ such that
\begin{align*}
4C_7+\frac{(X_{\out}-X_{\ini})^2}{T_{\out}-T_{\ini}}- \frac{4\varepsilon ^2}{5\delta_6}\leq -a
\end{align*}
Fix $\delta$ with $0< \delta\leq \delta_6$ and $1\leq j\leq k(\delta)$. We further assume $2\leq j\leq k(\delta)-1$. The arguments for $j=1$ and $j=k(\delta)$ are similar and simpler. For simplicity, we write ${t}_{j-1}$ and ${t}_{j}$ for ${t}_{j-1}(\delta)$ and ${t}_{j}(\delta)$. We aim to show \eqref{equ:continuous-polymer:Dj} holds. From \eqref{equ:continuous-polymer:B}, it suffices to show
\begin{align}\label{mid:ct:Dj:2}
\limsup_{n\to\infty}\log_{w_n}\bP^{\sfct}_{n,u}\left( \mathsf{B}^\textup{c}(b_4) \cap \mathsf{D}_j(\varepsilon, \delta)\right)\leq -a.
\end{align}
We compute
\begin{align*}
&\log_{w_n}\bP^{\sfct}_{n,u}\left( \mathsf{B}^\textup{c}(b_4) \cap \mathsf{D}_j(\varepsilon, \delta)\right)\\
\leq &-\cL^{\sfct}_n((T_{\ini},X_{\ini});(T_{\out},X_{\out}))+\log_{w_n}\int_{|x-x'|\geq \varepsilon, |x|,|x'|\leq b_4}\exp_{w_n}\bigg( \cL^{\sfct}_n((T_{\ini},X_{\ini});(t_{j-1},x))\\
&\qquad\qquad\qquad\qquad\qquad\qquad\qquad\qquad+\cL^{\sfct}_n((t_{j-1},x);(t_{j},x'))+\cL^{\sfct}_n((t_{j},x');(T_{\out},X_{\out})) \bigg)dxdx'\\
\leq & -\cL^{\sfct}_n((T_{\ini},X_{\ini});(T_{\out},X_{\out}))+2\log_{w_n}(2b_4)\\
&+\max_{|x-x'|\geq \varepsilon, |x|,|x'|\leq b_4}\left(\cL^{\sfct}_n((T_{\ini},X_{\ini});(t_{j-1},x))+\cL^{\sfct}_n((t_{j-1},x);(t_{j},x'))+\cL^{\sfct}_n((t_{j},x');(T_{\out},X_{\out}))\right).
\end{align*}
Sending $n$ to infinity and using the definition of $\Omega_0$, we obtain
\begin{align*}
&\limsup_{n\to\infty}\log_{w_n}\bP^{\sfct}_{n,u}\left( \mathsf{B}^\textup{c}(b_4) \cap \mathsf{D}_j(\varepsilon, \delta)\right)\\
\leq &-\cL((T_{\ini},X_{\ini});(T_{\out},X_{\out}))\\
&+\max_{|x-x'|\geq \varepsilon, |x|,|x'|\leq b_4}\left(\cL((T_{\ini},X_{\ini});(t_{j-1},x))+\cL((t_{j-1},x);(t_{j},x'))+\cL((t_{j},x');(T_{\out},X_{\out}))\right).
\end{align*}
Using \eqref{mid:ct:Dj:1} and \eqref{equ:continuous-polymer:time-gap}, we have
\begin{align*}
 \limsup_{n\to\infty}\log_{w_n}\bP^{\sfct}_{n,u}\left( \mathsf{B}^\textup{c}(b_4) \cap \mathsf{D}_j(\varepsilon, \delta)\right)\leq& 4C_7+\frac{(X_{\out}-X_{\ini})^2}{T_{\out}-T_{\ini}}- \frac{4\varepsilon^2}{5\delta}\leq -a.
\end{align*}
This gives \eqref{mid:ct:Dj:2} and finishes the proof.
\end{proof}
\begin{proof}[Proof of Lemma~\ref{lem:continuous-polymer:Aj}]
Fix $\varepsilon>0$ and $a\geq 0$. Let $b_4=b_4(a)$ be the number such that \eqref{equ:continuous-polymer:B} holds. From \eqref{equ:DL:near_parabola}, there exists $C_8=C_8(\varepsilon, a)$ such that
\begin{align}\label{mid:ct:Aj:0}
\left| {\cL}((t_1,x_1);(t_2,x_2))+\frac{(x_2-x_1)^2}{t_2-t_1}\right|\leq  C_8
\end{align}
for all $((t_1,x_1);(t_2,x_2))\in\mathbb{R}^4_+$ with $t_1,t_2\in [T_{\ini},T_{\out}]$ and $x_1,x_2\in [-b_4-\varepsilon,b_4+\varepsilon]$. Let $\delta'_5(\varepsilon,a)$ be determined by
\begin{align*}
3C_8-\frac{2\varepsilon^2}{3\cdot 5^5\delta'_5}\leq -a.
\end{align*}
Set $\delta_5(\varepsilon,a)=\min\{\delta'_5(\varepsilon,a),\delta_6\left(\frac{\varepsilon}{20},a\right)\}$, where $\delta_6$ is given in Lemma~\ref{lem:continuous-polymer:Dj}. From now on, we fix $0<\delta\leq \delta_5(\varepsilon,a)$ and aim to show \eqref{equ:continuous-polymer:Aj}. 

It suffices to show that
\begin{align}\label{mid:ct:Aj:1}
\limsup_{n\to\infty}\log_{w_n}\bP^{\sfct}_{n,u}(\mathsf{A}_{j}(\varepsilon,\delta))\leq -a\ \textup{for}\ 1\leq j\leq k(\delta)-2,\\
\limsup_{n\to\infty}\log_{w_n}\bP^{\sfct}_{n,u}(\mathsf{A}^{+}_{j}(\varepsilon,\delta))\leq -a\ \textup{for}\ 3\leq j\leq k(\delta).
\end{align}
We will present a proof for \eqref{mid:ct:Aj:1}. The arguments for other cases are identical.

Let
\begin{align*}
\mathsf{F}=\left\{ \pi\in C_u([T_{\ini},T_{\out}],\R)\, :\, |\pi({t}_{j-1})-\pi({t}_{j+1})|>\frac{2}{20}\varepsilon \right\},\\
\mathsf{G}=\left\{ \pi\in C_u([T_{\ini},T_{\out}],\R)\, :\, |\pi({t}_{j-1})-\pi({t}_{j+2})|>\frac{3}{20}\varepsilon \right\}.
\end{align*} 
From $\delta\leq \delta_6\left(\frac{\varepsilon}{20},a\right)$ and $\mathsf{F}\cup\mathsf{G}\subset \mathsf{D}_j\left(\frac{\varepsilon}{20},\delta\right)\cup\mathsf{D}_{j+1}\left(\frac{\varepsilon}{20},\delta\right)\cup\mathsf{D}_{j+2}\left(\frac{\varepsilon}{20},\delta\right)$, Lemma~\ref{lem:continuous-polymer:Dj} gives,
\begin{align*}
\limsup_{n\to\infty}\log_{w_n}\bP^{\sfct}_{n,u}(\mathsf{F}\cup\mathsf{G})\leq -a.
\end{align*} 
Together with \eqref{equ:continuous-polymer:B}, to show \eqref{mid:ct:Aj:1}, it suffices to prove
\begin{equation}\label{mid:ct:Aj:2}
\limsup_{n\to\infty}\log_{w_n}\bP^{\sfct}_{n,u}(\mathsf{A}_{j}(\varepsilon,\delta)\cap\mathsf{F}^{\textup{c}}\cap\mathsf{G}^{\textup{c}}\cap\mathsf{B}^{\textup{c}}(b_4))\leq -a.
\end{equation}
Since $\mathsf{B}^{\textup{c}}(b_4)\cap\mathsf{G}^{\textup{c}}$ implies $|\pi({t}_{j-1})-\pi({t}_{j+2})|\leq \frac{3\varepsilon}{20}$ and $|\pi({t}_{j-1})|, |\pi({t}_{j+2})|\leq b_4,$ we have
\begin{align*}
&\bP^{\sfct}_{n,u}(\mathsf{A}_{j}(\varepsilon,\delta)\cap\mathsf{F}^{\textup{c}}\cap\mathsf{G}^{\textup{c}}\cap\mathsf{B}^{\textup{c}}(b_4))\\
\leq & \max_{|x|,|x'|\leq b_4, |x-x'|\leq\frac{3\varepsilon}{20}}\bP^{\sfct}_{n,u}\left(\mathsf{A}_{j}(\varepsilon,\delta)\cap\mathsf{F}^{\textup{c}}\, \bigg|\, \pi({t}_{j-1})=x,\pi({t}_{j+2})=x'\right).
\end{align*}
Fix $x$ and $x'$ in the above range.
From the strong Markov property and a stopping time argument, we have
\begin{align*}
&\bP^{\sfct}_{n,u}\left(\mathsf{A}_{j}(\varepsilon,\delta)\cap\mathsf{F}^{\textup{c}}\, \bigg|\, \pi({t}_{j-1})=x,\pi({t}_{j+2})=x'\right)\\
\leq & \max_{t\in [{t}_{j-1},{t}_{j}],\kappa=\pm 1}\bP^{\sfct}_{n,u}\left(|\pi(t_{j+1})-x|\leq 2\varepsilon/20\, \bigg|\, \pi(t)=x+\kappa\varepsilon,\pi({t}_{j+2})=x'\right).
\end{align*}
We compute
\begin{align*}
&\log_{w_n}\bP^{\sfct}_{n,u}\left(|\pi(t_{j+1})-x|\leq 2\varepsilon/20\, \bigg|\, \pi(t)=x+\kappa\varepsilon,\pi({t}_{j+2})=x'\right)\\
=&-\cL^{\sfct}_n((t,x+\kappa\varepsilon);(t_{j+2},x'))\\
&+\log_{w_n}\int_{|y-x|\leq\frac{2\varepsilon}{20}}\exp_{w_n}\left(\cL^{\sfct}_n((t,x+\kappa\varepsilon);(t_{j+1},y))+\cL^{\sfct}_n((t_{j+1},y);(t_{j+2},x'))\right)\, dy.
\end{align*}
From \eqref{equ:continuous-polymer:compact-convergence}, there exists $\varepsilon_n\to 0$ such that the above is bounded by
\begin{align*}
&-\cL((t,x+\kappa\varepsilon);(t_{j+2},x'))+\varepsilon_n+\log_{w_n}\left(\frac{4\varepsilon}{20}\right)\\
&+\max_{y:|y-x|\leq\frac{2\varepsilon}{20}}\left(\cL((t,x+\kappa\varepsilon);(t_{j+1},y))+\cL((t_{j+1},y);(t_{j+2},x'))\right).
\end{align*}
The above is bounded by
\begin{align*}
\varepsilon_n+\log_{w_n}\left(\frac{4\varepsilon}{20}\right)+3C_8+\frac{(x'-x-\kappa\varepsilon)^2}{t_{j+2}-t}+\max_{y:|y-x|\leq\frac{2\varepsilon}{20}}\left(-\frac{(y-x-\kappa\varepsilon)^2}{t_{j+1}-t}-\frac{(x'-y)^2}{t_{j+2}-t_{j+1}}\right)
\end{align*}
A direct computation gives
\begin{align*}
&\frac{(x'-x-\kappa\varepsilon)^2}{t_{j+2}-t}-\frac{(y-x-\kappa\varepsilon)^2}{t_{j+1}-t}-\frac{(x'-y)^2}{t_{j+2}-t_{j+1}}\\
=&-\frac{\left( (t_{j+2}-t_{j+1})\kappa\varepsilon+(t_{j+1}-t)(x'-x)-(t_{j+2}-t)(y-x) \right)^2 }{(t_{j+2}-t_{j+1})(t_{j+2}-t)(t_{j+1}-t)}
\end{align*}
Write $h=t_j-t_{j-1}$. The absolute value inside the square is at least $h\varepsilon-2h(3\varepsilon/20)-3h(2\varepsilon/20)=2h\varepsilon/5$, and the denominator is at most $6h^3$. Thus the above is bounded by $-\frac{2\varepsilon^2}{3\cdot 5^5\delta}$. Hence
\begin{align*}
\log_{w_n}\bP^{\sfct}_{n,u}(\mathsf{A}_{j}(\varepsilon,\delta)\cap\mathsf{F}^{\textup{c}}\cap\mathsf{G}^{\textup{c}}\cap\mathsf{B}^{\textup{c}}(b_4))\leq \varepsilon_n+\log_{w_n}\left(\frac{4\varepsilon}{20}\right)+3C_8-\frac{2\varepsilon^2}{3\cdot 5^5\delta}.
\end{align*}
Then \eqref{mid:ct:Aj:2} follows by taking $n$ to infinity. 
\end{proof}

\subsubsection{Condition \ref{cnd:all-polymer:initial-location}}
\begin{proposition}\label{prop:continuous-polymer:initial-location}
On the event $\Omega_0$, the continuum polymer measure $\bP^{\sfct}_{n,u}$ satisfies Condition \ref{cnd:all-polymer:initial-location}.
\end{proposition} 
\begin{proof}
It is straightforward since $\bP^{\sfct}_{n,u}$ is supported on $C_u([T_{\ini},T_{\out}],\R)$.
\end{proof}

Thus, along the chosen subsequential coupling, the five conditions of
Lemma~\ref{lem:all-polymer:condition-to-LDP} hold. Hence the directed
landscape LDP holds along this subsequence. By
Corollary~\ref{cor:LDP:upgrade-coupling}, this proves
Theorem~\ref{thm:continuous-polymers:LDP}.

\begin{appendix}
\section{Proof of Lemma \ref{lem:LDP:Bryc}}
In this appendix, we prove Lemma~\ref{lem:LDP:Bryc}, a Bryc-type lemma based on countably many test functions.
We first fix a countable family of test functions that is large enough to
recover the large deviation upper and lower bounds.
Let $\cX$ be a Polish space with metric $d$ and let $\cY$ be a countable dense subset of $\cX$. 
Let $\cG$ be the collection of all finite sums of functions of the following
two forms:
\begin{align*}
x\mapsto A \left( 1\wedge\left( \frac{d(x,y)}{r}\right)\right)\ \textup{for some }y\in\cY,\ A\in \bQ\cap [0,\infty),\ r\in \bQ\cap (0,\infty),
\end{align*}
or
\begin{align*}
x\mapsto A \left( 0\vee\left(1- \frac{d(x,y)}{r}\right)\right)\ \textup{for some }y\in\cY,\ A\in \bQ\cap [0,\infty),\ r\in \bQ\cap (0,\infty).
\end{align*}
It is clear from the construction that $\cG$ is countable.
\begin{proof}[Proof of Lemma~\ref{lem:LDP:Bryc}]
It suffices to verify the large deviation lower bound on open sets and the upper
bound on closed sets.

\medskip
\noindent\textbf{Lower bound.}
Let $U\subset\cX$ be open. We claim that
\begin{equation}\label{mid:LDP:bryc:1-smooth}
\liminf_{n\to\infty}\log_{w_n}\bP_n(U)\ge -\inf_{x\in U} I(x).
\end{equation}
Since the right-hand side is the supremum of $-I(x)$ over $x\in U$, it suffices to prove the bound for each fixed $x_0\in U$.
\begin{equation}\label{mid:LDP:bryc:2-smooth}
\liminf_{n\to\infty}\log_{w_n}\bP_n(U)\ge -I(x_0).
\end{equation}
If $I(x_0)=\infty$, the claim is trivial. We therefore assume $I(x_0)<\infty$.

By openness of $U$, there exists $r\in\bQ\cap(0,\infty)$ such that
$B_{2r}(x_0)\subset U$.
Let $\{y_j\}_{j\ge1}\subset\cY$ be a sequence converging to $x_0$.
Fix $A\in\bQ\cap(0,\infty)$ with $A>I(x_0)$ and define
\[
f_j(x)=A\left(1\wedge\frac{d(x,y_j)}{r}\right),\qquad x\in\cX.
\]
By construction, $f_j\in\cG$.
For $j$ large enough so that $d(x_0,y_j)<r$, we have $f_j(x)=A$ for all $x\notin U$.
Consequently,
\[
\bE_n\big[\exp_{w_n}(-f_j)\big]
\le \exp_{w_n}(-A)+\bP_n(U).
\]
Taking $\log_{w_n}$ and sending $n$ to infinity yield
\[
(-A)\vee \liminf_{n\to\infty}\log_{w_n}\bP_n(U)
\ge -\inf_{x\in\cX}(f_j(x)+I(x)),
\]
where we have used the assumed Laplace principle
\eqref{equ:LDP:Laplace-principle}.
On the other hand,
\[
-\inf_{x\in\cX}(f_j(x)+I(x))
\ge -f_j(x_0)-I(x_0)
= -\frac{A\,d(x_0,y_j)}{r}-I(x_0).
\]
Letting $j\to\infty$ and recalling that $A>I(x_0)$, we obtain
\eqref{mid:LDP:bryc:2-smooth}, and hence the lower bound
\eqref{mid:LDP:bryc:1-smooth}.

\medskip
\noindent\textbf{Upper bound.}
Let $F\subset\cX$ be closed. We claim that
\begin{equation}\label{mid:LDP:bryc:3-smooth}
\limsup_{n\to\infty}\log_{w_n}\bP_n(F)\le -\inf_{x\in F} I(x).
\end{equation}
If $\inf_{x\in F}I(x)=0$, the bound is immediate. Assume instead that
$\inf_{x\in F}I(x)>0$ and fix $\alpha$ with
$0<\alpha<\inf_{x\in F}I(x)$.

Applying \eqref{equ:LDP:Laplace-principle} with $f\equiv0$ shows that
$\inf_{x\in\cX}I(x)=0$, and hence the sublevel set
$K_\alpha=\{x\in\cX:I(x)\le\alpha\}$ is nonempty.
Since $I$ is a good rate function, $K_\alpha$ is compact and disjoint from $F$.
For each $x\in K_\alpha$, choose $r_x\in\bQ\cap(0,\infty)$ such that
$B_{3r_x}(x)\cap F=\varnothing$, and select $y_x\in\cY$ with $d(x,y_x)<r_x$.
Then $\{B_{r_x}(y_x)\}_{x\in K_\alpha}$ is an open cover of $K_\alpha$.
By compactness, there exists a finite subcover
$\{B_{r_j}(y_j)\}_{j=1}^k$.

For each $j$, define
\[
f_j(x)=\left(0\vee\left(1-\frac{d(x,y_j)}{2r_j}\right)\right),
\]
and set
\[
f=2\lceil\alpha\rceil\sum_{j=1}^k f_j.
\]
By construction, $f\in\cG$ and $f(x)=0$ for all $x\in F$.
Therefore,
\[
\bE_n[\exp_{w_n}(-f)]\ge \bP_n(F).
\]
Taking $\log_{w_n}$, passing to the $\limsup$, and using
\eqref{equ:LDP:Laplace-principle}, we obtain
\[
\limsup_{n\to\infty}\log_{w_n}\bP_n(F)
\le -\inf_{x\in\cX}(f(x)+I(x)).
\]
By construction, $f(x)\ge\alpha$ for all $x\in K_\alpha$, while
$I(x)\ge\alpha$ for all $x\notin K_\alpha$. Hence
$\inf_{x\in\cX}(f(x)+I(x))\ge\alpha$, and thus
\[
\limsup_{n\to\infty}\log_{w_n}\bP_n(F)\le -\alpha.
\]
Since $\alpha<\inf_{x\in F}I(x)$ was arbitrary, this proves
\eqref{mid:LDP:bryc:3-smooth} and completes the proof.
\end{proof}
\end{appendix}

\bibliographystyle{amsalpha}
\bibliography{asl}

@book {Feng-Kurtz,
    AUTHOR = {Feng, Jin and Kurtz, Thomas G.},
     TITLE = {Large deviations for stochastic processes},
    SERIES = {Mathematical Surveys and Monographs},
    VOLUME = {131},
 PUBLISHER = {American Mathematical Society, Providence, RI},
      YEAR = {2006},
     PAGES = {xii+410},
      ISBN = {978-0-8218-4145-7; 0-8218-4145-9},
   MRCLASS = {60F10 (60-02 60J05 60J25)},
  MRNUMBER = {2260560},
MRREVIEWER = {Boualem\ Djehiche},
       DOI = {10.1090/surv/131},
       URL = {https://doi.org/10.1090/surv/131},
}

@article {das2024short,
    AUTHOR = {Das, Sayan and Zhu, Weitao},
     TITLE = {Short- and long-time path tightness of the continuum directed
              random polymer},
   JOURNAL = {Ann. Inst. Henri Poincar\'e{} Probab. Stat.},
  FJOURNAL = {Annales de l'Institut Henri Poincar\'e{} Probabilit\'es et
              Statistiques},
    VOLUME = {60},
      YEAR = {2024},
    NUMBER = {1},
     PAGES = {343--372},
      ISSN = {0246-0203,1778-7017},
   MRCLASS = {60K37 (60K35 82B21 82D60)},
  MRNUMBER = {4718384},
       DOI = {10.1214/22-aihp1334},
       URL = {https://doi-org.proxy2.library.illinois.edu/10.1214/22-aihp1334},
}

@book {Dembo-Zeitouni,
    AUTHOR = {Dembo, Amir and Zeitouni, Ofer},
     TITLE = {Large deviations techniques and applications},
 PUBLISHER = {Jones and Bartlett Publishers, Boston, MA},
      YEAR = {1993},
     PAGES = {xiv+346},
      ISBN = {0-86720-291-2},
   MRCLASS = {60F10},
  MRNUMBER = {1202429},
MRREVIEWER = {Paolo\ Baldi},
}

@misc{alberts2022greens,
      title={The Green's function of the parabolic Anderson model and the continuum directed polymer}, 
      author={Tom Alberts and Christopher Janjigian and Firas Rassoul-Agha and Timo Seppäläinen},
      year={2022},
      eprint={2208.11255},
      archivePrefix={arXiv},
      primaryClass={math.PR},
      url={https://arxiv.org/abs/2208.11255}, 
}

@misc{dauvergne2025characterization,
      title={Characterization of the directed landscape from the KPZ fixed point}, 
      author={Duncan Dauvergne and Lingfu Zhang},
      year={2025},
      eprint={2412.13032},
      archivePrefix={arXiv},
      primaryClass={math.PR},
      url={https://arxiv.org/abs/2412.13032}, 
}

@article{dauvergne2020three,
	title={Three-halves variation of geodesics in the directed landscape},
	author={Dauvergne, Duncan and Sarkar, Sourav and Vir{\'a}g, B{\'a}lint},
	journal={arXiv:2010.12994},
	year={2020}
}

@article{kardar1986dynamic,
	title={Dynamic scaling of growing interfaces},
	author={Kardar, Mehran and Parisi, Giorgio and Zhang, Yi-Cheng},
	journal={Physical Review Letters},
	volume={56},
	number={9},
	pages={889},
	year={1986},
	publisher={APS}
}

@article {corwin2021timecorrelation,
    AUTHOR = {Corwin, Ivan and Ghosal, Promit and Hammond, Alan},
     TITLE = {K{PZ} equation correlations in time},
   JOURNAL = {Ann. Probab.},
  FJOURNAL = {The Annals of Probability},
    VOLUME = {49},
      YEAR = {2021},
    NUMBER = {2},
     PAGES = {832--876},
      ISSN = {0091-1798,2168-894X},
   MRCLASS = {60H15 (60K35 82C24 82C44)},
  MRNUMBER = {4255132},
MRREVIEWER = {Shuta\ Nakajima},
       DOI = {10.1214/20-aop1461},
       URL = {https://doi-org.proxy2.library.illinois.edu/10.1214/20-aop1461},
}

@article{DOV,
  title={The directed landscape},
  author={Dauvergne, Duncan and Ortmann, Janosch and Vir{\'a}g, B{\'a}lint},
  journal={Acta Mathematica},
  volume={229},
  number={2},
  pages={201--285},
  year={2022},
  publisher={Lehigh University Bethlehem, Penn., USA}
}

@article{virag2020heat,
	title={The heat and the landscape {I}},
	author={Vir{\'a}g, B{\'a}lint},
	journal={arXiv:2008.07241},
	year={2020}
}

@article {wu2023kpz,
    AUTHOR = {Wu, Xuan},
     TITLE = {The {KPZ} equation and the directed landscape},
   JOURNAL = {Ann. Probab.},
  FJOURNAL = {The Annals of Probability},
    VOLUME = {54},
      YEAR = {2026},
    NUMBER = {3},
      ISSN = {0091-1798,2168-894X},
   MRCLASS = {60K35 (60B10 60F17 60H15)},
  MRNUMBER = {5061894},
       DOI = {10.1214/25-aop1788},
       URL = {https://doi-org.proxy2.library.illinois.edu/10.1214/25-aop1788},
}

@article{alberts2014continuum,
	title={The continuum directed random polymer},
	author={Alberts, Tom and Khanin, Konstantin and Quastel, Jeremy},
	journal={Journal of Statistical Physics},
	volume={154},
	number={1-2},
	pages={305--326},
	year={2014},
	publisher={Springer}
}

@article{zhang2025convergence,
  title={Convergence from the Log-Gamma Polymer to the Directed Landscape},
  author={Zhang, Xinyi},
  journal={arXiv preprint arXiv:2505.05685},
  year={2025}
}
\end{document}